\documentclass[11pt,leqno]{article}

\usepackage{amsthm,amsfonts,amssymb,amsmath,oldgerm}
\usepackage{fullpage}
\usepackage{graphicx}
\usepackage{mathrsfs}
\usepackage{xcolor}
\usepackage{mathtools} 
\usepackage{hyperref} 
\usepackage{tikz} 
\usepackage{bbm} 
\usepackage{tcolorbox} 
\usepackage{svg} 
\usepackage{subcaption} 
\usepackage{tikz} 
\usetikzlibrary{positioning} 
\usepackage{twemojis} 
\usepackage{yhmath} 
\usepackage{mathrsfs} 
\usepackage[nocompress]{cite}

\numberwithin{equation}{section}

\definecolor{lacs}{RGB}{233, 100, 89}

\newcommand{\C}{\mathbb{C}} 
\newcommand{\R}{\mathbb{R}} 
\newcommand{\Z}{\mathbb{Z}} 
\newcommand{\N}{\mathbb{N}} 
\newcommand{\iu}{\mathrm{i}} 
\newcommand{\eu}{\mathrm{e}} 

\newcommand{\real}{\textnormal{Re}}
\newcommand{\imag}{\textnormal{Im}}
\newcommand{\sgn}{\textnormal{sgn}}

\newcommand{\ds}{\, \textnormal{d}s \,}
\newcommand{\dtau}{\, \textnormal{d}\tau \,}

\newcommand{\dkbold}{\, \textnormal{d}\mathbf{k} \,}
\newcommand{\dl}{\, \textnormal{d}l \,}

\newcommand{\dxibold}{\, \textnormal{d}\boldsymbol{\xi} \,}
\newcommand{\eps}{\varepsilon}

\newcommand{\vertiii}[1]{{\left\vert\kern-0.25ex\left\vert\kern-0.25ex\left\vert #1 
    \right\vert\kern-0.25ex\right\vert\kern-0.25ex\right\vert}} 

\newcommand{\Circ}{%
  \mathord{\mathchoice
    {\tikz[baseline=-0.6ex]\draw[line width=0.8pt] (0,0) circle (0.38em);} 
    {\tikz[baseline=-0.8ex]\draw[line width=0.5pt] (0,0) circle (0.36em);}
    {\tikz[baseline=-0.6ex]\draw[line width=0.3pt] (0,0) circle (0.26em);}
    {\tikz[baseline=-0.3ex]\draw[line width=0.4pt] (0,0) circle (0.18em);} 
  }}

\DeclareSymbolFont{mathitA}{OML}{txmi}{m}{it}
\DeclareMathSymbol{\varnu}{\mathord}{mathitA}{23}

\newtheorem{theorem}{Theorem}[section]

\newtheorem{corollary}[theorem]{Corollary}
\newtheorem{lemma}[theorem]{Lemma}
\newtheorem{remark}[theorem]{Remark}
\theoremstyle{definition}

\allowdisplaybreaks

\newcommand\restr[2]{{
  \left.\kern-\nulldelimiterspace 
  #1 
  \vphantom{\big|} 
  \right|_{#2} 
  }}

\definecolor{rred}{HTML}{db816f}
\definecolor{bblue}{HTML}{9bacde}
\definecolor{figblue}{HTML}{abc6e1}
\definecolor{figred}{HTML}{db816f}
\definecolor{figorange}{HTML}{FDDA9C}

\title{Nonlinear diffusive stability at the Eckhaus boundary in the case of short-wave destabilization}
\author{Emile Bukieda\footnote{\textsc{Department of Mathematics, Karlsruhe Institute of Technology, Englerstra\ss e 2, 76131 Karlsruhe, Germany} \\ 
\textit{Email:} emile.bukieda@kit.edu
\textit{Acknowledgement: } This work is funded by the Deutsche Forschungsgemeinschaft (DFG, German Research Foundation) - Project-ID 258734477 - SFB 1173}}
\date{\today}

\begin{document}

\maketitle

\begin{abstract}
We consider spatially periodic roll waves in the complex Ginzburg-Landau equation in two spatial dimensions. If the wavenumber is below the critical Eckhaus boundary, these roll waves are nonlinearly diffusively stable. In contrast, if the wavenumber is above this boundary, they are unstable. In this paper, we focus on the generic spectral configuration \emph{at} the Eckhaus boundary, where the spectrum meets the imaginary axis at three distinct points in a quadratic tangency. We prove that in this case, roll waves remain nonlinearly diffusively stable. A challenge is that standard iterative estimates are insufficient to control quadratic interactions between the three critical diffusive modes. We overcome this difficulty by exploiting oscillations in the frequency domain which arise from a difference in group velocity between the critical modes. This yields additional temporal decay allowing us to close a nonlinear iteration argument.
\end{abstract}


\section{Introduction}

The complex Ginzburg-Landau equation 
\begin{align} \label{e:cGL}
    A_t = (1+\iu a) \Delta A + A - (1+ \iu b) |A|^2 A, \qquad A(\mathbf{x},t) \in \C, \, \mathbf{x} \in \R^m, \, t \geq 0,
\end{align}
with dispersion parameters $a,b \in \R$, is a universal amplitude equation describing the dynamics in pattern-forming systems, such as reaction-diffusion systems or the Taylor-Couette problem. It can be derived and justified near the onset of an oscillatory instability of a homogeneous rest state, see~\cite{mielke_ginzburg_2002,Newell_Whitehead_1969,schneider_error_1994,schneider_hopf_1998,schneider_nonlinear_2017} and further references therein. 

The Ginzburg-Landau equation admits a rich variety of coherent structures, such as sources, sinks, pulses, and pattern-forming fronts~\cite{aronson_world_2002,saarloos_1992}. Yet, the most fundamental patterns are \emph{roll waves} (or \emph{plane waves}), which are, up to spatial translation, traveling periodic waves of the form
\begin{align} \label{e:roll_waves}
    A_{\textnormal{rw}}(\mathbf{x},t) = a_0\eu^{\iu (\kappa x_1 + \Omega_0 t)}
\end{align}
with amplitude $a_0 > 0$, temporal frequency $\Omega_0 \in \R$, and wavenumber $\kappa \in \R \setminus \{0\}$. Plugging~\eqref{e:roll_waves} into~\eqref{e:cGL}, we find, after separating real and imaginary parts, that the amplitude and temporal frequency can be expressed in terms of the wavenumber $\kappa$. That is, up to spatial translation and rotation, all periodic roll wave solutions to~\eqref{e:cGL} are represented by the family 
\begin{align} \label{e:reduced_roll_waves}
    A_{\textnormal{rw}}(\mathbf{x},t) = a_0(\kappa) \eu^{\iu (\kappa x_1 + \Omega_0(\kappa) t)}, \qquad a_0(\kappa) \coloneqq \sqrt{1-\kappa^2}, \qquad \Omega_0(\kappa) \coloneqq (b-a)\kappa^2 - b,
\end{align}
parameterized by the wavenumber $\kappa \in 
(-1,1)\setminus \{0\}$. 

We are interested in the stability properties of these roll waves against localized perturbations. The analysis in~\cite{van_harten_modulated_1995} implies that the critical spectrum of the linearization about a roll wave is given by a surface  
\begin{align*}
\sigma_{\textnormal{c}} = \{\lambda_1(\mathbf{k}) \colon \mathbf{k} \in \R^m\}, 
\end{align*}
where $\lambda_1 \colon \R^m \to \C$ can be explicitly determined, cf.~\S\ref{sec:spectral_analysis}. We call the roll wave \emph{spectrally stable} if and only if $\sigma_{\textnormal{c}}$ is confined to the closed left-half plane; otherwise it is \emph{spectrally unstable}. Due to translational invariance of the roll wave, it must hold $\lambda_1(\mathbf{0}) = 0$, i.e., $\sigma_{\textnormal{c}}$ touches the imaginary axis at the origin. It follows from~\cite{van_harten_modulated_1995} that any roll wave is spectrally unstable if $1 + ab < 0$. On the other hand, for each $a,b \in \R$ with $1 + ab \geq 0$, there exists a critical value $\kappa_0(a,b) \geq 0$ of the wavenumber such that the roll wave~\eqref{e:reduced_roll_waves} is spectrally stable if and only if $|\kappa| \leq \kappa_0(a,b)$. Here, $\kappa_0(a,b)$ is a continuous function of $a$ and $b$, and we have $\kappa_0(a,b) > 0$ if and only if $1+ab>0$. The associated spectral stability region in (parameter, wavenumber)-space (or so-called \emph{Busse balloon}, after Busse's original work~\cite{busse_stability_1971}) is thus given by
\begin{align} \label{e:busse_balloon}
\mathcal{B} = \left\{(a,b,\kappa) \in \R^3 : 1 + ab > 0, |\kappa| \leq \kappa_0(a,b)\right\}.
\end{align}
That is, given dispersion parameters $a, b \in \R$, the roll wave~\eqref{e:reduced_roll_waves} with wavenumber $\kappa$ is spectrally stable if and only if $(a,b,\kappa) \in \mathcal{B}$. 

Nonlinear stability of periodic roll waves was first established against localized perturbations in the one-dimensional \emph{real} Ginzburg-Landau equation for $|\kappa| < \kappa_0(0,0) = \smash{\frac{1}{\sqrt{3}}}$~\cite{collet_diffusive_1992}. More generally, if $(a,b,\kappa) \in \R^3$ lies in the \emph{interior} of $\mathcal{B}$, then the critical spectral surface $\sigma_{\textnormal{c}}$ lies entirely in the open left-half plane, except for a quadratic touching with the origin. Expressing the solution in polar coordinates and employing iterative $L^1$-$L^\infty$-estimates on the Duhamel formula associated with the perturbation equation, it then follows that sufficiently localized perturbations decay pointwise at rate $t^{-\frac{m}{2}}$, see e.g.~\cite[Section~14]{schneider_nonlinear_2017}. Since these decay rates coincide with those of the heat semigroup $\eu^{\Delta t} \colon L^1(\R^m) \to L^\infty(\R^m)$, the roll waves are said to be \emph{diffusively stable}. Using renormalization group theory, the stability result in~\cite{collet_diffusive_1992} was later strengthened to a diffusive mixing result under nonlocalized phase or wavenumber offsets~\cite{bricmont_renormalization_1992,gallay_diffusive_1998}, and more recently stability against fully nonlocalized perturbations has been established~\cite{hilder_nonlinear_2023}. Furthermore, by employing mode filters in Bloch frequency domain and spatio-temporal phase modulation~\cite{doelman_dynamics_2009}, the nonlinear stability analysis in~\cite{collet_diffusive_1992} was extended to the periodic waves in dissipative systems without gauge symmetry, such as reaction-diffusion systems and the Swift-Hohenberg equation, cf.~\cite{johnson_nonlinear_2010,schneider_diffusive_1996,sandstede_diffusive_2012,schneider_nonlinear_1997}. These extensions hold under similar spectral conditions: the spectrum is confined to the open left-half plane, except for a quadratic touching with the origin. 

\begin{figure}[ht!]
\begin{minipage}{0.45\textwidth}
    \centering
    \includegraphics[width = 0.9\textwidth]{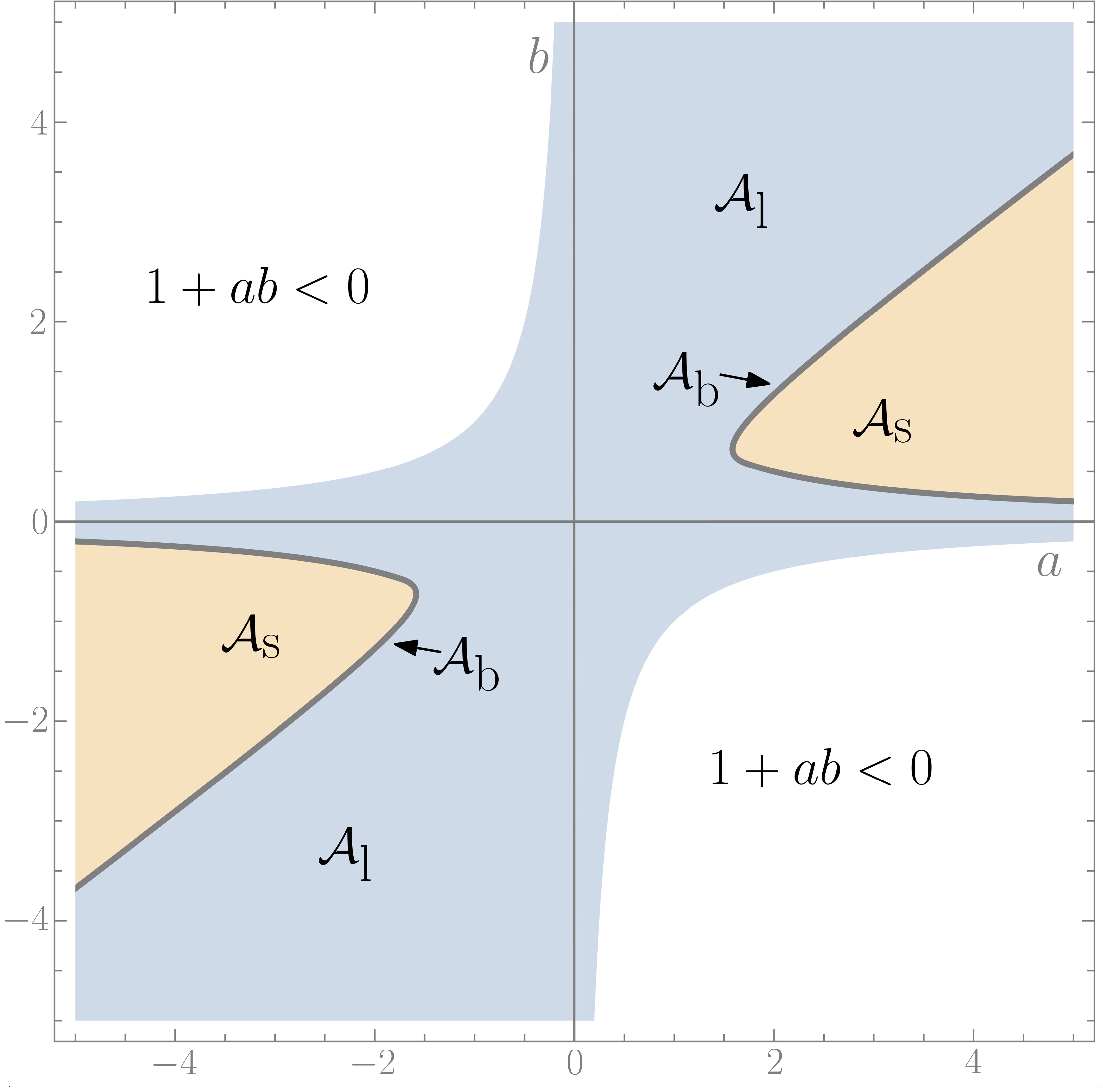}
\end{minipage}
\hfill
\begin{minipage}{0.22\textwidth}
    \centering
    \vspace{-7pt}
    \includegraphics[width = 0.9\textwidth]{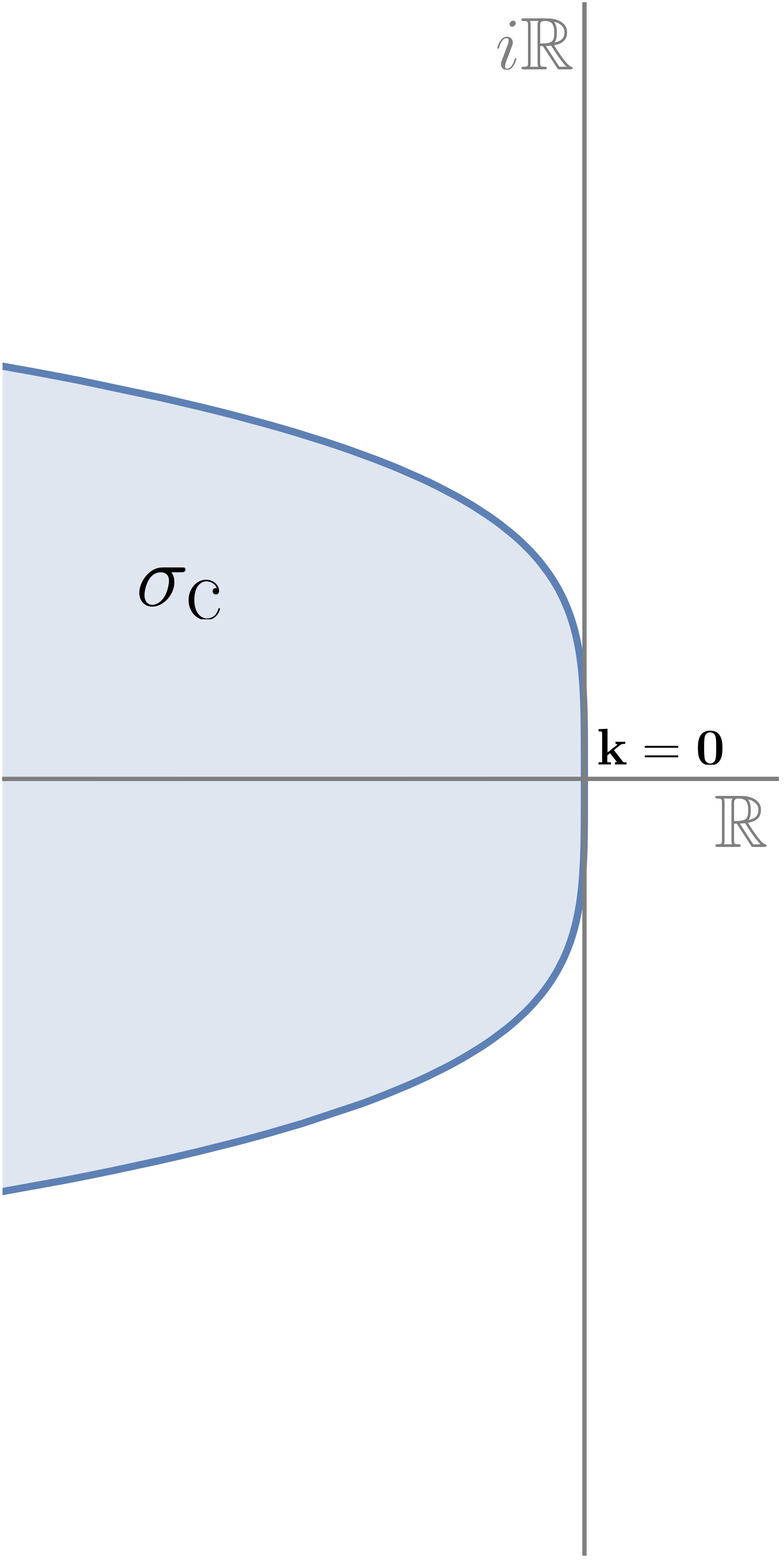}
\end{minipage}
\hfill
\begin{minipage}{0.22\textwidth}
    \centering
    \vspace{-7pt}
    \includegraphics[width = 0.9\textwidth]{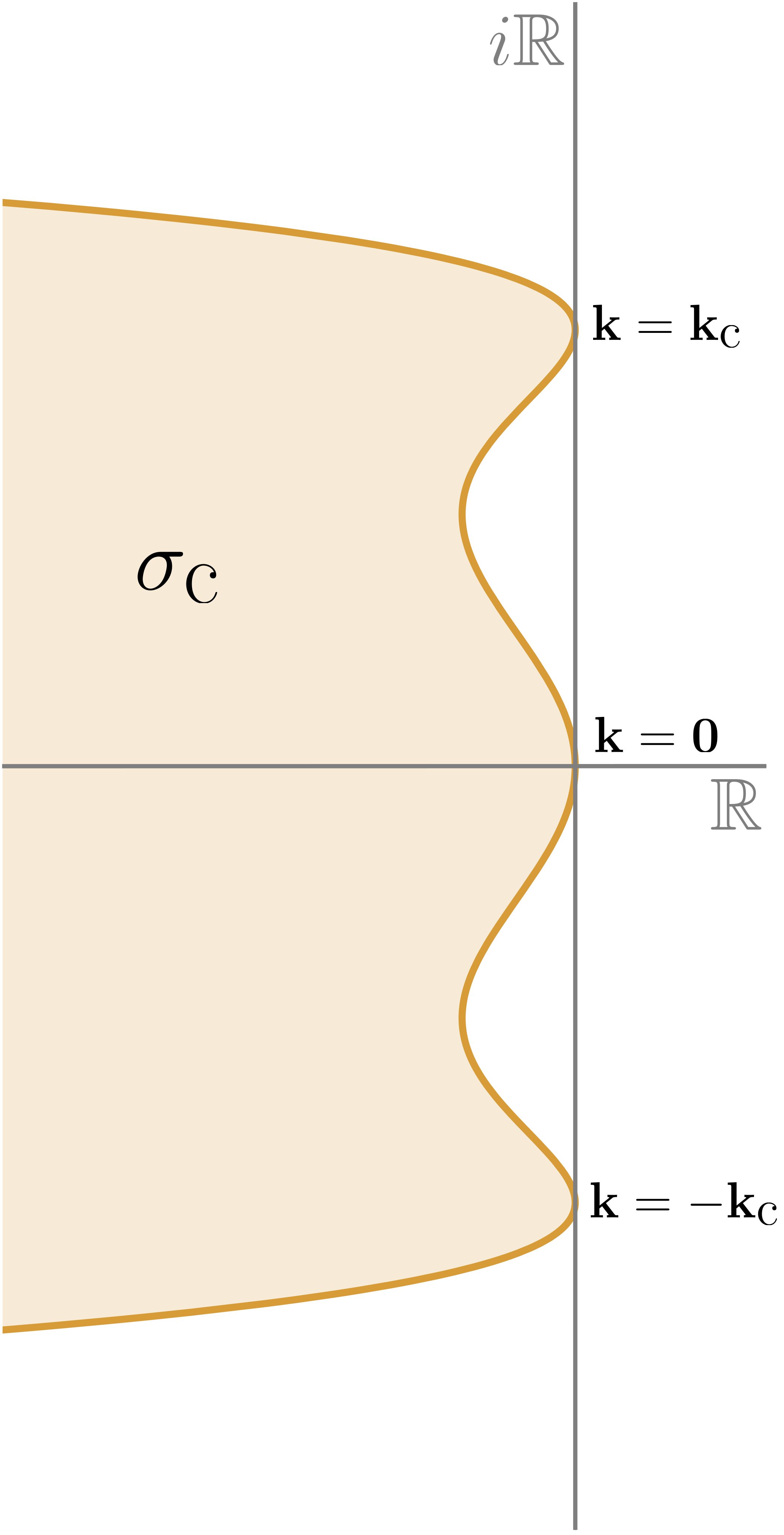}
\end{minipage}
    
    \caption{\emph{Left:} Partitioning of $(a,b)$-plane into regions, where spectral properties of the roll waves~\eqref{e:reduced_roll_waves}
    differ. For $1+ab<0$, all roll waves are spectrally unstable. Otherwise, they are spectrally stable for $|\kappa|\leq \kappa_0(a,b)$ and unstable otherwise. The destabilization mechanisms, as $|\kappa|$ crosses $\kappa_0$ from below, differ between the three regions $\mathcal{A}_{\textnormal{l}}$, $\mathcal{A}_{\textnormal{s}}$ and $\mathcal{A}_{\textnormal{b}}$. \emph{Center:} Schematic plot of the spectrum of the linearization at the Eckhaus boundary $|\kappa|= \kappa_0(a,b)$ for $(a,b) \in \mathcal{A}_{\textnormal{l}}$. It touches the imaginary axis at $0$ in a quartic tangency. \emph{Right:} Schematic plot of the spectrum of the linearization at the Eckhaus boundary $|\kappa|=  \kappa_0(a,b)$ for $(a,b) \in \mathcal{A}_{\textnormal{s}}$. It touches the imaginary axis quadratically at three distinct points.} \label{fig:ab_plane}
\end{figure}

A more delicate situation arises \emph{at} the boundary of the Busse balloon $\mathcal{B}$, also called the \emph{Eckhaus boundary}, after Eckhaus' pioneering work on the nonlinear stability of hydrodynamical flows~\cite{eckhaus_studies_1965}. This boundary consists of points $(a,b,\pm \kappa_0(a,b))$ with $a, b \in \R$ such that $1 + ab \geq 0$. The analysis in~\cite{van_harten_modulated_1995} shows that the relevant parameter space can be further partitioned as
\begin{align} \label{e:regions}
    \{(a,b)\in \R^2 \colon 1+ab \geq 0\} = \mathcal{A}_{\textnormal{l}} \cup \mathcal{A}_{\textnormal{s}} \cup \mathcal{A}_{\textnormal{b}},
\end{align}
where at the Eckhaus boundary with $(a,b) \in \mathcal{A}_{\textnormal{l}}$, the spectral surface $\sigma_{\textnormal{c}}$ exhibits a \emph{quartic} tangency at the origin, whereas for $(a,b) \in \mathcal{A}_{\textnormal{s}}$, it touches the imaginary axis at \emph{three} distinct points, all in a quadratic tangency; see also~\hyperref[fig:ab_plane]{Fig.~\ref*{fig:ab_plane}}. In the first case, the roll wave undergoes a long-wave destabilization upon exiting $\mathcal{B}$ through $(a,b,\pm \kappa_0(a,b))$, whereas in the second case, it undergoes a short-wave destabilization. The remaining nullset $\mathcal{A}_{\textnormal{b}}$ consists of degenerate points where one observes a combination of the previous two configurations. We remark that all of the above regions are fully explicit; their precise definitions are stated in~appendix~\ref{app:4}.

It was established in~\cite{guillod_nonlinear_2018} that in the one-dimensional real Ginzburg-Landau equation, corresponding to the case $(a,b)=(0,0) \in \mathcal{A}_{\textnormal{l}}$, periodic roll waves remain nonlinearly stable at the Eckhaus boundary. However, perturbations no longer decay diffusively. Instead, the leading-order behaviour of the perturbation is governed by a self-similar solution that decays at the slower rate $\smash{t^{-\frac{1}{4}}}$. This reduced decay rate arises from the fact that, at $(a,b,\kappa) = \smash{(0,0,\pm \frac{1}{\sqrt{3}})}$, the spectrum exhibits a quartic tangency with the imaginary axis at the origin, cf.~\hyperref[fig:ab_plane]{Fig.~\ref*{fig:ab_plane},~\emph{center}}. We expect that the techniques from~\cite{guillod_nonlinear_2018} could be extended to all points $(a,b) \in \mathcal{A}_{\textnormal{l}}$.

In this paper, we focus on the two-dimensional complex Ginzburg-Landau equation and investigate the nonlinear stability of periodic roll waves at the Eckhaus boundary in the other generic scenario: the spectrum of the linearization touches the imaginary axis at \emph{three} distinct points in a quadratic tangency, i.e., $(a,b)\in \mathcal{A}_{\textnormal{s}}$. This leads to three critical diffusive modes that interact with each other at the nonlinear level, with the most dangerous of these interactions naturally being of quadratic type. We emphasize that quadratic interactions between diffusive modes may lead to finite-time blow-up in one or two spatial dimensions. For instance, it follows from~\cite[Theorem~5]{escobedo_critical_1995} that all solutions to the reaction-diffusion system
\begin{align} \label{e:quadratic_blow_up}
\begin{split}
u_t &= \Delta u + u v,\\
v_t &= \Delta v + u v,
\end{split} \qquad \begin{pmatrix} u(\mathbf{x},t)\\ v(\mathbf{x},t)\end{pmatrix} \in \R^2, \, \mathbf{x} \in \R^m, \, t \geq 0,
\end{align}
 whose initial data has nonnegative and nontrivial components, blow up in finite time for $m = 1,2$. We overcome this difficulty by crucially exploiting that wavepackets localized around the different critical modes travel with different group velocities. This allows us to close a global nonlinear iteration argument, leading to a nonlinear stability result, which may be informally stated as follows.

\begin{theorem}[Informal] \label{thm:informal}
    Let $m=2$, $(a,b) \in \mathcal{A}_{\textnormal{s}}$, and $\kappa \in (-1,1)\setminus\{0\}$ with $|\kappa| = \kappa_0(a,b)$. Then there exist $\delta_0 > 0$ and $C>0$ such that for all $v_0 \in H^2(\R^2)$ with
    \begin{align*}
        \delta \coloneqq \vertiii{v_0} \leq \delta_0,
    \end{align*} 
    in some polynomially weighted norm $\vertiii{\, \cdot \,}$, there is a unique and global classical solution $A$ to~\eqref{e:cGL} with initial condition $A(0)=A_{\textnormal{rw}}(0)+v_0$ that satisfies
    \begin{align*}
        \|A(t)-A_{\textnormal{rw}}(t)\|_{L^p(\R^2)} \leq C\delta \frac{\ln{(2+t)}}{(1+t)^{1/p'}}
    \end{align*}
    for all $t \geq 0$ and $p \in [2,\infty]$, where $1/p+1/p'=1$.
\end{theorem}

We remark that this decay rate is, up to a logarithm, diffusive, contrasting the $\sim t^{-\frac{1}{4}}$ decay established in in~\cite{guillod_nonlinear_2018} in the case of a sideband destabilization. For a precise statement of our main result, we refer to~\S\ref{sec:main_result}.

We believe that the present work constitutes the first instance in which differences in group velocities are used in the nonlinear stability analysis of periodic waves. We expect that our ideas can be applied to prove stability of periodic waves in a broader class of equations, such as periodic waves in planar reaction-diffusion systems, where a loss of gauge invariance could be compensated for with the Floquet-Bloch transform.

\subsection{Outline of paper}
In~\S\ref{sec:main_result}, we formally state and discuss our main result~\hyperref[thm:main]{Theorem~\ref*{thm:main}} and sketch the difficulties and key ideas of its proof. We then begin the analysis in~\S\ref{sec:local_existence} by deriving the perturbation equations and establishing local existence of solutions. In~\S\ref{sec:spectral_analysis} we investigate the spectrum of the linearization, in particular verifying that the spectral analysis in~\cite{van_harten_modulated_1995} carries over to our two-dimensional setting. Subsequently, in~\S\ref{sec:semigroup_decomposition}, we employ mode filters to decompose the dynamics of the perturbed solution into that of the slow-decaying critical modes
and the exponentially damped remaining frequencies. Most work then goes into establishing linear and especially nonlinear bounds for their Duhamel formulations. These are then employed in~\S\ref{sec:proof}, which is devoted to the proof of~\hyperref[thm:main]{Theorem~\ref*{thm:main}}. The Appendices \ref{app:1} and \ref{app:2} contain the proofs for the local well-posedness and spectral stability results in~\S\ref{sec:local_existence} and~\S\ref{sec:spectral_analysis}, respectively, and appendix~\ref{app:3} contains an auxiliary integral estimate that is used repeatedly in~\S\ref{sec:proof}. Lastly, in~\ref{app:4} we provide explicit formulas for the regions $\mathcal{A}_{\textnormal{l}}$, $\mathcal{A}_{\textnormal{s}}$ and $\mathcal{A}_{\textnormal{b}}$ in~\eqref{e:regions}.

\subsection{Notation}
We introduce some notation that will be used throughout the paper. 

Let $n$, $m \in \N$. We denote by $\smash{\widetilde{W}^{k,p}(\R^n)}$ the space of functions $f \in L^p(\R^n)$ that are $k$-times weakly differentiable with respect to the \emph{first} argument with all those derivatives again lying in $L^p(\R^n)$. It is a Banach space when endowed with the norm
\begin{align*}
    \|f\|_{\smash{\widetilde{W}^{k,p}(\R^n)}} = \sum_{i=0}^{k} \|\partial_{x_1}^i f\|_{L^p(\R^n)}.
\end{align*}
The main space that we will work with is 
\begin{align*}
    W(\R^n) \coloneqq \smash{\widetilde{W}^{1,1}(\R^n)}\cap C_0(\R^n).
\end{align*}
For any normed space $X(\R^n)$ of functions $f\colon \R^n \rightarrow \C^m$ and $k\in \Z$ we denote by $X_k(\R^n)$ the corresponding weighted space
\begin{align*}
    X_k(\R^n) \coloneqq \{ f \colon \R^n \rightarrow \C^m: \langle \, \cdot \, \rangle ^k f \in X(\R^n)\}, 
\end{align*}
endowed with the norm
\begin{equation*}
    \| f \|_{X_k(\R^n)} \coloneqq \| \langle \, \cdot \, \rangle ^k f\|_{X(\R^n)},
\end{equation*}
where we used the Japanese bracket notation $\langle \, \cdot \, \rangle \coloneqq \sqrt{1+ |\, \cdot \,|^2}$. Consequently, we may consider spaces such as $W_2(\R^n)$ or $L_1^\infty(\R^n)$. For $p\in[1,\infty]$ we abbreviate $\|\, \cdot \, \|_p \coloneqq \|\, \cdot \, \|_{L^p(\R^n,\C^m)}$. Moreover, we denote by $p'$ its Hölder conjugate defined by $1/p+1/p'=1$. For $\mathbf{x} \in \R^n$, we further denote by $B_r(\mathbf{x})$ the open ball of radius $r > 0$ centered at $\mathbf{x}$.

The Fourier transform $\mathcal{F}$ and its inverse are given by
\begin{equation*}
    (\mathcal{F}u)(k)=\int_{\R^n} \eu^{-\iu k\cdot x}u(x)dx \quad \textnormal{ and } \quad (\mathcal{F}^{-1} v)(k)=\frac{1}{(2\pi)^n}\int_{\R^n} \eu^{\iu k\cdot x}v(x)dx
\end{equation*}
for $u,v \in L^1(\R^n)$. By the density of Schwartz functions, they can also be extended to maps on $L^2(\R^n)$. The Fourier transform of $u$ will also be denoted by $\hat{u}$. For $u \in L^1(\R^n)$, we abbreviate repeated convolution products by $u^{*2}\coloneqq u*u$ and $u^{*n} \coloneqq u^{*(n-1)}*u$ for $n > 2$. 

Finally, for a set $S$ and functions $f$, $g: S \rightarrow \R$ we write $f(s) \lesssim g(s)$ if there exists a $C \geq 0$ such that for all $s \in S$ it holds $f(s) \leq C g(s)$.

\subsection{Declaration of AI use} The mathematical work presented in this paper was carried
out and written down by the authors without the use of AI tools. ChatGPT Astra 6.0 was used on November 13th, 2026, for proofreading.

\section{Main results} \label{sec:main_result}

We proceed with the statement of our main theorem. We are interested in the nonlinear stability of the roll wave \eqref{e:reduced_roll_waves} under small, polynomially localized perturbations. Using polar coordinates, we express the initial perturbations in multiplicative form
\begin{align} \label{e:initial_condition}
    A_0(\mathbf{x}) = A_{\textnormal{rw}}(\mathbf{x},0) \eu^{\varrho_0(\mathbf{x}) + \iu \upsilon_0(\mathbf{x})} 
\end{align}
for $\varrho_0$, $\upsilon_0 \in H^2(\R^2,\R)$. Here, $\varrho_0$ captures the radial deviation of the perturbed solution from the original wave train and $\upsilon_0$ measures the difference in phase. 

Our main result reads as follows.

    \begin{theorem} \label{thm:main}
    Let $m=2$, $(a,b) \in \mathcal{A}_{\textnormal{s}}$, and $\kappa \in (-1,1)\setminus\{0\}$ with $|\kappa| = \kappa_0(a,b)$. Then there exist  $\delta_0 > 0$ and $M > 0$ such that for any $\varrho_0$, $\upsilon_0 \in H^2(\R^2,\R)$ with $\hat{\varrho}_0$, $\hat{\upsilon}_0 \in W_2(\R^2)$ 
    satisfying 
    \begin{align*}
        \delta \coloneqq \|(\hat{\varrho}_0,\hat{\upsilon}_0)\|_{W_2(\R^2)} + \|(\partial_{k_1}\hat{\varrho}_0,\partial_{k_1} \hat{\upsilon}_0)\|_{L_1^\infty(\R^2)}  \leq \delta_0,
    \end{align*} 
    there exists a unique and global, classical solution
    \begin{align} \label{e:A_regularity}
        A \in A_{\textnormal{rw}} + C([0,\infty), H^2(\R^2)) \cap C^1([0,\infty), L^2(\R^2))  
    \end{align}
    to the Ginzburg-Landau equation \eqref{e:cGL} with initial condition \eqref{e:initial_condition}, which can be expressed as
     \begin{align} \label{e:perturbed_ansatz}
        A(\mathbf{x},t) = A_{\textnormal{rw}}(\mathbf{x},t)\eu^{\varrho(\mathbf{x},t) + \iu \upsilon(\mathbf{x},t)} 
    \end{align}
    for $\mathbf{x} \in \R^2$, $t \geq 0$, and functions
    \begin{align*}
    \varrho, \upsilon \in C([0,\infty), H^2(\R^2,\R)) \cap C^1([0,\infty), L^2(\R^2,\R))
    \end{align*}
    with $(\varrho(0),\upsilon(0)) = (\varrho_0,\upsilon_0)$. 
    Moreover, $\varrho$ and $\upsilon$ obey the estimates
    \begin{align} \label{e:decay_rates_1}
        \|\varrho(t)\|_{L^p(\R^2)} &\leq \frac{M\delta}{(1+t)^{1/p'}}, & \qquad \|\upsilon(t)\|_{L^p(\R^2)} &\leq M\delta \frac{\ln(2+t)}{(1+t)^{1/p'}}
    \end{align}
    for all $p \in [2,\infty]$ and $t \geq 0$, where $\frac{1}{p}+\frac{1}{p'}=1$, and
    \begin{align} \label{e:decay_rates_2}
        \|\nabla \varrho(t)\|_{L^\infty(\R^2)} &\leq \frac{M\delta}{1+t}, &\qquad \|\nabla \upsilon(t)\|_{L^\infty(\R^2)} &\leq  \frac{M\delta}{1+t}
    \end{align}
    for all $t \geq 0$.
\end{theorem}

We will prove the above result by analyzing the evolution equations for (rescaled versions of) the functions $\varrho$ and $\upsilon$, which constitute a planar reaction-diffusion system. In reaction-diffusion systems, nonlinearities can be categorized into three classes, gauging their effect on the evolution of solutions with small, localized initial data. Following~\cite{de_rijk_global_2021}, we assign to a nonlinear term of the form
\begin{align} \label{e:nonlinear_classification}
    \varrho^{a} \upsilon^{\Tilde{a}} \prod_{i=1}^m (\partial_{x_i}\varrho)^{b_{i}}(\partial_{x_i}\upsilon)^{\Tilde{b}_{i}}, \qquad a, \Tilde{a}, b_{i}, \Tilde{b}_{i} \in \N_0,
\end{align}
the number
\begin{align*}
    d_\textnormal{F} \coloneqq a+\Tilde{a}+ \left(1+\frac{2}{m}\right) \sum_{i=1}^{m}\left( b_{i}+\Tilde{b}_{i} \right)
\end{align*}
and call it \emph{relevant} if $d_\textnormal{F} \in [2,p_{\textnormal{F}})$, \emph{marginal} if $d_\textnormal{F} = p_\textnormal{F}$ and \emph{irrelevant} if $d_\textnormal{F} > p_\textnormal{F}$, where $p_\textnormal{F}=1+2/m$ is the so-called \emph{Fujita exponent} after its introduction in Fujita's original work~\cite{fujita_blowing_1966}. Relevant and marginal terms in a reaction-diffusion system can compete with linear terms, possibly leading to growth or even blow-up of solutions with small, localized initial data, cf.~\eqref{e:quadratic_blow_up}. Irrelevant nonlinearities, on the other hand, do not alter the asymptotic decay rates suggested by the linear behaviour. For further details and explanations, we refer to~\cite{de_rijk_global_2021}. In the planar case $m=2$ one has $p_\textnormal{F}=2$, hence quadratic terms are marginal, and all other nonlinear terms of the form~\eqref{e:nonlinear_classification} are irrelevant. In that light, \hyperref[thm:main]{Theorem~\ref*{thm:main}} establishes that the marginal terms in the perturbation equation are nonetheless harmless, that is, up to a logarithmic correction term for $\upsilon$, the functions $\varrho$ and $\upsilon$ still decay at a diffusive rate. 
We expect the stability problem in dimensions three and higher to be considerably simpler, as even quadratic terms become irrelevant. The question of stability at the Eckhaus boundary in case of a shortwave destabilization in \emph{one} spatial dimension, on the other hand, where also cubic terms are marginal, remains an open problem.

As a straightforward corollary, we obtain that under the conditions of \hyperref[thm:main]{Theorem~\ref*{thm:main}}, the perturbed wave repairs itself at a diffusive rate (up to a logarithm).
\begin{corollary} \label{cor:main}
    In the situation of \hyperref[thm:main]{Theorem~\ref*{thm:main}}, there exists a $C(\delta_0)>0$ such that
    \begin{align*}
        \|A(t)-A_{\textnormal{rw}}(t)\|_{L^p(\R^2)} \leq C\delta \frac{\ln{(2+t)}}{(1+t)^{1/p'}}
    \end{align*}
    for all $t \geq 0$ and $p \in [2,\infty]$, where $1/p+1/p'=1$.
\end{corollary}

\subsection{Challenges and proof ideas} \label{sec:challenges_and_ideas}

We sketch the main obstacles and ideas in the proof of~\hyperref[thm:main]{Theorem~\ref*{thm:main}}.

We begin by deriving an equation for the evolution of the polar functions $\varrho$ and $\upsilon$ that describe the dynamics of the perturbed roll wave. At the Eckhaus boundary with $(a, b) \in \mathcal{A}_{\textnormal{s}}$, the spectrum of the corresponding linearization touches the imaginary axis at three distinct points in a quadratic tangency, cf.~\hyperref[fig:ab_plane]{Fig.~\ref*{fig:ab_plane},~\emph{right}}. This gives rise to three critical diffusive modes that interact at the nonlinear level. To track these interactions, we work in Fourier space and employ mode filters to decompose the solution $\Tilde{\mathbf{u}}(t) = (\hat{\varrho}(t),\hat{\upsilon}(t))$ as
\begin{align*}
    \Tilde{\mathbf{u}}(\mathbf{k})=\Tilde{\mathbf{u}}_{\textnormal{c}_0}(\mathbf{k})+\Tilde{\mathbf{u}}_{\textnormal{c}_1}(\mathbf{k})+\Tilde{\mathbf{u}}_{-\textnormal{c}_1}(\mathbf{k})+\Tilde{\mathbf{u}}_{\textnormal{s}}(\mathbf{k})
\end{align*}
for all $\mathbf{k} \in \R^2$, where $\Tilde{\mathbf{u}}_{\textnormal{c}_0}$, $\Tilde{\mathbf{u}}_{\textnormal{c}_1}$ and $\Tilde{\mathbf{u}}_{-\textnormal{c}_1}$, respectively, capture the frequencies around the critical modes, and $\Tilde{\mathbf{u}}_{\textnormal{s}}$ captures the exponentially damped, remaining frequencies; see also \hyperref[fig:decomposition]{Fig.~\ref*{fig:decomposition}}. The key to closing a nonlinear stability argument will then be to prove sufficient decay for the respective Duhamel formulations of all summands in the above decomposition. In particular, our focus will lie on controlling quadratic terms, as these are marginal for $m=2$ according to the classification in~\eqref{e:nonlinear_classification}.

The spectral touching at the origin for $\mathbf{k}=\mathbf{0}$, captured by $\Tilde{\mathbf{u}}_{\textnormal{c}_0}$, stems from the translational invariance of the periodic roll wave. If a perturbation excites this mode, it primarily induces a phase modulation of the roll wave~\cite{doelman_dynamics_2009}. This effect can be captured with the phase variable $\upsilon(\mathbf{x},t)$, which, by the chain rule, only appears through its spatial derivatives in the perturbation equation, cf.~\eqref{e:phys_pert_eq}. Consequently, it suffices to control only spatial derivatives of $\upsilon$ in the nonlinear stability analysis, i.e., we may pass to the equation for $\mathbf{u}(t)=(\hat{\varrho}(t), \widehat{\nabla \varrho}(t),\widehat{\nabla\upsilon}(t))$ and gain derivatives in the nonlinear terms. In the Duhamel formulation for $\mathbf{u}_{\textnormal{c}_0}$, these gained derivatives can be transferred to the semigroup generated by the linearization, enhancing its decay by diffusive smoothing: 
\begin{align} \label{e:diffusive_decay_0}
    \|\eu^{-|\, \cdot\, |^2t}\|_{L^\infty(\R^2) \rightarrow L^1(\R^2)} \lesssim t^{-1}, \quad \textnormal{ but } \quad \||\cdot |\eu^{-|\, \cdot\, |^2t}\|_{L^\infty(\R^2) \rightarrow L^1(\R^2)} \lesssim t^{-3/2}
\end{align}
for all $t \geq 1$. In the absence of other critical diffusive modes, this observation would allow to close a nonlinear argument, cf.~\cite{johnson_nonlinear_2010, sandstede_diffusive_2012}.

The main obstacle and novelty in the present setting is the presence of two additional diffusive modes, which  are captured by $\mathbf{u}_{\textnormal{c}_1}$ and $\mathbf{u}_{-\textnormal{c}_1}$. While the translational mode arises from the spectral surface $\sigma_{\textnormal{c}}$ touching the origin at frequency $\mathbf{k} = 0$, these additional modes correspond to frequencies $\pm \mathbf{k}_c \in \R^2 \setminus \{0\}$ with $\lambda_1(\pm \mathbf{k}_c) = \pm \iu \omega_0 \in \iu \R \setminus \{0\}$. In contrast to the situation for the translational mode, their localization at nonzero frequencies renders spatial derivatives (or weights in Fourier space) ineffective at improving the decay of the associated part of the semigroup:
\begin{align} \label{e:diffusive_decay_1}
    \|\eu^{-|\, \cdot\, \mp \mathbf{k}_{\textnormal{c}}|^2t}\|_{L^\infty(\R^2) \rightarrow L^1(\R^2)} \lesssim t^{-1}, \quad \textnormal{ and also } \quad \||\cdot|\eu^{-|\, \cdot\, \mp \mathbf{k}_{\textnormal{c}}|^2t}\|_{L^\infty(\R^2) \rightarrow L^1(\R^2)} \lesssim t^{-1}
\end{align}
for $t\geq 1$. Yet, owing to their localized support, one finds that the only quadratic terms in the equations for $\mathbf{u}_{\pm\textnormal{c}_1}$ are interaction terms of the form $\mathbf{u}_{\textnormal{c}_0} * \mathbf{u}_{\pm \textnormal{c}_1}$. To control these, we take inspiration from the so-called \emph{space-time resonances method}. 

The space-time resonances method is designed to capture dispersive effects and decay in Duhamel-based approaches and was developed to establish global existence and scattering of small solutions in dispersive problems such as the nonlinear Schrödinger~\cite{germain_global_2009,germain_global_2012}, or Klein-Gordon equation~\cite{germain_global_2011}. It leverages an absence of so-called \emph{space} or \emph{time resonances} to uncover additional temporal decay in the nonlinear part of the Duhamel formula via integration by parts in frequency or time. For further background, we refer to the expository articles~\cite{germain_space-time_2010,shatah_space-time_2010}. The method has been adapted to prove global existence and decay of small solutions to reaction-diffusion-advection systems, where different components drift with different velocities~\cite{de_rijk_global_2021}. Subsequently, in~\cite{garénaux_long_2026}, an absence of \emph{time} resonances has been exploited to prove global existence of small solutions in a dissipative Klein-Gordon equation. There, the spectrum of the linearization around the trivial solution touched the imaginary axis in a quadratic tangency at \emph{two} distinct points with the same group velocity.

In our present setting, an integration by parts in time is not possible due to the presence of time resonances. Instead, we complement the existing results by exploiting an absence of \emph{space} resonances, cf.~\hyperref[lem:group_velocities]{Lemma~\ref*{lem:group_velocities}}. Effectively, this means that the group velocities at $\mathbf{k}=\mathbf{0}$ and $\mathbf{k}=\pm \mathbf{k}_{\textnormal{c}}$ differ, so that wavepackets localized at these frequencies travel with different velocities. This suggests that, for large enough times, such wavepackets will have different spatial support so that their nonlinear interactions will become increasingly weak and exhibit higher decay. On the Fourier side, this appears in the form of a nonstationary phase condition that allows us to bound oscillatory integrals in the Duhamel formulations by integrating by parts in frequency. Indeed, switching to the co-moving formulation $\mathbf{w}_{\Box}(\mathbf{k},t) \coloneqq \eu^{-\iu \imag(\lambda_1(\mathbf{k}))t}\mathbf{u}_{\Box}(\mathbf{k},t)$ for $\Box \in \{\textnormal{c}_0,\textnormal{c}_1,-\textnormal{c}_1\}$, we find that the slowest decaying interactions are of the form
\begin{align*}
    \int_0^t \eu^{\real(\lambda_1(\mathbf{k}))(t-s)} \int_{B_r(\mathbf{0})} \eu^{\iu s \left(\imag(\lambda_1(\mathbf{k}-\boldsymbol{\xi}))+ \imag(\lambda_1(\boldsymbol{\xi}))\right)}\mathbf{w}_{\pm \textnormal{c}_1}(\mathbf{k}-\boldsymbol{\xi},s)\mathbf{w}_{\textnormal{c}_0}(\boldsymbol{\xi},s)\dxibold \ds
\end{align*}
for $\mathbf{k} \in B_{r}(\pm \mathbf{k}_{\textnormal{c}})$. Employing the identity
\begin{align} \label{IBP_identity_intro}
    \eu^{\iu s \phi(\boldsymbol{\xi})} =  \frac{1}{\iu s \partial_{\xi_1}\phi(\boldsymbol{\xi})} \partial_{\xi_1} \eu^{\iu s \phi(\boldsymbol{\xi})},
\end{align}
with $\phi(\mathbf{\xi}) = \imag(\lambda_1(\, \cdot \,-\boldsymbol{\xi}))+ \imag(\lambda_1(\boldsymbol{\xi}))$ (which requires $\partial_{\xi_1} \phi(\mathbf{0}) \neq 0$ - a difference in group velocities!) and integrating by parts in $\xi_1$ then uncovers enough additional temporal decay (note the $1/s$ factor in~\eqref{IBP_identity_intro}!) to bound the above interaction term and close the nonlinear argument for $\mathbf{u}$.

Finally, controlling $\mathbf{u}$, we return to $\Tilde{\mathbf{u}}$ and bound its Duhamel formulation a posteriori, thereby also establishing bounds on $\hat{\nu}(t)$.

\begin{remark}
    We can now argue why $W(\R^2)=\widetilde{W}^{1,1}(\R^2)\cap C_0(\R)$ is a natural space for our stability argument. Our goal is to obtain $L^\infty(\R^2)$ bounds on the physical solution, which translates to $L^1(\R^2)$ control in Fourier space. As laid out above, we will deal with the most critical, quadratic interactions by integrating by parts in frequency. This further requires control of one derivative in the frequency domain (corresponding to a weight $|x|$ in physical space). Finally, to have the full diffusive decay rates available on the Fourier side, we also want our perturbation to be bounded in frequency space. As the heat equation in Fourier space does not generate a $C_0$-semigroup on $L^\infty(\R^2)$, we instead work in $C_0(\R^2)$.
\end{remark}

\section{Local existence for perturbation equation} \label{sec:local_existence}

We begin our investigation by deriving equations that describe the evolution of the perturbed roll wave. We assume that the wavenumber $\kappa \in (-1,1)\setminus \{0\}$ and frequency $\Omega_0$ of the underlying wave $A_{\textnormal{rw}}$ satisfy the existence condition \eqref{e:reduced_roll_waves}. 

Plugging in the ansatz \eqref{e:perturbed_ansatz} into the Ginzburg-Landau equation \eqref{e:cGL}, dividing by $A$ (which is non-zero for $|\kappa| \neq 1$ and $\varrho$ small enough), separating real and imaginary parts, and using the identities from \eqref{e:reduced_roll_waves}, one obtains evolution equations for $\varrho$ and $\upsilon$. 
We rescale time and space by the wavenumber $\kappa$ and switch to a co-moving frame traveling with velocity $\mathbf{c}=(c_1,c_2)$, i.e., we consider $(\rho,\nu)(\mathbf{x},t)\coloneqq (\varrho,\upsilon)((\mathbf{x}+\mathbf{c}t)/\kappa,t/\kappa^2)$, for $\mathbf{x}=(x_1,x_2) \in \R^2$ and $t \geq 0$. Denoting $\sigma(\kappa) \coloneqq (a_0(\kappa)/\kappa)^2$, we find that the equations for $\rho$ and $\nu$ turn out to be
\begin{equation} \label{e:phys_pert_eq}
\begin{aligned}
    \rho_t =& \,  \Delta \rho - a\Delta \nu +(c_1-2a)\rho_{x_1}+c_2\rho_{x_2} -2\nu_{x_1} -2\sigma\rho +\mathfrak{f}_1(\rho,\nabla\rho,\nabla \nu), \\
    \nu_t =& \, \Delta \nu + a \Delta \rho + (c_1-2a)\nu_{x_1} +c_2\nu_{x_2} +2\rho_{x_1} -2b\sigma\rho + \mathfrak{f}_2(\rho,\nabla\rho,\nabla \nu),
\end{aligned}
\end{equation}
with nonlinearities
\begin{align*}
    \mathfrak{f}_1(\rho,\nabla\rho,\nabla \nu) \coloneqq& \,  -2\sigma\rho^2+|\nabla\rho|^2-|\nabla \nu|^2- 2a\nabla \rho \cdot \nabla \nu - \sigma h(\rho),\\
    \mathfrak{f}_2(\rho,\nabla\rho,\nabla \nu) \coloneqq& \, -2b\sigma\rho^2+a|\nabla \rho|^2- a |\nabla \nu|^2  +2\nabla \rho \cdot \nabla \nu-b\sigma h(\rho),
\end{align*}
where $h$ is a higher-order remainder term given by $h(\rho) \coloneqq \eu^{2\rho}-1-2\rho-2\rho^2=\smash{\sum_{j=3}^\infty a_j \rho^j}$
with $a_j \coloneqq 2^j/j!$. \\ 
We will solve \eqref{e:phys_pert_eq} in Fourier space. There, it reads
    \begin{align} \label{e:fourier_pert_eq}
        \Tilde{\mathbf{u}}_t = \Tilde{L}\Tilde{\mathbf{u}}+\Tilde{\mathcal{N}}(\Tilde{\mathbf{u}}),
    \end{align}
with $\Tilde{\mathbf{u}}=\smash{(\hat{\rho},\hat{\nu})^\top}$, linear part
\begin{align*}
    \Tilde{L}(\mathbf{k}) \coloneqq \begin{pmatrix}  -|\mathbf{k}|^2+\iu k_1(c_1-2a)+\iu k_2c_2-2\sigma & a|\mathbf{k}|^2-2\iu k_1 \\ -a|\mathbf{k}|^2+2 \iu k_1 -2 b \sigma & -|\mathbf{k}|^2+\iu k_1(c_1-2a) + \iu k_2c_2\end{pmatrix},
\end{align*}
and nonlinearity $\smash{\Tilde{\mathcal{N}}(\Tilde{\mathbf{u}}) \coloneqq \left( \hat{\mathfrak{f}}_1(\Tilde{\mathbf{u}}), \hat{\mathfrak{f}}_2(\Tilde{\mathbf{u}})\right)^{\top}}$, where
\begin{align*}
    \begin{split} 
        \hat{\mathfrak{f}}_1(\Tilde{\mathbf{u}}) \coloneqq& \, \frac{1}{(2\pi)^2}\Big( -2\sigma\hat{\rho}*\hat{\rho}+(\iu k_1 \hat{\rho})*(\iu k_1 \hat{\rho}) + (\iu k_2 \hat{\rho})*(\iu k_2 \hat{\rho}) -(\iu k_1 \hat{\nu})*(\iu k_1 \hat{\nu})-(\iu k_2 \hat{\nu})*(\iu k_2 \hat{\nu}) \notag \\
        &-2a(\iu k_1 \hat{\rho})*(\iu k_1 \hat{\nu})-2a(\iu k_2 \hat{\rho})*(\iu k_2 \hat{\nu})\Big)-\sigma \hat{h}(\hat{\rho}), 
    \end{split}  \\
    \begin{split}
        \hat{\mathfrak{f}}_2(\Tilde{\mathbf{u}}) \coloneqq& \,  \frac{1}{(2\pi)^2}\Big(-2 b\sigma\hat{\rho} * \hat{\rho} +a(\iu k_1 \hat{\rho})*(\iu k_1 \hat{\rho}) +a(\iu k_2 \hat{\rho})*(\iu k_2 \hat{\rho}) -a(\iu k_1\hat{\nu})*(\iu k_1\hat{\nu})-a(\iu k_2\hat{\nu})*(\iu k_2\hat{\nu}) \notag \\
        &+ 2(\iu k_1 \hat{\rho})*(\iu k_1 \hat{\nu})+2(\iu k_2 \hat{\rho})*(\iu k_2 \hat{\nu})\Big) -b \sigma \hat{h}(\hat{\rho}),
    \end{split}
\end{align*}
and $\hat{h}(\hat{\rho}) \coloneqq \sum_{j=3}^\infty \frac{a_j}{(2\pi)^{2(j-1)}}\hat{\rho}^{*j}$.\footnote{\parbox[t]{\linewidth}{%
Indeed, for $\rho \in L^2(\R^2)$ with $\hat{\rho} \in L^1(\R^2)$ we have that $h(\rho) = \sum_{j=3}^\infty a_j \rho^j$ converges absolutely in $L^2(\R^2)$, since
\begin{align*}
    \sum_{j=3}^\infty \|a_j \rho^j\|_{2} &\leq  \sum_{j=3}^\infty |a_j| \|\rho\|_{2} \|\rho\|_{\infty}^{j-1} \lesssim  \sum_{j=3}^\infty |a_j| \|\hat{\rho}\|_{1}^{j-1} \|\rho\|_{2} = \frac{h(\|\hat{\rho}\|_{1})}{\|\hat{\rho}\|_{1}} \|\rho\|_{2} < \infty
\end{align*}
for $\rho \neq 0$. Thus, for those $\rho$, we have that $h(\rho) \in L^2(\R^2)$ and $\widehat{h(\rho)}\in L^2(\R^2)$ is well-defined. Moreover, since $\mathcal{F}: L^2(\R^2) \rightarrow L^2(\R^2)$ is continuous, the Fourier transform of $h(\rho)$ is then given by
\begin{align*}
    \widehat{h(\rho)} = \sum_{j=3}^\infty \frac{a_j}{(2\pi)^j} \hat{\rho}^{*j} = \hat{h}(\hat{\rho}).
\end{align*}
}}

Recall the space $W(\R^2) = \smash{\widetilde{W}^{1,1}(\R^2)\cap C_0(\R^2)}$. Employing standard semigroup and perturbation theory, we establish the following local existence and uniqueness result. 
\begin{theorem} \label{thm:local_existence}
    Let $\rho_0$, $\nu_0 \in L^2(\R^2,\R)$ with $\hat{\rho}_0$, $\hat{\nu}_0 \in W_2(\R^2)$. Then there exists a time $T \in (0, \infty]$ and a unique classical solution 
    \begin{align*}
        (\rho,\nu)^{\top} \in  C([0,T), H^2(\R^2,\R)^2) \cap  C^1([0,T), L^2(\R^2,\R)^2)    
    \end{align*}
    of \eqref{e:phys_pert_eq} with initial conditions $(\rho(0),\nu(0)) = (\rho_0,\nu_0)$, satisfying 
    \begin{align*}
    (\hat{\rho},\hat{\nu})\in  C([0,T),W_2(\R^2)^2) \cap C^1([0,T),W(\R^2)^2).
    \end{align*}
     Moreover, $T$ is maximal in the sense that if $T < \infty$ then
    \begin{align} \label{e:blow_up}
        \underset{t\uparrow T}{\limsup}\|(\hat{\rho}(t),\hat{\nu}(t))\|_{W_1(\R^2)^2} = \infty.
    \end{align}
\end{theorem}
\begin{proof}
The proof is carried out in \hyperref[app:1]{appendix~\ref*{app:1}}.
\end{proof}

A notable difference between the dynamics for $\rho$ and $\nu$ 
is that the equation for $\rho$ in \eqref{e:phys_pert_eq} has a damping term $-2\sigma \rho$ whereas the equation for $\nu$ is lacking a corresponding term of the form $-\nu$. This leads to difficulties when working directly with the formulation \eqref{e:phys_pert_eq} to close a nonlinear argument, as logarithmic terms appear when bounding the Duhamel formula for the phase $\nu$; see also the decay rates in \eqref{e:decay_rates_1}. To overcome this issue, we note that the right-hand side of the equation \eqref{e:phys_pert_eq} does not depend on $\nu$ itself, but only on its spatial derivatives. Due to this structure, we obtain a closed system when working only with the local wavenumber $\nabla \nu$ and eliminating the phase variable $\nu$ from the system. Going to Fourier space, the resulting equation for $\mathbf{u} \coloneqq (\hat{\rho},\iu k_1 \hat{\rho}, \iu k_1 \hat{\nu}, \iu k_2 \hat{\rho}, \iu k_2 \hat{\nu})^{\top}$, where we slightly abused notation, becomes
\begin{align} \label{e:fourier_pert_eq_nonu}
\mathbf{u}_t = L\mathbf{u}+\mathcal{N}(\mathbf{u},\mathbf{k}),
\end{align}
where $L$ is the upper block triangular matrix given by
\begin{align} \label{e:operator_L}
   L(\mathbf{k}) \coloneqq \begin{pmatrix}
        -|\mathbf{k}|^2-2\sigma & V(\mathbf{k}) \\
        0_{4 \times 1} & \mathbb{L}(\mathbf{k})
    \end{pmatrix}, \qquad \mathbb{L}(\mathbf{k}) \coloneqq \begin{pmatrix} \Tilde{L}(\mathbf{k}) & 0_{2\times 2} \\ 0_{2 \times 2} & \Tilde{L}(\mathbf{k})\end{pmatrix}, 
\end{align}
 and nonlinearity
 \begin{align*}
     \mathcal{N}(\mathbf{k})=(\hat{f}_1(\mathbf{u}(\mathbf{k})),\iu k_1 \hat{f}_1(\mathbf{u}(\mathbf{k})),\iu k_1 \hat{f}_2(\mathbf{u}(\mathbf{k})),\iu k_2 \hat{f}_1(\mathbf{u}(\mathbf{k})),\iu k_2 \hat{f}_2(\mathbf{u}(\mathbf{k}))^\top.
 \end{align*}
Here, we abbreviated $V(\mathbf{k}) \coloneqq (c_1-2a,-a\iu k_1-2, c_2, -\iu a k_2)$ and
\begin{align} \label{e:f_1_hat_f_2_hat}
    \begin{aligned}
    \begin{split} 
        \hat{f}_1(\mathbf{u}) =& \, (2\pi)^{-2}\big( -2\sigma u_1* u_1 +u_2*u_2 + u_4*u_4 -u_3*u_3-u_5*u_5\\
        & -2a u_2*u_3-2a u_4*u_5\big)-\sigma \hat{h}(u_1), 
    \end{split}  \\
    \begin{split}
        \hat{f}_2(\mathbf{u}) =& \,  (2\pi)^{-2}\big(-2 b\sigma u_1 * u_1  +a u_2*u_2  +a u_4*u_4-a u_3*u_3-au_5*u_5  \\
        &+ 2u_2*u_3+2u_4*u_5\big) -b \sigma \hat{h}(u_1),
    \end{split}
    \end{aligned}
\end{align}
as well as the higher-order term $\smash{\hat{h}(u_1) \coloneqq \sum_{j=3}^\infty \frac{a_j}{(2\pi)^j} u_1^{*j}}$. We note that the operators $\Tilde{L}$ and $L$ are generators of $C_0$-semigroups:
\begin{lemma} \label{lem:semigroup_generation}
    The operators $\Tilde{L}: W(\R^2)_2^2 \rightarrow W(\R^2)^2$ and $L: W(\R^2)_2^5 \rightarrow W(\R^2)^5$ generate analytic $C_0$-semigroups on $W(\R^2)^2$ and $W(\R^2)^5$, respectively. These are again matrix-multiplication operators given by $\left(\eu^{\Tilde{L}t}\mathbf{u}\right)(\mathbf{k})=\eu^{\Tilde{L}(\mathbf{k})t}\mathbf{u}(\mathbf{k})$ and $\left(\eu^{Lt}\mathbf{u} \right)(\mathbf{k})=\eu^{L(\mathbf{k})t}\mathbf{u}(\mathbf{k})$.
\end{lemma}
\begin{proof}
The proof is carried out in \hyperref[app:1]{appendix~\ref*{app:1}}.
\end{proof}
As a corollary of \hyperref[thm:local_existence]{Theorem~\ref*{thm:local_existence}} we obtain a mild solution to the extended system \eqref{e:fourier_pert_eq_nonu}.
\begin{corollary} \label{cor:local_existence}
    Let $(\rho, \nu)$ be the solution to \eqref{e:phys_pert_eq} with initial data $(\hat{\rho}_0,\hat{\nu}_0) \in W_2(\R^2)^2$ obtained in \hyperref[thm:local_existence]{Theorem~\ref*{thm:local_existence}}. Then $\mathbf{u} \coloneqq (\hat{\rho},\iu k_1 \hat{\rho}, \iu k_1 \hat{\nu}, \iu k_2 \hat{\rho}, \iu k_2 \hat{\nu})^{\top}$ lies in $C([0,T),W_1(\R^2)^5)$ and is a mild solution to \eqref{e:fourier_pert_eq_nonu} with initial data $\mathbf{u}(0) = (\hat{\rho}_0,\iu k_1 \hat{\rho}_0, \iu k_1 \hat{\nu}_0, \iu k_2 \hat{\rho}_0, \iu k_2 \hat{\nu}_0)^{\top}$.
\end{corollary}
\begin{proof}
The proof is carried out in \hyperref[app:1]{appendix~\ref*{app:1}}.
\end{proof}

\begin{remark}
    Our way of expressing the perturbed solution~\eqref{e:perturbed_ansatz} differs from the one adopted in \cite{van_harten_modulated_1995}. There, the perturbed solution is written as
    \begin{align*}
        A = a_0(1+\varrho)\eu^{\iu(\kappa x+\Omega_0 t + \upsilon)}.
    \end{align*}
    Both approaches lead to the same linear behaviour of $\varrho$ and $\upsilon$, but ours has the advantage that the resulting equation is semilinear. Moreover, switching to a co-moving frame is not necessary to make our analysis work. Yet it keeps our results more comparable to \cite{van_harten_modulated_1995}.
\end{remark}

\section{Spectral analysis} \label{sec:spectral_analysis}
We study the spectrum of the linearization $L$ from \eqref{e:operator_L} about the periodic roll wave $A_{\textnormal{rw}}(\kappa)$ for $\kappa \in (-1,1) \setminus \{0\}$. We begin with arbitrary parameters $a$, $b \in \R$. As a matrix multiplication operator the spectrum of $L\colon W_2(\R^2)^5 \subseteq W(\R^2)^5 \rightarrow W(\R^2)^5$ decomposes as
\begin{align*}
    \sigma_{W(\R^2)^5}(L) = \overline{\bigcup_{\mathbf{k} \in \R^2} \sigma(L(\mathbf{k}))},
\end{align*}
cf. \cite[Chapter IX]{engel_operator_1995_long}. Due to its upper-triangular block-structure, the spectrum of $L(\mathbf{k})$ is given by $\{-|\mathbf{k}|^2-2\sigma\} \cup \sigma(\Tilde{L}(\mathbf{k}))$. Hence, recalling that $\sigma(\kappa)=(a_0(\kappa)/\kappa)^2>0$, we see that $-|\mathbf{k}|^2-2\sigma < 0$ for all $\mathbf{k}\in\R^2$, and so unstable eigenvalues can only come from the spectrum of $\Tilde{L}(\mathbf{k})$. The eigenvalues of the matrix $\Tilde{L}(\mathbf{k})$ are given by
\begin{align} 
\begin{aligned} \label{e:definition_lambda_curves}
    \lambda_1(\mathbf{k}) &\coloneqq -|\mathbf{k}|^2+\iu (c_1-2a) k_1 + \iu c_2 k_2 + \sigma (\omega(\mathbf{k}) -1), \\
    \lambda_2(\mathbf{k}) &\coloneqq -|\mathbf{k}|^2+\iu (c_1-2a) k_1 + \iu c_2 k_2 - \sigma (\omega(\mathbf{k}) +1),
\end{aligned}
\end{align}
with 
\begin{align*}
    \gamma(\mathbf{k}) \coloneqq \frac{a|\mathbf{k}|^2-2\iu k_1}{\sigma} \quad \textnormal{and} \quad \omega(\mathbf{k}) \coloneqq \sqrt{1-\gamma(\mathbf{k})^2-2b\gamma(\mathbf{k})}.
\end{align*}
The square root in the definition of $\omega$ is to be understood as the principal branch of the complex square root. We remark that while the eigenvalues of $\Tilde{L}(\mathbf{k})$ have local analytic parametrizations, the curves $\lambda_1(\mathbf{k})$ and $\lambda_2(\mathbf{k})$ might not be analytic, especially since the numbering in \eqref{e:definition_lambda_curves} is a priori artificial. Indeed, the curves $\lambda_1$ and $\lambda_2$ are analytic only as long as the expression $1-\gamma(\mathbf{k})^2-2b\gamma(\mathbf{k})$ in the definition of $\omega$ stays away from the branch cut of the complex square root, i.e., on $\R^2 \setminus \Gamma$, where $\Gamma \coloneqq \{\mathbf{k} \in \R^2\colon 1-\gamma(\mathbf{k})^2-2b\gamma(\mathbf{k}) \in (-\infty,0]\}$. 

By definition of $\omega$ we now have that $\real(\omega) \geq 0$. Thus, one readily sees that $\real (\lambda_1) \geq \real (\lambda_2)$ and $\lambda_1(\mathbf{k})$, $\lambda_2(\mathbf{k})$ are distinct whenever $\omega(\mathbf{k}) \neq 0$. Moreover, it holds $\real (\lambda_2(\mathbf{k})) = -|\mathbf{k}|^2-\sigma (\real(\omega(\mathbf{k})) + 1) \leq -\sigma < 0$ and so $\lambda_2$ is left of the imaginary axis and uniformly bounded away from it. Hence, for spectral stability and instability considerations, it is enough to only investigate $\lambda_1$. 

Note that at the point $\mathbf{k}=(0,0)$ we always have the neutral eigenvalue $\lambda_1(0,0)=0$ stemming from translational invariance. Moreover, one readily computes that $\nabla \lambda_1 (0,0)=\iu(c_1-2a+2b,c_2)^\top$. For the remainder of the paper, we thus set 
\begin{align*}
    \boxed{\mathbf{c}\coloneqq (2(a-b),0),}
\end{align*}
which ensures
\begin{align} \label{e:nabla_lambda_vanish}
    \nabla \lambda_1 (0,0)=(0,0)^\top.
\end{align}

\subsection{Instability mechanisms}

We argue that the Busse balloon \eqref{e:busse_balloon} and the destabilization mechanisms (long- or shortwave destabilization) for the planar Ginzburg-Landau equation coincide with those of the one-dimensional case.

\begin{lemma} \label{lem:eckhaus}
    Let $a$, $b \in \R$, $\kappa \in (-1,1)\setminus \{0\}$ and $L(\kappa)\colon W_2(\R^2)^5 \subseteq W(\R^2)^5 \rightarrow W(\R^2)^5$ as in \eqref{e:operator_L}. If $1+ab \leq 0$, then $L(\kappa)$ is spectrally unstable for all $\kappa \in (-1,1)\setminus \{0\}$. If $1+ab > 0$, then there exists a $\kappa_0 \in (0,1)$, such that if
    \begin{itemize}
        \item $|\kappa| > \kappa_0$, then $L(\kappa)$ is spectrally unstable.
        \item $|\kappa| \leq \kappa_0$, then $L(\kappa)$ is marginally spectrally stable.
    \end{itemize}
    Moreover, if $(a,b) \in \mathcal{A}_{\textnormal{l}}$ (or $\mathcal{A}_{\textnormal{s}}$), then the spectrum of $L(\kappa)$ undergoes a longwave (respectively shortwave) destabilization as $|\kappa|$ crosses $\kappa_0$ from below.
\end{lemma}

\begin{proof}
The proof is carried out in \hyperref[app:2]{appendix~\ref*{app:2}}. \end{proof}

\begin{remark} \label{rem:boundary_cases}
    We omitted the boundary cases $\kappa = \pm 1$ and $\kappa = 0$ in \hyperref[lem:eckhaus]{Lemma~\ref*{lem:eckhaus}} as the derivation of the perturbation equation $\eqref{e:phys_pert_eq}$ and hence the linearization \eqref{e:operator_L} are no longer valid. One can treat these special values separately. The case $\kappa = \pm 1$ corresponds to the trivial solution $A_{\textnormal{rw}}\equiv 0$ and one readily verifies that it is spectrally unstable for all values of $a$, $b \in \R$. For the case $\kappa = 0$, corresponding to the spatially constant solution $A_{\textnormal{rw}}(\mathbf{x},t)=\eu^{-\iu b t}$, one recovers spectral instability for $1+ab<0$ and diffusive spectral stability for $1+ab>0$. In the boundary situation $1+ab=0$, these waves remain spectrally stable; however, one can directly verify that the spectral touching of the imaginary axis at the origin now happens in a quartic tangency.
\end{remark}

\subsection{Spectrum at the Eckhaus boundary in case of a shortwave destabilization}

We now zoom in on the situation at the Eckhaus boundary in case of a shortwave destabilization, i.e., from now on we take
\begin{align*}
    \boxed{(a, b) \in \mathcal{A}_{\textnormal{s}}, \quad \textnormal{ and } \quad |\kappa| = \kappa_0.}    
\end{align*}
Due to \hyperref[lem:eckhaus]{Lemma~\ref*{lem:eckhaus}} and the analysis carried out in \cite{van_harten_modulated_1995} we know that the spectrum of $L(\kappa)$ destabilizes as $|\kappa|$ passes through $\kappa_0$ from below, and begins to breach the imaginary axis at the points $(\pm k_{\textnormal{c}},0)$ for some $k_{\textnormal{c}}=k_{\textnormal{c}}(a,b)>0$, whereas the touching at $(0,0)$ stays marginally stable. At the critical threshold $\kappa = \kappa_0(a,b)$ it holds $\real(\lambda_1(\mathbf{k})) \leq 0$ for all $\mathbf{k} \in \R^2$ and $\real(\lambda_1(\mathbf{k})) = 0$ if and only if $\mathbf{k}=(0,0)$ or $\mathbf{k}=(\pm k_{\textnormal{c}},0)$. We will denote those distinguished points by 
\begin{align*}
    \boxed{\mathbf{0}\coloneqq (0,0), \quad \textnormal{ and } \quad \mathbf{k}_{\textnormal{c}} \coloneqq (k_{\textnormal{c}},0).}    
\end{align*}
We first show that, locally around the critical modes, there exists a transform that separates the critical spectral curve $\lambda_1$ from the remaining, stable spectrum.
\begin{lemma} \label{lem:transform}
    Let $(a, b) \in \mathcal{A}_{\textnormal{s}}$ and $\kappa_0(a,b)>0$ be at the Eckhaus boundary. Then there exists $r_0 >0$ and $S \in \mathcal{C}^1(B_{r_0}(\mathbf{0}) \cup B_{r_0}(\pm \mathbf{k}_{\textnormal{c}}),GL_5(\C))$ with $S(-k)=\overline{S(k)}$, such that $L(\mathbf{k})$ can be block-diagonalized as
\begin{align*}
    L(\mathbf{k}) = S(\mathbf{k})^{-1} \textnormal{diag}(\lambda_1,\lambda_1,\Lambda_\textnormal{s})(\mathbf{k})S(\mathbf{k})
\end{align*}
 for $\mathbf{k} \in B_{r_0}(\mathbf{0}) \cup B_{r_0}(\pm\mathbf{k}_{\textnormal{c}})$, where $\Lambda_\textnormal{s} \in \mathcal{C}^1(B_{r_0}(\mathbf{0}) \cup B_{r_0}(\pm \mathbf{k}_{\textnormal{c}}),\C^{3 \times 3})$ has the eigenvalues $-|\mathbf{k}|^2-2\sigma < 0$ and $\lambda_2(\mathbf{k})$ (with $\real(\lambda_2(\mathbf{k}))<0$) that are distinct from $\lambda_1(\mathbf{k})$ and uniformly bounded away from the imaginary axis.
\end{lemma}
\begin{proof}
    The proof is carried out in \hyperref[app:2]{appendix~\ref*{app:2}}.
\end{proof}
We now collect some further properties of the critical, marginally stable eigenvalue curve $\lambda_1(\kappa_0)$. First, we verify that the touching of the imaginary axis at those three points happens in a quadratic tangency.
\begin{lemma}[Diffusive touchings] \label{lem:quadratic_touchings}
    Let $(a, b) \in \mathcal{A}_{\textnormal{s}}$ and $\kappa_0(a,b)>0$ be at the Eckhaus boundary.  Then there exist $r_0>0$ and $C, C_0 > 0$ such that
    \renewcommand{\arraystretch}{1.3}
    \begin{align*}
    \centering
    \begin{tabular}{ l l }
    $\real(\lambda_1(\mathbf{k})) \leq -C|\mathbf{k}|^2,$ & $\text{ for all } \mathbf{k} \in B_{r_0}(\mathbf{0}),$ \\ 
    $\real(\lambda_1(\mathbf{k})) \leq -C|\mathbf{k} - (\pm \mathbf{k}_{\textnormal{c}})|^2,$ & $\text{ for all } \mathbf{k} \in B_{r_0}( \pm \mathbf{k}_{\textnormal{c}})$,
    \end{tabular}
    \end{align*}
    \renewcommand{\arraystretch}{1}
    and $\real(\lambda_1(\mathbf{k})) \leq -C_0$ for all $\mathbf{k} \in \R^2 \setminus \{B_{r_0}(\mathbf{0}) \cup B_{r_0}( \pm \mathbf{k}_{\textnormal{c}}) \}$.
 \end{lemma}
\begin{proof}
The proof is carried out in \hyperref[app:2]{appendix~\ref*{app:2}}. \end{proof}

Next, we establish that the group velocities at $\mathbf{k}=(\pm \mathbf{k}_{\textnormal{c}})$ and $\mathbf{k}=\mathbf{0}$ differ. 

\begin{lemma}[Difference in group velocities] \label{lem:group_velocities}
    Let $(a, b) \in \mathcal{A}_{\textnormal{s}}$ and $\kappa_0(a,b)>0$ be at the Eckhaus boundary. Then it holds 
    \begin{align} \label{e:group_velocities}
        \restr{\partial_{l_1}\left( \imag(\lambda_1(\mathbf{k}-\mathbf{l}))+\imag(\lambda_1(\mathbf{l}))\right)}{(\mathbf{k},\mathbf{l})=((\pm \mathbf{k}_{\textnormal{c}}),\mathbf{0})} \neq 0.
    \end{align}
    In particular, for $r_0$ small enough, there exists $C > 0$ such that
    \begin{align} \label{e:velocity_difference_lower_bound}
    |\partial_{l_1}\left( \imag(\lambda_1(\mathbf{k}-\mathbf{l}))+\imag(\lambda_1(\mathbf{l}))\right)| \geq C
    \end{align}
    for all $\mathbf{k} \in B_{r_0}(\pm \mathbf{k}_{\textnormal{c}})$ and $\mathbf{l} \in B_{r_0}(\mathbf{0})$.
\end{lemma}

\begin{proof}
The proof is carried out in \hyperref[app:2]{appendix~\ref*{app:2}}. \end{proof}

The preceding Lemma will be crucial for our analysis, as \eqref{e:group_velocities} can be thought of as a non-stationary phase condition ruling out space-resonances. This will allow us to perform an integration by parts when bounding oscillatory integrals in the nonlinear argument. Essentially, it shows that two wavepackets with frequencies respectively localized around the critical modes $\mathbf{k}=\mathbf{0}$ and $\mathbf{k}=\pm \mathbf{k}_{\textnormal{c}}$ travel with different speeds. Thus, for large enough times, their nonlinear interactions will become increasingly weak and exhibit higher decay.

\section{Semigroup decomposition} \label{sec:semigroup_decomposition}
We are interested in the dynamics of the perturbed periodic roll waves at the Eckhaus boundary in case of a non-sideband destabilization. We want to isolate the critical dynamics associated with spectrum touching the imaginary axis near $\mathbf{k}=\mathbf{0}$ and $\mathbf{k}=\pm \mathbf{k}_{\textnormal{c}}$ from exponentially damped behaviour. This will be done by decomposing the solution $\mathbf{u}$ from \hyperref[cor:local_existence]{Corollary~\ref*{cor:local_existence}} on the linear level using mode filters. 

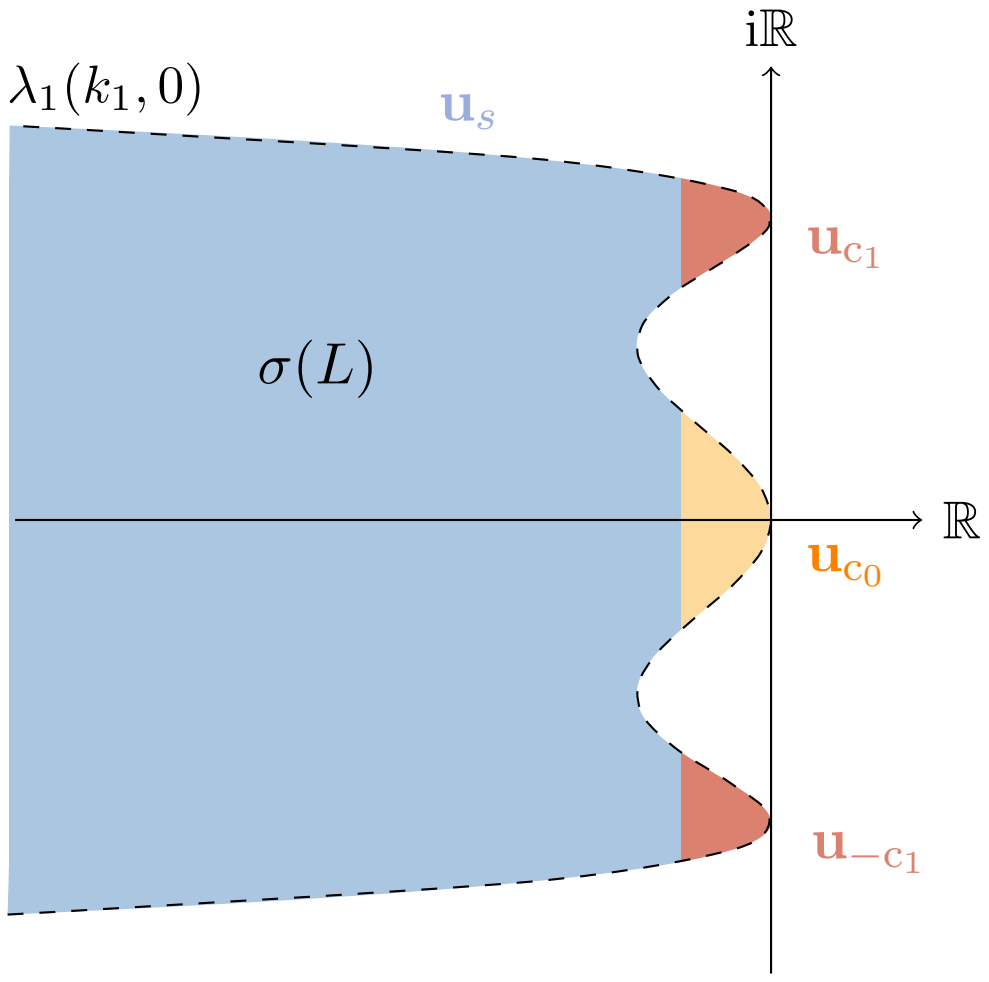
\begin{figure} 
\centering
\begin{tikzpicture}
  
    \fill[scale=2, domain=1.13:1.305, smooth, variable=\y, figblue]  plot ({-3*\y*\y*(\y-1)*(\y-1)*(\y+1)*(\y+1)}, {\y}) -- (-2.52,1.13) -- cycle;
  \fill[scale=2, domain=0.7672:1.132, smooth, variable=\y, figred]  plot ({-3*\y*\y*(\y-1)*(\y-1)*(\y+1)*(\y+1)}, {\y}) -- cycle;
  \draw[scale=2, domain=0.36:0.77, smooth, variable=\y, figblue]  plot ({-3*\y*\y*(\y-1)*(\y-1)*(\y+1)*(\y+1)}, {\y});
  \fill[scale=2, domain=-0.364:0.364, smooth, variable=\y, figorange]  plot ({-3*\y*\y*(\y-1)*(\y-1)*(\y+1)*(\y+1)}, {\y}) -- cycle;
  \draw[scale=2, domain=-0.77:-0.36, smooth, variable=\y, figblue]  plot ({-3*\y*\y*(\y-1)*(\y-1)*(\y+1)*(\y+1)}, {\y});
  \fill[scale=2, domain=-1.132:-0.7672, smooth, variable=\y, figred]  plot ({-3*\y*\y*(\y-1)*(\y-1)*(\y+1)*(\y+1)}, {\y}) -- cycle;
  \fill[scale=2, domain=-1.305:-1.13, smooth, variable=\y, figblue]  plot ({-3*\y*\y*(\y-1)*(\y-1)*(\y+1)*(\y+1)}, {\y}) --(-2.52,-1.13) -- cycle;
  
  \fill[scale=2, domain=1.13:1.305, smooth, variable=\y, figblue] (-2.52,1.131) -- (-2.52,-1.131) -- (-0.30,-1.131) -- (-0.30,1.131) -- cycle;
  \fill[scale=2, domain=0.29:0.77, smooth, variable=\y, white]  plot ({-3*\y*\y*(\y-1)*(\y-1)*(\y+1)*(\y+1)}, {\y}) -- cycle;
    \fill[scale=2, domain=-0.77:-0.29, smooth, variable=\y, white] plot ({-3*\y*\y*(\y-1)*(\y-1)*(\y+1)*(\y+1)}, {\y}) -- cycle;
    
    \draw[scale=2, domain=-1.305:1.305, smooth, dashed, variable=\y, black]  plot ({-3*\y*\y*(\y-1)*(\y-1)*(\y+1)*(\y+1)}, {\y}); 
  

  \node[orange] at (0.5,-0.3) {$\mathbf{u}_{\textnormal{c}_0}$};
  \node[rred] at (0.5,1.8) {$\mathbf{u}_{\textnormal{c}_1}$};
  \node[rred] at (0.65,-2.2) {$\mathbf{u}_{-\textnormal{c}_1}$};
  \node[bblue] at (-2,2.7) {$\mathbf{u}_s$};

  \node[black] at (-3,1) {$\sigma(L)$};
  \node[black] at (-4.4,2.85) {\small $\lambda_1(k_1,0)$};

  \draw[->] (-5, 0) -- (1, 0) node[right] {\small $\R$};
  \draw[->] (0, -3) -- (0, 3) node[above] {\small $\iu \R$};
\end{tikzpicture}
\caption{Schematic plot of the spectrum of $L$. It is shown which functions in the decomposition \eqref{e:decomposition} capture the dynamics of which modes: The function $\mathbf{u}_{\textnormal{c}_0}$ describes the behaviour of critical frequencies around the touching point $\mathbf{0}$, and $\mathbf{u}_{\pm \textnormal{c}_1}$ that of the modes around $\pm \mathbf{k}_{\textnormal{c}}$. The remainder $\mathbf{u}_\textnormal{s}$ captures modes belonging to the spectrum away from the imaginary axis. On a linear level, these are expected to be exponentially decaying.}  \label{fig:decomposition}
\end{figure}

Employing \hyperref[lem:transform]{Lemma~\ref*{lem:transform}} we first define the spectral projection $P$ onto the eigenspace corresponding to the critical eigenvalue $\lambda_1$ by setting
\begin{align*}
    P(\mathbf{k}) \coloneqq S(\mathbf{k})^{-1} \textnormal{diag}(1,1,0,0,0) S(\mathbf{k})
\end{align*}
for $\mathbf{k} \in B_{r_0}(\mathbf{0}) \cup B_{r_0}(\pm \mathbf{k}_{\textnormal{c}})$. Let $\chi_{\textnormal{c}_0} \colon \R^2 \rightarrow [0,1]$ be a smooth cut-off function with support in $B_{r_0}(\mathbf{0})$ satisfying $\chi_{\textnormal{c}_0} \equiv 1$ on $B_{r_0/2}(\mathbf{0})$ and $\chi_{\textnormal{c}_0}(-\mathbf{k})=\chi_{\textnormal{c}_0}(\mathbf{k})$ for all $\mathbf{k} \in \R^2$. To capture the behaviour of the critical modes around $\mathbf{k}=\mathbf{0}$ we now define
\begin{align*}
    \mathbf{u}_{\textnormal{c}_0}(\mathbf{k},t)\coloneqq\chi_{\textnormal{c}_0}(\mathbf{k})P(\mathbf{k})\mathbf{u}(\mathbf{k},t)
\end{align*}
for $\mathbf{k} \in \R^2$ and $t \in [0,T]$. Analogously, for the behaviour around the other touching points $\mathbf{k}=\pm \mathbf{k}_{\textnormal{c}}$, we define $\chi_{\pm \textnormal{c}_1}(\mathbf{k})\coloneqq \chi_{\textnormal{c}_0}(\mathbf{k} \mp \mathbf{k}_{\textnormal{c}})$ and set
\begin{align*}
    \mathbf{u}_{\pm \textnormal{c}_1}(\mathbf{k},t)&\coloneqq \chi_{\pm \textnormal{c}_1}(\mathbf{k})P(\mathbf{k})\mathbf{u}(\mathbf{k},t)
\end{align*}
for $\mathbf{k} \in \R^2$ and $t \in [0,T]$. 
Finally, we define the complementary mode filter for the non-critical modes by
\begin{align*}
    P_\textnormal{s}(\mathbf{k}) \coloneqq 1- \chi_{\textnormal{c}_0}(\mathbf{k}) P(\mathbf{k})- \chi_{\textnormal{c}_1}(\mathbf{k})P(\mathbf{k})- \chi_{-\textnormal{c}_1}(\mathbf{k})P(\mathbf{k})
\end{align*}
and set
\begin{align*}
    \mathbf{u}_{\textnormal{s}}(\mathbf{k},t) \coloneqq P_{\textnormal{s}}(\mathbf{k})\mathbf{u}(\mathbf{k},t)
\end{align*}
for all $\mathbf{k} \in \R^2$ and  $t \in [0,T]$. We arrive at the decomposition
\begin{align} \label{e:decomposition}
    \mathbf{u}(\mathbf{k},t)=\mathbf{u}_{\textnormal{c}_0}(\mathbf{k},t)+\mathbf{u}_{\textnormal{c}_1}(\mathbf{k},t)+\mathbf{u}_{-\textnormal{c}_1}(\mathbf{k},t)+\mathbf{u}_{\textnormal{s}}(\mathbf{k},t)  
\end{align}
for all $\mathbf{k} \in \R^2$ and  $t \in [0,T]$, see also \hyperref[fig:decomposition]{Fig.~\ref*{fig:decomposition}}.

In order to close a nonlinear iteration argument, we will exploit additional decay stemming from oscillations in frequency. In this light, it will be advantageous not to work with $\mathbf{u}_{\textnormal{c}_0}$ and $\mathbf{u}_{\pm \textnormal{c}_1}$ directly, but instead consider
\begin{align*}
    \mathbf{w}_{\textnormal{c}_0}(\mathbf{k},t) \coloneqq \eu^{-\iu \imag(\lambda_1(\mathbf{k}))t}\mathbf{u}_{\textnormal{c}_0}(\mathbf{k},t)
\end{align*}
and
\begin{align*}
    \mathbf{w}_{\pm \textnormal{c}_1}(\mathbf{k},t) \coloneqq \eu^{-\iu \imag(\lambda_1(\mathbf{k}))t}\mathbf{u}_{\pm \textnormal{c}_1}(\mathbf{k},t)
\end{align*}
for $\mathbf{k} \in \R^2$ and  $t \in [0,T]$. Since $\mathbf{u}$ is a mild solution to \eqref{e:fourier_pert_eq_nonu}, we may use \hyperref[lem:semigroup_generation]{Lemma~\ref*{lem:semigroup_generation}} to write down the variation of constants formula
\begin{align*}
    \mathbf{u}(\mathbf{k},t)= \eu^{L(\mathbf{k})t}\mathbf{u}(0)+\int_0^t\eu^{L(\mathbf{k})(t-s)}\mathcal{N}(\mathbf{u}(s),\mathbf{k}) \ds
\end{align*}
for $\mathbf{k} \in \R^2$ and  $t \in [0,T]$. From this we readily obtain the Duhamel formulations
\begin{align} \label{e:duhamel_formulations}
    \begin{aligned}
    \mathbf{w}_{\textnormal{c}_0}(\mathbf{k},t) &= \eu^{\real{\lambda_1(\mathbf{k})}t} \mathbf{u}_{\textnormal{c}_0}(0) +\int_0^t\eu^{\real{\lambda_1(\mathbf{k})}(t-s)}\mathcal{N}_{\textnormal{c}_0}(\mathbf{k},s) \ds,\\
    \mathbf{w}_{\pm \textnormal{c}_1}(\mathbf{k},t) &= \eu^{\real{\lambda_1(\mathbf{k})}t} \mathbf{u}_{\pm \textnormal{c}_1}(0) +\int_0^t\eu^{\real{\lambda_1(\mathbf{k})}(t-s)}\mathcal{N}_{\pm \textnormal{c}_1}(\mathbf{k},s) \ds,\\
    \mathbf{u}_{\textnormal{s}} (\mathbf{k},t) &= P_{\textnormal{s}}(\mathbf{k})\eu^{L(\mathbf{k})t}\mathbf{u}(0) +\int_0^tP_{\textnormal{s}}(\mathbf{k})\eu^{L(\mathbf{k})(t-s)}\mathcal{N}(\mathbf{k},s) \ds,
    \end{aligned}
\end{align}
where we denoted
\begin{align} \label{e:nonlinearities_for_ciritical_modes}
\begin{aligned}
    \mathcal{N}_{\textnormal{c}_0}(\mathbf{k},s) &\coloneqq \eu^{-\iu \imag (\lambda_1(\mathbf{k}))s} \chi_{\textnormal{c}_0}(\mathbf{k})P(\mathbf{k})\mathcal{N}(\mathbf{u}(s),\mathbf{k}), \\
     \mathcal{N}_{\pm \textnormal{c}_1}(\mathbf{k},s) &\coloneqq \eu^{-\iu \imag (\lambda_1(\mathbf{k}))s} \chi_{\pm \textnormal{c}_1}(\mathbf{k})P(\mathbf{k})\mathcal{N}(\mathbf{u}(s),\mathbf{k}) 
\end{aligned}
\end{align}
for all $\mathbf{k} \in \R^2$ and  $s \in [0,T]$.

\subsection{Decomposition estimates: linear part} \label{sec:decomposition_estimates_linear}
The goal of this section is to obtain decay estimates for the linear evolution associated with \eqref{e:duhamel_formulations}. As a consequence of \hyperref[lem:quadratic_touchings]{Lemma~\ref*{lem:quadratic_touchings}}, which establishes that the spectral touching of the imaginary axis happens in a quadratic tangency, we recover diffusive decay on the linear level for the critical modes. The non-critical frequencies, on the other hand, experience exponential decay.
\begin{lemma} \label{lem:linear_decay}
    Let $r_0$ be from \hyperref[lem:transform]{Lemma~\ref*{lem:transform}}. There exists $C > 0$ and $\mu > 0$ such that
    \begingroup 
    \renewcommand{\arraystretch}{1.5}
    \begin{center}
    \begin{tabular}{ l l }
   $ \left| \eu^{\real(\lambda_1(\mathbf{k}))t} \right| \leq C \eu^{-\mu|\mathbf{k}|^2t},$ & $\text{for all } \mathbf{k} \in B_{r_0}(\mathbf{0}) \text{ and }$ \\ 
 $\left| \eu^{\real(\lambda_1(\mathbf{k}))t} \right| \leq C \eu^{-\mu|\mathbf{k}\mp \mathbf{k}_{\textnormal{c}}|^2t},$ & $\text{for all } \mathbf{k} \in B_{r_0}(\pm \mathbf{k}_{\textnormal{c}})$
    \end{tabular}
    \end{center}
    \endgroup
\noindent for $t\geq 0$. Furthermore, there exist $\theta > 0$ and $\eps > 0$ such that 
    \begin{align}\label{e:linear_decay_remainder}
       \left\|P_\textnormal{s}(\mathbf{k})\eu^{L(\mathbf{k})t}\right\| \leq C \eu^{-\theta t-\eps|\mathbf{k}|^2t}
    \end{align}
    for all $t\geq 0$ and $\mathbf{k} \in \R^2$.
\end{lemma}
\begin{proof}
    The estimates on $\eu^{\real{\lambda_1}(k)t}$ follow immediately from \hyperref[lem:quadratic_touchings]{Lemma~\ref*{lem:quadratic_touchings}}. We show  \eqref{e:linear_decay_remainder}. We first consider $\mathbf{k} \in B \coloneqq \overline{B_{r_0/2}(\mathbf{0})\cup B_{r_0/2}(\pm \mathbf{k}_{\textnormal{c}})}$ and proceed as in \cite[Lemma A.1]{hilder_nonlinear_2023}. Note that on $B$ it holds
    \begin{align*}
        P_\textnormal{s}(\mathbf{k})\eu^{L(\mathbf{k})t} &= S(\mathbf{k})^{-1} \textnormal{diag}(0,0,\eu^{\Lambda_\textnormal{s}(\mathbf{k})t})S(\mathbf{k}).
    \end{align*}
    The eigenvalues of $\Lambda_\textnormal{s}(\mathbf{k})$ are given by $-|\mathbf{k}|^2-2\sigma$ and the double eigenvalue $\lambda_2(\mathbf{k})$, which are uniformly bounded away from the imaginary axis.  Since the set $B$ is compact, we find $\eps > 0$ small enough such that the eigenvalues of $\Lambda_\textnormal{s}(
    \mathbf{k})+\eps |\mathbf{k}|^2$ are still uniformly bounded away from the imaginary axis, say with distance $\Tilde{\theta}_1 > 0$. Moreover, as $\Lambda_\textnormal{s}$ is continuous in $\mathbf{k}$, the map $\mathbf{k} \mapsto \|\Lambda_\textnormal{s}(\mathbf{k})\|$ is bounded on $B$. Thus, by \cite[A-III, §7]{arendt_one-parameter_1986}
    the matrix multiplication operator $f \mapsto (\Lambda_s+\eps |\, \cdot \,|^2)f$ generates a $C_0$-semigroup $(T(t))_{t\geq0}$ on $C(B,\C^3)$, which is given by
    \begin{align*}
        (T(t)f)(\mathbf{k}) = \eu^{(\Lambda_\textnormal{s}(\mathbf{k})+\eps |\mathbf{k}|^2)t}f(\mathbf{k}), \quad \mathbf{k} \in B.
    \end{align*}
    Moreover, by \cite[A-III, Corollary 7.3]{arendt_one-parameter_1986}, its growth bound coincides with its spectral bound $-\Tilde{\theta}_1$. In particular, by \cite[Proposition IX.1.3]{engel_operator_1995_long}, we thus find 
    \begin{align*}
         \| \eu^{(\Lambda_\textnormal{s}(\mathbf{k})+\eps |\mathbf{k}|^2) t} \| \lesssim \eu^{-\theta_1 t},
    \end{align*}
    for any $\theta_1 \in (0,\Tilde{\theta}_1)$, implying
    \begin{align} \label{e:bound_on_B}
        \left\|P_\textnormal{s}(\mathbf{k})\eu^{L(\mathbf{k})t} \right\| \leq \| S^{-1}(\mathbf{k}) \| \| \eu^{(\Lambda_\textnormal{s}(\mathbf{k})+\eps |\mathbf{k}|^2)t} \| \| \eu^{-\eps |\mathbf{k}|^2 t} \| \| S(\mathbf{k}) \|  &\lesssim \eu^{-\theta_1 t-\eps |\mathbf{k}|^2 t}
    \end{align}
    for $t \geq 0$ and $\mathbf{k} \in B$. It remains to bound $P_\textnormal{s}(\mathbf{k})\eu^{L(\mathbf{k})t}$ on $J \coloneqq \R^2 \backslash \left(\overline{B_{r_0/2}(\mathbf{0})} \cup \overline{B_{r_0/2}(\pm \mathbf{k}_{\textnormal{c}})}\right)$. As hinted at in the proof of \hyperref[lem:semigroup_generation]{Lemma~\ref*{lem:semigroup_generation}}, one verifies that $L$ is a sectorial operator on $L^1(J,\C^5)$. Hence, by \cite[Section IX, Remark 3.7]{engel_operator_1995_long} it generates a strongly continuous semigroup $(\Tilde{T}(t))_{t\geq 0}$ on $L^1(J,\C^5)$, which is given by
    \begin{align*}
        (\Tilde{T}(t)f)(\mathbf{k}) = \eu^{L(\mathbf{k})t}f(\mathbf{k}), \quad \mathbf{k} \in J.
    \end{align*}
    Again growth- and spectral bounds coincide, cf. \cite[Section IX, Corollary 3.9]{engel_operator_1995_long}. The spectral bound is negative, because $\sigma(L(\mathbf{k}))$ consists of $-|\mathbf{k}|^2-2\sigma$ and the multiplicity two eigenvalues $\lambda_1(\mathbf{k})$ and $\lambda_2(\mathbf{k})$, which on the set $J$ are uniformly bounded away from the imaginary axis. Furthermore it follows from the expressions \eqref{e:definition_lambda_curves} for $\lambda_1(\mathbf{k})$ and $\lambda_2(\mathbf{k})$ that all eigenvalues of $L(\mathbf{k})$ decay like $-|\mathbf{k}|^2$ for large $|\mathbf{k}|$. Hence, upon taking $\eps >0$ small enough, also $L+\eps|\, \cdot \,|^2$ has a negative spectral bound on $J$. Thus the growth bound of $L+\eps|\, \cdot \,|^2$ on $J$ is negative and we obtain as above a $\theta_2 > 0$ such that
    \begin{align*}
        \left\| P_\textnormal{s}(\mathbf{k}) \eu^{L(\mathbf{k})t} \right\| &\lesssim \eu^{-\theta_2 t-\eps |\mathbf{k}|^2t}
    \end{align*}
    for all $t \geq 0$ and $\mathbf{k}\in J$. Combining this estimate with \eqref{e:bound_on_B} the result follows.
\end{proof}
Additionally, we obtain the following decay rates for derivatives of the exponentials.
\begin{lemma} \label{lem:linear_decay_derivative}
    Let $r_0$ be from \hyperref[lem:transform]{Lemma~\ref*{lem:transform}} and $\mu$, $\theta$ as in \hyperref[lem:linear_decay]{Lemma~\ref*{lem:linear_decay}}. There exists $C > 0$ such that
    \begingroup 
    \renewcommand{\arraystretch}{1.5}
    \begin{center}
    \begin{tabular}{ l l }
   $ \left|\partial_{k_1}\left( \eu^{\real(\lambda_1(\mathbf{k}))t} \right)\right| \leq C|\mathbf{k}|t\eu^{-\mu|\mathbf{k}|^2t},$ & $\text{for all } \mathbf{k} \in B_{r_0}(\mathbf{0}),$ \\ 
 $\left|\partial_{k_1}\left( \eu^{\real(\lambda_1(\mathbf{k}))t}\right) \right| \leq C |\mathbf{k}\mp \mathbf{k}_{\textnormal{c}}|t\eu^{-\mu|\mathbf{k}\mp \mathbf{k}_{\textnormal{c}}|^2t},$ & $\text{for all } \mathbf{k} \in B_{r_0}(\pm \mathbf{k}_{\textnormal{c}})$
    \end{tabular}
    \end{center}
    \endgroup
\noindent for all $t \geq 0$, as well as
\begin{align} \label{e:linear_decay_remainder_derivative}
        \left\| \partial_{k_1}\left( P_{\textnormal{s}}(\mathbf{k})\eu^{L(\mathbf{k})t}\right)\right\| \leq C (1+(1+|\mathbf{k}|)t) \eu^{-\theta t-\eps|\mathbf{k}|^2t}
\end{align}
    for all $t\geq 0$ and $\mathbf{k} \in \R^2$.
\end{lemma}
\begin{proof}
    Since $\real(\lambda_1(\mathbf{k}))$ is analytic with $\real(\lambda_1(\mathbf{0}))=0$, we find that  $|\partial_{k_1}\real(\lambda_1(\mathbf{k}))| \lesssim |\mathbf{k}|$ for $\mathbf{k} \in B_{r_0}(\mathbf{0})$. We now compute directly with the aid of \hyperref[lem:linear_decay]{Lemma~\ref*{lem:linear_decay}} that
    \begin{align*}
        \left| \partial_{k_1}\left( \eu^{\real(\lambda_1(\mathbf{k}))t}\right)\right| &= \left| \partial_{k_1}(\real(\lambda_1(\mathbf{k})))t \eu^{\real(\lambda_1(\mathbf{k}))t}\right| \lesssim  |\mathbf{k}|t\eu^{-\mu|\mathbf{k}|^2t}.
    \end{align*}
    Analogously, one proceeds to obtain the bounds for $\mathbf{k} \in B_{r_0}(\pm \mathbf{k}_{\textnormal{c}})$. For the last bound \eqref{e:linear_decay_remainder_derivative} we first consider $\mathbf{k} \in B\coloneqq \overline{B_{r_0/2}(\mathbf{0}) \cup B_{r_0/2}(\pm \mathbf{k}_{\textnormal{c}})}$. We compute
    \begin{align*}
         \left\| \partial_{k_1}\left( P_{\textnormal{s}}(\mathbf{k})\eu^{L(\mathbf{k})t}\right) \right\| =  \left\|\partial_{k_1}\left(S(\mathbf{k})^{-1} \textnormal{diag}(0,0,\eu^{\Lambda_\textnormal{s}(\mathbf{k})t})S(\mathbf{k}) \right) \right\| \lesssim \left\|\eu^{\Lambda_\textnormal{s}(\mathbf{k})t}\right\| +  \left\|\partial_{k_1}\eu^{\Lambda_\textnormal{s}(\mathbf{k})t}\right\|.
    \end{align*}
    For the first summand in the above one finds, as in the proof of \hyperref[lem:linear_decay]{Lemma~\ref*{lem:linear_decay}}, the bound $ \|\eu^{\Lambda_\textnormal{s}(\mathbf{k})t}\| \lesssim \eu^{-\theta t-\eps|\mathbf{k}|^2t}$, whereas for the second term we use the integral representation for the derivative of the matrix exponential to find
    \begin{align*}
        \left\|\partial_{k_1}\eu^{\Lambda_\textnormal{s}(\mathbf{k})t}\right\| =& \, \left\| t \hspace{-4pt} \int_0^1 \hspace{-4pt} \eu^{\Lambda_\textnormal{s}(\mathbf{k})lt}\partial_{k_1}\Lambda_\textnormal{s}(\mathbf{k})\eu^{\Lambda_\textnormal{s}(\mathbf{k})(1-l)t} \dl \right\|
        \lesssim t \left\|\partial_{k_1}\Lambda_\textnormal{s}(\mathbf{k})\right\| \hspace{-4pt} \int_0^1 \hspace{-4pt}  \eu^{-\theta lt-\eps|\mathbf{k}|^2lt}  \eu^{-\theta (1-l)t-\eps|\mathbf{k}|^2(1-l)t} \dl \\
        \lesssim& \, t \eu^{-\theta t-\eps|\mathbf{k}|^2t},
    \end{align*}
    where we used that the entries of $\Lambda_s'$ are continuous and hence bounded on the compact set $B$. For $\mathbf{k} \in J \coloneqq \R^2 \setminus B$ we compute
    \begin{align*}
         \left\| \partial_{k_1}\left( P_{\textnormal{s}}(\mathbf{k})\eu^{L(\mathbf{k})t}\right) \right\| \leq  \left\| \partial_{k_1}P_{\textnormal{s}}(\mathbf{k}) \eu^{L(\mathbf{k})t}\right\| +   \left\| P_{\textnormal{s}}(\mathbf{k}) \partial_{k_1} \eu^{L(\mathbf{k})t}\right\| \lesssim   \left\| \eu^{L(\mathbf{k})t}\right\| +   \left\|\partial_{k_1} \eu^{L(\mathbf{k})t}\right\|.
    \end{align*}
    Again as in the proof of \hyperref[lem:linear_decay]{Lemma~\ref*{lem:linear_decay}}, one finds for $\mathbf{k} \in J$ the uniform bound $\left\| \eu^{L(\mathbf{k})t}\right\| \leq \eu^{-\theta t-\eps|\mathbf{k}|^2t}$. Finally, we estimate
    \begin{align*}
        \left\|\partial_{k_1} \eu^{L(\mathbf{k})t}\right\| =& \, \left\| t\int_0^1\eu^{L(\mathbf{k})lt}\partial_{k_1}\Lambda_\textnormal{s}(\mathbf{k})\eu^{L(\mathbf{k})(1-l)t} \dl \right\| \lesssim t \left\|\partial_{k_1} L(\mathbf{k})\right\| \int_0^1 \hspace{-3pt} \eu^{-\theta lt-\eps|\mathbf{k}|^2lt}  \eu^{-\theta (1-l)t-\eps|\mathbf{k}|^2(1-l)t} \dl \\
        \lesssim& \, (1+|\mathbf{k}|)t \eu^{-\theta t-\eps|\mathbf{k}|^2t}
    \end{align*}
    for $\mathbf{k} \in J$.
\end{proof}


\subsection{Decomposition estimates: nonlinear part} \label{sec:decomposition_estimates_nonlinear}
In this section we establish estimates for the nonlinear terms $\mathcal{N}_{\textnormal{c}_0}$, $\mathcal{N}_{\pm \textnormal{c}_1}$ and $\mathcal{N}$ that appear in the equations \eqref{e:duhamel_formulations} for the components $\mathbf{w}_{\textnormal{c}_0}$, $\mathbf{w}_{\pm \textnormal{c}_1}$ and $\mathbf{u}_\textnormal{s}$, respectively. For brevity of exposition, most of the bounds will be given in terms of the template function $\eta\colon [0,T) \rightarrow [0,\infty)$ defined in \eqref{e:template_function}.

We begin with estimates for the nonlinearity $\mathcal{N}$. Writing it as
\begin{align} \label{e:N_with_F}
    \mathcal{N}(\mathbf{k},s) = \begin{pmatrix}
        F(\mathbf{u}(\mathbf{k},s))_1 \\ \iu k_1 F(\mathbf{u}(\mathbf{k},s)) \\ \iu k_2 F(\mathbf{u}(\mathbf{k},s))
        \end{pmatrix}, \quad \textnormal{ with } \quad F(\mathbf{k},s)\coloneqq\begin{pmatrix}
            \hat{f}_1(\mathbf{u}(\mathbf{k},s))\\\hat{f}_2(\mathbf{u}(\mathbf{k},s))
        \end{pmatrix},
\end{align}
where $\hat{f}_1$ and $\hat{f}_2$ are defined in \eqref{e:f_1_hat_f_2_hat}, we establish the following bounds.
\begin{lemma} \label{lem:F_estimates}
    Let $t \in [0,T)$ with $\eta(t) \leq 1$. There exists a $C>0$ such that the pointwise bounds
    \begin{align} \label{e:N_pointwise}
        |\partial_{k_1}^i\mathcal{N}(\mathbf{k},s)|_{C^5}  &\leq C (1+|\mathbf{k}|)(|F(\mathbf{k},s)|_{\C^2}+\delta_{i1}|\partial_{k_1}F(\mathbf{k},s)|_{\C^2})
    \end{align}
   hold for all $s \in [0,t]$, $\mathbf{k} \in \R^2$ and $i\in \{0,1\}$. Moreover, for $j \in [1,\infty]$, one has the decay estimates
   \begin{align} \label{e:F_norm_estimates}
        \|\partial_{k_1}^iF(s)\|_{j} \leq C \eta(t)^2 (1+s)^{-1+i-\frac{1}{j}}
    \end{align}
    for all $s \in [0,t]$ and $i \in \{0,1\}$.
\end{lemma} 
\begin{proof}
    Estimate \eqref{e:N_pointwise} is a direct consequence of \eqref{e:N_with_F}. We note that, up to constants, each term in ${F=(\hat{f}_1,\hat{f}_2)^{\top}}$ is given either by a convolution of two components of $\smash{\mathbf{u}=(u_1,\dots,u_5)^\top}$ or by the remainder term $\hat{h}(u_1)$. In particular, one has the bound
    \begin{align} \label{e:F_structure_estimate}
        \|\partial_{k_1}^i F(s)\|_j \lesssim \sum_{n, m=1}^5 \|\partial_{k_1}^iu_n(s) * u_m(s)\|_j + \|\partial_{k_1}^i\hat{h}(u_1(s))\|_j.
    \end{align}
    First, using the fact that $\eta(t) \leq 1$, we see that $\hat{h}(u_1(s))$ is of higher-order, as
    \begin{align} \label{e:hat_h_higher_order}
        \|\partial_{k_1}^i\hat{h}(u_1(s))\|_{j}
        \leq& \, \sum_{l=3}^\infty a_l \|\partial_{k_1}^i u_1^{*l}(s)\|_{j} \leq \|\partial_{k_1}^i u_1(s) * u_1(s)\|_j\sum_{l=3}^\infty a_l \|u_1(s)\|_{1}^{l-2} \notag \\
        \leq&\,\|\partial_{k_1}^i u_1(s) * u_1(s)\|_j \sum_{l=3}^\infty a_l ((1+s)^{-1} \eta(t))^{l-2} \lesssim\|\partial_{k_1}^i u_1(s) * u_1(s)\|_j (1+s)^{-1}
    \end{align}
    for all $s \in [0,t]$ and $i \in \{0,1\}$. Therefore, it will suffice to estimate the quadratic convolution terms. Using the decomposition \eqref{e:decomposition} we expand
    \begin{align} \label{e:convolution_decomposition}
        u_n * u_m = (\mathbf{u}_{\textnormal{c}_0}+\mathbf{u}_{\textnormal{c}_1}+\mathbf{u}_{-\textnormal{c}_1}+\mathbf{u}_{\textnormal{s}})_n*(\mathbf{u}_{\textnormal{c}_0}+\mathbf{u}_{\textnormal{c}_1}+\mathbf{u}_{-\textnormal{c}_1}+\mathbf{u}_{\textnormal{s}})_m
    \end{align}
    for any $n$, $m \in \{1,\dots,5\}$. Any convolution containing the non-critical part $\mathbf{u}_\textnormal{s}$ can be directly estimated by 
    \begin{align} \label{e:u_s_convolution_estimate}
        \|\partial_{k_1}^i u_{\textnormal{s},n}(s)*u_m(s)\|_{j} \leq \|\partial_{k_1}^i\mathbf{u}_s(s)\|_{1}\|\mathbf{u}(s)\|_{j}
    \end{align}
     for any $n$, $m \in \{1,\dots,5\}$ and $i\in\{0,1\}$. For convolutions between two critical components, we compute
    \begin{align*}
        |\left(\partial_{k_1}^i u_{\Box,n}*u_{\Circ,m}\right)(\mathbf{k},s)| =& \, \left|\int_{\R^2} \partial_{k_1}^i \left( \eu^{\iu \imag(\lambda_1(\mathbf{k}-\boldsymbol{\xi}))s} w_{\Box,n}(\mathbf{k}-\boldsymbol{\xi},s) \right) u_{\Circ,m}(\boldsymbol{\xi},s) \dxibold \right| \\
        \lesssim& \, \delta_{i1} s |w_{\Box,n}(s)|*|u_{\Circ,m}(s)|(\mathbf{k}) + |\partial_{k_1}^iw_{\Box,n}(s)|*|u_{\Circ,m}(s)|(\mathbf{k})
    \end{align*}
    for $\mathbf{k} \in \R^2$, so that
    \begin{align} \label{e:quadratic_convolution_estimate}
        \|\partial_{k_1}^i u_{\Box,n}(s)*u_{\Circ,m}(s)\|_{j} \lesssim \delta_{i1} s \|\mathbf{u}(s)\|_{1}\|\mathbf{u}(s)\|_{j} + \|\partial_{k_1}^i\mathbf{w}_{\Box}(s)\|_{1}\|\mathbf{u}(s)\|_{j} 
    \end{align}
    for $\Box$, $\Circ \in \{c_0,c_1,-c_1\}$ and $n$, $m \in \{1,\dots,5\}$ and $i \in \{0,1\}$. Gathering the above estimates, we may continue in \eqref{e:F_structure_estimate} by
    \begin{align*}
        \|\partial_{k_1}^iF(s)\|_{j} \lesssim \left(\delta_{i1} s \|\mathbf{u}(s)\|_{1}+\|\partial_{k_1}^i\mathbf{u}_\textnormal{s}(s)\|_{1} +\|\partial_{k_1}^i\mathbf{w}_{\textnormal{c}_0}(s)\|_{1} +\|\partial_{k_1}^i\mathbf{w}_{\textnormal{c}_1}(s)\|_{1} +\|\partial_{k_1}^i\mathbf{w}_{-\textnormal{c}_1}(s)\|_{1}\right) \|\mathbf{u}(s)\|_{j}.
    \end{align*}
    Applying the interpolation estimate $\smash{\|\mathbf{u}(s)\|_{j} \leq \|\mathbf{u}(s)\|_{1}^{1/j}\|\mathbf{u}(s)\|_{\infty}^{1-1/j}}$ and using the definition of $\eta$, one arrives at estimate \eqref{e:F_norm_estimates}.
\end{proof}

We now turn our attention to the nonlinearities $\mathcal{N}_{\textnormal{c}_0}$ and $\mathcal{N}_{\pm \textnormal{c}_1}$. These were defined in \eqref{e:nonlinearities_for_ciritical_modes} and read
\begin{align*}
    \mathcal{N}_{\Box}(\mathbf{k},s) &\coloneqq \eu^{-\iu \imag (\lambda_1(\mathbf{k}))s} \chi_{\Box}(\mathbf{k})P(\mathbf{k})\mathcal{N}(\mathbf{u}(s),\mathbf{k})
\end{align*}
 for $\Box \in \{c_0,c_1,-c_1\}$. Clearly, these can be bounded directly by employing the estimates for $\mathcal{N}$ and $F$ from \hyperref[lem:F_estimates]{Lemma~\ref*{lem:F_estimates}}, yielding
 \begin{align} \label{e:N_c_bad_estimates}
        \|\partial_{k_1}^i\mathcal{N}_{\Box}(s)\|_{j} \leq C\eta(t)^2(1+s)^{-1+i-\frac{1}{j}}
    \end{align}
 for all $s \in[0,t]$, $j \in [1,\infty]$, $i \in \{0,1\}$ and  $\Box \in \{c_0,c_1,-c_1\}$. However, due to the slower linear decay of the critical modes around the points $\mathbf{0}$ and $\pm \mathbf{k}_{\textnormal{c}}$, these decay rates turn out to be insufficient when bounding the variation of constants formulas \eqref{e:duhamel_formulations} to close a nonlinear argument. Therefore, we now refine our estimates for those critical nonlinearities, resorting to different ideas for $\mathcal{N}_{\textnormal{c}_0}$ and $\mathcal{N}_{\pm \textnormal{c}_1}$, respectively. We start with $\mathcal{N}_{\textnormal{c}_0}$.
 
 Note that the first canonical basis vector $\mathbf{e}_1$ is an eigenvector of $L(\mathbf{k})$ to the stable eigenvalue $-|\mathbf{k}|^2-2\sigma$. As $P(\mathbf{k})$ is the projection onto the eigenspace of $L(\mathbf{k})$ associated with the eigenvalue $\lambda_1(\mathbf{k})$ which, by \hyperref[lem:transform]{Lemma~\ref*{lem:transform}}, is distinct from $-|\mathbf{k}|^2-2\sigma$ for $\mathbf{k}\in B_{r_0}(\mathbf{0})\cup B_{r_0}(\pm \mathbf{k}_{\textnormal{c}})$, we find that $P(\mathbf{k})\mathbf{e}_1=0$. In particular, using \eqref{e:N_with_F}, the above expression for our nonlinearities simplifies to
\begin{align} \label{e:extra_k_factor}
\mathcal{N}_\Box(\mathbf{k},s) = \eu^{-\iu \imag(\lambda_1(\mathbf{k}))s} \chi_\Box(\mathbf{k}) P(\mathbf{k})\begin{pmatrix}
       0 \\ \iu k_1 F(\mathbf{u}(\mathbf{k},s)) \\ \iu k_2 F(\mathbf{u}(\mathbf{k},s))
        \end{pmatrix}
\end{align}
for $\Box \in \{c_0, \pm \textnormal{c}_1\}$. Note that each component now has a prefactor of $k_1$ or $k_2$. This corresponds to an additional derivative in physical space, and for the nonlinearity $\mathcal{N}_{\textnormal{c}_0}$, it translates into improved decay (improved by $s^{-1/2}$), as captured by the next Lemma.

\begin{lemma} \label{lem:N_c0_estimates}
    Let $t \in [0,T)$ with $\eta(t) \leq 1$. Then there exists $C>0$ such that the pointwise bounds
    \begin{align*}
        |\partial_{k_1}^i\mathcal{N}_{\textnormal{c}_0}(\mathbf{k},s)|_{\C^5} &\leq C \eta(t)^2 \left(|\mathbf{k}| (1+s)^{-1+i} + \delta_{i1}(1+s)^{-1}\right) 
    \end{align*}
    hold for all $s \in[0,t]$ and $\mathbf{k} \in \R^2$ and $i \in \{0,1\}$. For $j \in [1,\infty]$ we further find the norm estimates
    \begin{align} \label{e:N_c0_norm_estimates}
        \|\partial_{k_1}^i\mathcal{N}_{\textnormal{c}_0}(s)\|_{j} \leq C\eta(t)^2(1+s)^{-\frac{3}{2}+i-\frac{1}{j}}
    \end{align}
    for $s \in[0,t]$ and $i \in \{0,1\}$.
\end{lemma}
\begin{proof}
    Using that $\chi_{\textnormal{c}_0}$ is compactly supported, we estimate \eqref{e:extra_k_factor} to find
    \begin{align} \label{e:N_c0_F_estimtate}
        |\partial_{k_1}^i&\mathcal{N}_{\textnormal{c}_0}(\mathbf{k},s)|_{\C^5} \notag \\
        &\lesssim \mathbbm{1}_{B_{r_0}(\mathbf{0})}(\mathbf{k})\Big((1+s)^i|\mathbf{k}||F(\mathbf{u}(\mathbf{k},s))|_{\C^2}  + \delta_{i1}\Big( |\mathbf{k}||\partial_{k_1}F(\mathbf{u}(\mathbf{k},s))|_{\C^2} + |F(\mathbf{u}(\mathbf{k},s))|_{\C^2} \Big)\Big)
    \end{align}
    for $i \in \{0,1\}$ and all $\mathbf{k}\in \R^2$ and $s \in [0,t]$.
    In particular, we obtain
    \begin{align*}
        \eqref{e:N_c0_F_estimtate} \leq (1+s)^i|\mathbf{k}|\|F(s)\|_{\infty} + \delta_{i1} \big(|\mathbf{k}|\|\partial_{k_1}F(s)\|_{\infty} + \|F(s)\|_{\infty} \big)
    \end{align*}
    and the claimed pointwise bounds follow directly from the decay estimates in \hyperref[lem:F_estimates]{Lemma~\ref*{lem:F_estimates}}. It remains to prove the norm bound \eqref{e:N_c0_norm_estimates}. Recall that the terms in $F=(f_1,f_2)^\top$ are given by quadratic convolution products and the higher-order remainder $\hat{h}(u_1(s))$. Combining \eqref{e:hat_h_higher_order} with \eqref{e:u_s_convolution_estimate} and \eqref{e:quadratic_convolution_estimate} one finds for $\hat{h}(u_1(s))$ the estimate $ \|\partial_{k_1}^{i}\hat{h}(u_1(s))\|_j \lesssim \eta(t)^2 (1+s)^{-2+i-1/j}$ for $i \in \{0,1\}$,
    which, in view of \eqref{e:N_c0_norm_estimates}, is fast enough. We thus focus on improving our bounds for the quadratic convolutions. These may again be expanded as in \eqref{e:convolution_decomposition}. Note that the cut-off $\chi_{\textnormal{c}_0}$ in front of the nonlinearity $\mathcal{N}_{\textnormal{c}_0}$, see \eqref{e:extra_k_factor}, ensures that $\textnormal{supp}(\mathcal{N}_{\textnormal{c}_0}) \subseteq B_{r_0}(\mathbf{0})$. Since $\textnormal{supp}(\mathbf{u}_{\textnormal{c}_0}) \subseteq B_{r_0}(\mathbf{0})$ and $\textnormal{supp}(\mathbf{u}_{\pm \textnormal{c}_1}) \subseteq B_{r_0}(\pm \mathbf{k}_{\textnormal{c}})$, we can thus, possibly after taking $r_0$ smaller, further simplify the decomposition \eqref{e:convolution_decomposition} to 
    \begin{align*}
        u_n * u_m(\mathbf{k}) = u_{\textnormal{c}_0,n}*u_{\textnormal{c}_0,m}(\mathbf{k}) + u_{\textnormal{c}_1,n}*u_{-\textnormal{c}_1,m}(\mathbf{k}) + u_{-\textnormal{c}_1,n}*u_{\textnormal{c}_1,m}(\mathbf{k}) +\textnormal{terms with } \mathbf{u}_\textnormal{s}
    \end{align*}
    for all $\mathbf{k} \in B_{r_0}(\mathbf{0})$ and $n$, $m \in \{1,\dots,5\}$. Convolution containing the faster decaying modes $\mathbf{u}_\textnormal{s}$ can again be bounded as in \eqref{e:u_s_convolution_estimate}, yielding a decay of order $\lesssim \eta(t)^2(1+s)^{-2+i-1/j}$ or higher. Thus it remains to consider convolutions of two critical components, for which we will make use of the fact that all nonlinear terms have a prefactor $|\mathbf{k}|$, cf. \eqref{e:N_c0_F_estimtate}. Exemplarily, we first compute
    \begin{align} \label{e:weighted_convolution_help_estimate}
        |\mathbf{k}| (\partial_{k_1}^iu_{\textnormal{c}_0,n}*u_{\textnormal{c}_0,m})(\mathbf{k},s) &\leq  |\mathbf{k}| \int_{\R^2} \left|\partial_{k_1}^i \left( \eu^{\iu \imag( \lambda_1(\mathbf{k}-\boldsymbol{\xi}))s} w_{\textnormal{c}_0,n}(\mathbf{k}-\boldsymbol{\xi},s) \right) w_{\textnormal{c}_0,m}(\boldsymbol{\xi},s)\right| \dxibold  \notag \\
        &\lesssim  \delta_{i1}s|\mathbf{k}| ( |w_{\textnormal{c}_0,n}|)*|w_{\textnormal{c}_0,m}|)(\mathbf{k},s) + |\mathbf{k}| \left(\left|\partial_{k_1}^i w_{\textnormal{c}_0,n}\right|\right)*|w_{\textnormal{c}_0,m}|)(\mathbf{k},s)
    \end{align}
    for $i \in \{0,1\}$. In both cases $i=0$ and $i=1$, the terms in the above that display the worst decay are given by convolutions of components without derivatives. For these terms, we exploit the factor $|\mathbf{k}|$ for additional decay by writing
    \begin{align*}
        |\mathbf{k}| (\big|w_{\textnormal{c}_0,n}\big|*\big|w_{\textnormal{c}_0,m}\big|)(\mathbf{k},s) &\leq \int_{\R^2} \left(|\mathbf{k}-\boldsymbol{\xi}|+|\boldsymbol{\xi}| \right) | w_{\textnormal{c}_0,n}(\mathbf{k}-\boldsymbol{\xi},s)w_{\textnormal{c}_0,m}(\boldsymbol{\xi},s)| \dxibold \\
        &= (\big|| \, \cdot \, | w_{\textnormal{c}_0,n}\big|)*|w_{\textnormal{c}_0,m}|)(\mathbf{k},s) + (|w_{\textnormal{c}_0,n}|*\big| | \, \cdot \, |w_{\textnormal{c}_0,m}\big|)(\mathbf{k},s).
    \end{align*}
    Plugging this into \eqref{e:weighted_convolution_help_estimate} we arrive at the norm estimate
    \begin{align*}
        \||\, \cdot \,| (\partial_{k_1}^iu_{\textnormal{c}_0,n}*u_{\textnormal{c}_0,m})(s)\|_{j} \lesssim  \left(\delta_{i1} s\| | \, \cdot \, | \mathbf{w}_{\textnormal{c}_0}(s)\|_{1} + \| | \, \cdot \, |^{1-i} \partial_{k_1}^i \mathbf{w}_{\textnormal{c}_0}(s)\|_{1} \right) \|\mathbf{u}(s)\|_{j}
    \end{align*}
    for $n$, $m \in \{1,\dots,5\}$ and $i\in \{0,1\}$. Analogously one derives
     \begin{align*}
        \||\, \cdot \,| (\partial_{k_1}^iu_{\textnormal{c}_1,n}*u_{-\textnormal{c}_1,m})&(s)\|_{j} \lesssim \Big( \delta_{i1}s \| | \, \cdot \, - \mathbf{k}_{\textnormal{c}}| \mathbf{w}_{\textnormal{c}_1}(s)\|_{1} + \delta_{i1}s \| | \, \cdot \, + \mathbf{k}_{\textnormal{c}}| \mathbf{w}_{-\textnormal{c}_1}(s)\|_{1} \\
        &+ \| | \, \cdot \, - \mathbf{k}_{\textnormal{c}}|^{1-i} \partial_{k_1}^i \mathbf{w}_{\textnormal{c}_1}(s)\|_{1} + \| | \, \cdot \, + \mathbf{k}_{\textnormal{c}}|^{1-i}  \partial_{k_1}^i  \mathbf{w}_{-\textnormal{c}_1}(s)\|_{1} \Big) \|\mathbf{u}(s)\|_{j}
    \end{align*}
    for $n$, $m \in \{1,\dots,5\}$ and $i\in \{0,1\}$. Using the interpolation estimate $\smash{\|\mathbf{u}(s)\|_{j} \leq \|\mathbf{u}(s)\|_{1}^{1/j}\|\mathbf{u}(s)\|_{\infty}^{1-1/j}}$ and the definition of $\eta$, bound \eqref{e:N_c0_norm_estimates} follows.
\end{proof}
Improving the decay rates for $\mathcal{N}_{\pm \textnormal{c}_1}$ requires other ideas than those used for estimating $\mathcal{N}_{\textnormal{c}_0}$. That is due to the fact that, unlike for $w_{\textnormal{c}_0}$, the extra factor $|\mathbf{k}|$ in front of the nonlinearity does not contribute to extra decay of modes around $\pm \mathbf{k}_\textnormal{c}$ (we would need a factor $|\mathbf{k} \mp \mathbf{k}_{\textnormal{c}}|$ for the same effect). This can already be seen by looking at the linear behaviour of $w_{\pm \textnormal{c}_1}$. According to \hyperref[lem:linear_decay]{Lemma~\ref*{lem:linear_decay}}, it decays like $\eu^{-\mu|\mathbf{k} \mp \mathbf{k}_{\textnormal{c}}|^2(t-s)}$, which, unlike the exponential $\eu^{-\mu|\mathbf{k}|^2(t-s)}$, does not exhibit better decay rates with a prefactor $|\mathbf{k}|$, cf.~\S\ref{sec:challenges_and_ideas}. Thus, we need to obtain extra decay through different means.

Due to the cut-off $\chi_{\pm \textnormal{c}_1}$, the nonlinearity $\mathcal{N}_{\pm \textnormal{c}_1}$ is supported on $B_{r_0}(\pm \mathbf{k}_{\textnormal{c}})$, cf. \eqref{e:extra_k_factor}. Decomposing the quadratic convolution terms as \eqref{e:convolution_decomposition}, we see that they simplify to
\begin{align} \label{e:convolution_decomposition_c1}
     u_n * u_m(\mathbf{k}) = u_{\pm \textnormal{c}_1,n}*u_{\textnormal{c}_0,m}(\mathbf{k})+u_{ \textnormal{c}_0,n} * u_{\pm \textnormal{c}_1,m}(\mathbf{k})+\textnormal{terms with } \mathbf{u}_\textnormal{s}
\end{align}
for all $\mathbf{k} \in B_{r_0}(\pm \mathbf{k}_{\textnormal{c}})$ and $n$, $m =\{1,\dots,5\}$, where we again made use of the fact that $\textnormal{supp}(\chi_{\pm \textnormal{c}_1}) \subseteq B_{r_0}(\pm \mathbf{k}_{\textnormal{c}})$ and $\textnormal{supp}(\chi_{ c_0}) \subseteq B_{r_0}(\mathbf{0})$. We note that now, the only critical quadratic terms are interactions of $\mathbf{u}_{\pm \textnormal{c}_1}$ with $\mathbf{u}_{\textnormal{c}_0}$. Using that wavepackets localized around $\pm \mathbf{k}_{\textnormal{c}}$ and $\mathbf{0}$ travel with different velocities, as established in \hyperref[lem:group_velocities]{Lemma~\ref*{lem:group_velocities}}, we uncover additional decay for these interaction terms. This will be done via integration by parts in frequency in the convolution integral, using the identity
\begin{align}  \label{e:IBP_identity}
    \eu^{\iu s \phi(\boldsymbol{\xi})} =  \frac{1}{\iu s \partial_{\xi_1}\phi(\boldsymbol{\xi})} \partial_{\xi_1} \eu^{\iu s \phi(\boldsymbol{\xi})}
\end{align}
for some phase function $\phi$. In order for this to work, we will need to ensure that $\partial_{\xi_1}\phi$ does not vanish. This will reduce precisely to the condition of distinct group velocities. Using these ideas, we find that, for large time, the nonlinearities $\mathcal{N}_{\pm \textnormal{c}_1}$ exhibit the following improved decay rates.
\begin{lemma} \label{lem:N_c1_decay_estimates}
    Let $t \in [0,T)$ with $\eta(t) \leq 1$. Then there exists $C>0$ such that
    \begin{align} \label{e:N_c1_norm_estimates}
        \|\partial_{k_1}^i\mathcal{N}_{\pm \textnormal{c}_1}(s)\|_{j} \leq C \eta(t)^2 s^{-1+i}(1+s)^{-\frac{1}{2}-\frac{1}{j}}
    \end{align}
    for all $s \in[1,t]$, $j \in [1,\infty]$ and $i \in \{0,1\}$. 
\end{lemma}
\begin{proof}
    Analogously to \eqref{e:N_c0_F_estimtate}, we start with the bound
    \begin{align} \label{e:N_c1_F_estimtate}
        |\partial_{k_1}^i\mathcal{N}_{\pm \textnormal{c}_1}(\mathbf{k},s)|_{\C^5} &\lesssim \mathbbm{1}_{B_{r_0}(\pm \mathbf{k}_{\textnormal{c}})}(\mathbf{k})\Big((1+s)^i|F(\mathbf{u}(\mathbf{k},s))|_{\C^2} + \delta_{i1} |\partial_{k_1}F(\mathbf{u}(\mathbf{k},s))|_{\C^2}\Big)
    \end{align}
    for all $\mathbf{k}\in \R^2$, $s \in [1,t]$ and $i \in \{0,1\}$. Recall that terms in $F$ are given either by convolution of two components of $\mathbf{u}$ or by the remainder term $\hat{h}(u_1)$, which, by \eqref{e:hat_h_higher_order}, is of higher order and decays strictly faster. It thus suffices to investigate the decay of the quadratic interaction terms, as well as their derivatives with respect to $k_1$. All convolution products are of the form \eqref{e:convolution_decomposition_c1}. Again, the $L^j$-norm of convolutions containing components of $\mathbf{u}_\textnormal{s}(s)$, can be bounded directly using Young's inequality against $\|\partial_{k_1}^i\mathbf{u}_\textnormal{s}(s)\|_{1} \|\mathbf{u}(s)\|_{j}$, which, by the definition of $\eta$, decays fast enough to obtain \eqref{e:N_c1_norm_estimates}, when plugged into \eqref{e:N_c1_F_estimtate}. In summary, the only terms left that require our attention are the ones of the form $\partial_{k_1}^iu_{\pm \textnormal{c}_1,n}*u_{\textnormal{c}_0,m}$ for $n$, $m\in\{1,\dots,5\}$. For these, we first compute
    \begin{align*} 
        |\partial_{k_1}^iu_{\pm \textnormal{c}_1,n}&*u_{\textnormal{c}_0,m}(\mathbf{k},s)|  = \left| \partial_{k_1}^i \left( \int_{\R^2} \eu^{\iu\imag(\lambda_1(\mathbf{k}-\boldsymbol{\xi}))s+\iu \imag(\lambda_1(\boldsymbol{\xi}))s}w_{\pm \textnormal{c}_1,n}(\mathbf{k}-\boldsymbol{\xi},s)w_{\textnormal{c}_0,m}(\boldsymbol{\xi},s)\dxibold \right) \right| \notag \\
        \leq& \, \delta_{i1} \Big| \int_{\R^2} s\partial_{k_1} \left( \imag(\lambda_1(\mathbf{k}-\boldsymbol{\xi})) \right) \eu^{\iu\imag(\lambda_1(\mathbf{k}-\boldsymbol{\xi}))s+\iu \imag(\lambda_1(\boldsymbol{\xi}))s} w_{\pm \textnormal{c}_1,n}(\mathbf{k}-\boldsymbol{\xi},s)w_{\textnormal{c}_0,m}(\boldsymbol{\xi},s)\dxibold \Big| \notag \\
        &+ \left| \int_{\R^2} \eu^{\iu\imag(\lambda_1(\mathbf{k}-\boldsymbol{\xi}))s+\iu \imag(\lambda_1(\boldsymbol{\xi}))s} \partial_{k_1}^iw_{\pm \textnormal{c}_1,n}(\mathbf{k}-\boldsymbol{\xi},s)w_{\textnormal{c}_0,m}(\boldsymbol{\xi},s) \dxibold \right|
    \end{align*}
    for all $\mathbf{k}\in \R^2$, $s \in [1,t]$, $n$, $m\in\{1,\dots,5\}$ and $i \in \{0,1\}$. In the case $i = 1$, the second summand above can be bounded against $\|\partial_{k_1}\mathbf{w}_{\pm \textnormal{c}_1}(s)\|_1\|\mathbf{u}(s)\|_j$. The remaining, most critical terms, take the form
    \begin{align} \label{e:N_c1_worst_terms}
        \Big| \int_{\R^2} \eu^{\iu\imag(\lambda_1(\mathbf{k}-\boldsymbol{\xi}))s+\iu \imag(\lambda_1(\boldsymbol{\xi}))s} \big(s\partial_{k_1} \big( \imag(\lambda_1(\mathbf{k}-\boldsymbol{\xi})) \big)\big)^i  w_{\pm \textnormal{c}_1,n}(\mathbf{k}-\boldsymbol{\xi},s)w_{\textnormal{c}_0,m}(\boldsymbol{\xi},s)\dxibold \Big|.
    \end{align}
    Employing the identity \eqref{e:IBP_identity} and \hyperref[lem:group_velocities]{Lemma~\ref*{lem:group_velocities}}, we integrate by parts in frequency, noting that boundary terms do not appear due to the integrand being localized, and find
    \begin{align*}
        \eqref{e:N_c1_worst_terms} &= \left| \int_{\R^2} \partial_{\xi_1}\left( \eu^{\iu\imag(\lambda_1(\mathbf{k}-\boldsymbol{\xi}))s+\iu \imag(\lambda_1(\boldsymbol{\xi}))s}\right) \frac{\big( s\partial_{k_1} \imag(\lambda_1(\mathbf{k}-\boldsymbol{\xi})) \big)\big)^iw_{\pm \textnormal{c}_1,n}(\mathbf{k}-\boldsymbol{\xi},s)w_{\textnormal{c}_0,m}(\boldsymbol{\xi},s)}{\iu s \partial_{\xi_1}\left( \imag(\lambda_1(\boldsymbol{\xi})) - \imag(\lambda_1(\mathbf{k}-\boldsymbol{\xi})) \right)}  \dxibold \right| \\
        &= \left| \int_{\R^2} \eu^{\iu\imag(\lambda_1(\mathbf{k}-\boldsymbol{\xi}))s+\iu \imag(\lambda_1(\boldsymbol{\xi}))s} \partial_{\xi_1}\left( \frac{\big( s\partial_{k_1} \imag(\lambda_1(\mathbf{k}-\boldsymbol{\xi})) \big)\big)^iw_{\pm \textnormal{c}_1,n}(\mathbf{k}-\boldsymbol{\xi},s)w_{\textnormal{c}_0,m}(\boldsymbol{\xi},s)}{\iu s \partial_{\xi_1} \left( \imag(\lambda_1(\boldsymbol{\xi})) - \imag(\lambda_1(\mathbf{k}-\boldsymbol{\xi})) \right)} \right)  \dxibold \right| \\
        &\lesssim s^{-1+i} \big(|w_{\pm \textnormal{c}_1,n}|*|w_{\textnormal{c}_0,m}|(\mathbf{k},s) + |\partial_{k_1} w_{\pm \textnormal{c}_1,n}|*|w_{\textnormal{c}_0,m}|(\mathbf{k},s) + |w_{\pm \textnormal{c}_1,n}|*|\partial_{k_1}w_{\textnormal{c}_0,m}|(\mathbf{k},s) \big)
    \end{align*}
    for all $\mathbf{k}\in \R^2$, $s \in [1,t]$, $n$, $m\in\{1,\dots,5\}$ and $i \in \{0,1\}$. Overall, we thus find
    \begin{align*}
        \|\partial_{k_1}^iu_{\pm \textnormal{c}_1,n}*u_{\textnormal{c}_0,m}(s)\|_j &\lesssim s^{-1+i} \Big(\big(\|\mathbf{w}_{\pm \textnormal{c}_1}\|_1 + \|\partial_{k_1} \mathbf{w}_{\pm \textnormal{c}_1}\|_1\big) \|\mathbf{w}_{\textnormal{c}_0}\|_j + \|\mathbf{w}_{\pm \textnormal{c}_1}\|_1 \|\partial_{k_1}\mathbf{w}_{\textnormal{c}_0}\|_j \Big)\\
        &\lesssim \eta(t)^2 s^{-1+i} (1+s)^{-\frac{1}{2}-\frac{1}{j}}
    \end{align*}
    for all $s \in [1,t]$, $n$, $m\in\{1,\dots,5\}$ and $i \in \{0,1\}$. Plugging this into \eqref{e:N_c1_F_estimtate}, one arrives at \eqref{e:N_c1_norm_estimates}.
\end{proof}

\section{Proof of main results} \label{sec:proof}

This section is devoted to the proofs of \hyperref[thm:main]{Theorem~\ref*{thm:main}} and \hyperref[cor:main]{Corollary~\ref*{cor:main}}.

\textit{Proof: (of \hyperref[thm:main]{Theorem~\ref*{thm:main}})}
Take $(a,b) \in \mathcal{A}_{\textnormal{s}}$, and $\kappa \in (-1,1)\setminus\{0\}$ with $|\kappa| = \kappa_0(a,b)$, where $\kappa_0$ is as in~\hyperref[lem:eckhaus]{Lemma~\ref*{lem:eckhaus}}. Let $\varrho_0$, $\upsilon_0 \in H^2(\R^2,\R)$ with $\hat{\varrho}_0$, $\hat{\upsilon}_0 \in W_2(\R^2)$ and $ \|(\hat{\varrho}_0,\hat{\upsilon}_0)\|_{W_2(\R^2)^2} \leq \delta_0$, where $\delta_0> 0$ will be specified later. Define the rescaled functions $(\rho_0,\nu_0)(\mathbf{x})\coloneqq (\varrho_0,\upsilon_0)(\mathbf{x}/\kappa)$. Clearly, $\|(\hat{\rho}_0,\hat{\nu}_0)\|_{W_2(\R)^2} \lesssim_{\kappa} \delta_0$. \hyperref[thm:local_existence]{Theorem~\ref*{thm:local_existence}} yields a maximal existence time $T>0$ and a unique classical solution 
\begin{align*}
    (\rho,\nu)^{\top} \in C([0,T), H^2(\R^2,\R)^2) \cap C^1([0,T), L^2(\R^2,\R)^2)
\end{align*} 
of \eqref{e:phys_pert_eq} with initial conditions $(\rho,\nu)(0)=(\rho_0,\nu_0)$, satisfying 
\begin{align*}
    (\hat{\rho},\hat{\nu}) \in  C([0,T),W_2(\R^2)^2) \cap C^1([0,T),W(\R^2)^2).
\end{align*}
By \hyperref[cor:local_existence]{Corollary~\ref*{cor:local_existence}}, the function $\mathbf{u}=(\hat{\rho}, \iu k_1 \hat{\rho}, \iu k_1 \hat{\nu}, \iu k_2 \hat{\rho}, \iu k_2 \hat{\nu})^{\top}$ lies in $C([0,T),W_1(\R^2)^5)$ and is a mild solution to \eqref{e:fourier_pert_eq_nonu}. 
We decompose $\mathbf{u}$ as in~\S\ref{sec:semigroup_decomposition} into
\begin{align} \label{e:decomposition_II}
    \mathbf{u}(\mathbf{k},t)=\eu^{\iu \imag(\lambda_1(\mathbf{k}))t}\mathbf{w}_{\textnormal{c}_0}(\mathbf{k},t)+\eu^{\iu \imag(\lambda_1(\mathbf{k}))t}\mathbf{w}_{\textnormal{c}_1}(\mathbf{k},t)+\eu^{\iu \imag(\lambda_1(\mathbf{k}))t}\mathbf{w}_{-\textnormal{c}_1}(\mathbf{k},t)+\mathbf{u}_{\textnormal{s}}(\mathbf{k},t)
\end{align}
and note that the appearing functions satisfy the Duhamel formulations \eqref{e:duhamel_formulations}. 
Next, we introduce the template function  $\eta: [0,T) \rightarrow \R$ by
\begin{align} \label{e:template_function}
\begin{aligned} 
\eta(t) \coloneqq \underset{0 \leq s \leq t}{\sup} \{ &(1+s)\| (\mathbf{w}_{\textnormal{c}_0}(s),\mathbf{w}_{\textnormal{c}_1}(s),\mathbf{w}_{-\textnormal{c}_1}(s))\|_{1} +\| (\mathbf{w}_{\textnormal{c}_0}(s),\mathbf{w}_{\textnormal{c}_1}(s),\mathbf{w}_{-\textnormal{c}_1}(s))\|_{\infty}  \\
&+ \sqrt{1+s}\| (\partial_{k_1}\mathbf{w}_{\textnormal{c}_0}(s),\partial_{k_1}\mathbf{w}_{\textnormal{c}_1}(s),\partial_{k_1}\mathbf{w}_{-\textnormal{c}_1}(s))\|_{1}  \\
&+(1+s)^{\frac{3}{2}}\| (| \, \cdot \,|\mathbf{w}_{\textnormal{c}_0}(s),| \, \cdot \,-\mathbf{k}_{\textnormal{c}}|\mathbf{w}_{\textnormal{c}_1}(s),|\, \cdot \, + \mathbf{k}_{\textnormal{c}}|\mathbf{w}_{-\textnormal{c}_1}(s))\|_{1}  \\
&+(1+s)^{2}\|\mathbf{u}_{\textnormal{s}}(s)\|_{1} + (1+s)\|\mathbf{u}_{\textnormal{s}}(s)\|_{\infty} + (1+s)\|\partial_{k_1}\mathbf{u}_{\textnormal{s}}(s)\|_{1} \}.
\end{aligned}
\end{align}
Since $\hat{\rho}_0$, $\hat{\nu}_0 \in W_2(\R^2)$ and $\mathbf{u} \in C([0,T),W_1(\R^2)^5)$ for all $t \in [0,T)$, we find that $\eta$ is well-defined and continuous. Our immediate goal is to show that, for $\delta_0 > 0$ small enough, the template function $\eta$ is bounded. We will achieve this by showing that there exist $\delta_0 > 0$ and $C(\delta_0) > 0$ such that for all initial data  with $\|(\hat{\rho}_0,\hat{\nu}_0)\|_{W_2(\R^2)^2} \eqqcolon \delta \leq \delta_0$ the template function $\eta$ satisfies the key estimate
\begin{align} \label{e:key_estimate}
    \eta(t) \leq C (\delta + \eta(t)^2) \tag{\twemoji{old key}} 
\end{align}
for all $t \in [0,T)$ with $\eta(t) \leq 1$. For $\delta_0>0$ small enough, \eqref{e:key_estimate}, together with the continuity of $\eta$, implies that $\eta$ stays bounded and small for all times.

Indeed, assume that \eqref{e:key_estimate} holds. Note that there exists some $c_0 > 0$, independent of $\delta$, such that if $\|(\hat{\rho}_0,\hat{\nu}_0)\|_{W_2(\R^2)^2} \leq \delta$ then $\eta(0) \leq c_0 \delta$. Without loss of generality, we may assume that the constant $C$ from \eqref{e:key_estimate} satisfies $C \geq c_0/2$ and that $\delta_0 < \min (\frac{1}{2C}, \frac{1}{4C^2})$. Assume now that $\eta(t) < 2C\delta$ does \emph{not} hold for all $t \in [0,T)$. By continuity of $\eta$ and the fact that $\eta(0) \leq c_0\delta \leq 2C \delta$ there must be a time $t_* \in [0,T)$ such that $\eta(t_*) = 2C\delta \leq 1$.  But then \eqref{e:key_estimate} implies that
\begin{align*}
    \eta(t^*) \leq C (\delta + \eta(t^*)^2) = C (\delta + 4C^2\delta^2) < 2C\delta,
\end{align*}
which is a contradiction. Hence it must hold $\eta(t) < 2C\delta$ for all $t \in [0,T)$, as claimed. 

The upcoming section~\S\ref{sec:key_estimate} is devoted to proving the key estimate \eqref{e:key_estimate}. Subsequently, in~\S\ref{sec:no_blow_up} and~\S\ref{sec:physical_decay_rates}, we complete the proof by arguing that the obtained boundedness of $\eta$ prevents finite-time blow-up of the solution and yields the desired decay rates in physical space.

\subsection{Establishing the key estimate} \label{sec:key_estimate}

We aim to prove the key estimate \eqref{e:key_estimate}. This will be done by bounding all the norms that appear in the definition of $\eta$, where we use the Duhamel formulations \eqref{e:duhamel_formulations} to express $\mathbf{w}_{\textnormal{c}_0}$, $\mathbf{w}_{\pm \textnormal{c}_1}$ and $\mathbf{u}_{\textnormal{s}}$. We will bound the norms of the linear and nonlinear terms of the Duhamel formulations separately. \hyperref[sec:linear_estimates_key]{Section~\ref*{sec:linear_estimates_key}} establishes the linear estimates, whereas \hyperref[sec:nonlinear_estimates_key]{Section~\ref*{sec:nonlinear_estimates_key}} deals with the nonlinear terms. Throughout, we make use of the fact that the function $x \mapsto x\eu^{-\mu x^2}$ is bounded for any $\mu > 0$.

\subsubsection{Linear Estimates} \label{sec:linear_estimates_key}
We bound the norms of the linear parts in the Duhamel formulations \eqref{e:duhamel_formulations}. Throughout, we rely on the estimates obtained in \hyperref[lem:linear_decay]{Lemma~\ref*{lem:linear_decay}} and \hyperref[lem:linear_decay_derivative]{Lemma~\ref*{lem:linear_decay_derivative}}.
Moreover, we note that $\|(\hat{\rho}_0,\hat{\nu}_0)\|_{W_2(\R^2)^2} = \delta$, readily implies that also $\|\mathbf{u}_{\Box}(0)\|_{W_1(\R^2)^5} \lesssim \delta$, for all $\Box \in \{\textnormal{c}_0,\pm \textnormal{c}_1,\textnormal{s}\}$.

\paragraph{Linear Estimates for \texorpdfstring{$\mathbf{w}_{\textnormal{c}_0}$}{wc0}.} 
Beginning with $\mathbf{w}_{\textnormal{c}_0}$, we take $i,j\in \{0,1\}$ with $i+j \leq 1$ and compute
\begin{align} \label{e:linear_estimate_c0}
    \||\, \cdot\, |^j\partial_{k_1}^i\eu^{\real(\lambda_1)t} \mathbf{u}_{\textnormal{c}_0}(0)\|_{1} &= \int_{B_{r_0}(\mathbf{0})} \left| \delta_{i1}\partial_{k_1}(\eu^{\real(\lambda_1(\mathbf{k}))t})\mathbf{u}_{\textnormal{c}_0}(\mathbf{k},0) +|\mathbf{k}|^j \eu^{\real(\lambda_1(\mathbf{k}))t}\partial_{k_1}^i\mathbf{u}_{\textnormal{c}_0}(\mathbf{k},0)\right|_{\C^5} \dkbold \notag \\
    &\lesssim \int_{B_{r_0}(\mathbf{0})}\delta_{i1}|\mathbf{k}|t\eu^{-\mu|\mathbf{k}|^2t}|\mathbf{u}_{\textnormal{c}_0}(\mathbf{k},0)|_{\C^5} + |\mathbf{k}|^j \eu^{-\mu |\mathbf{k}|^2t}|\partial_{k_1}^i \mathbf{u}_{\textnormal{c}_0}(\mathbf{k},0)|_{\C^5} \dkbold,
\end{align}
which we may further estimate for short times $t < 1$ by
\begin{align*}
    \eqref{e:linear_estimate_c0} 
    \lesssim \delta_{i1}\|\mathbf{u}_{\textnormal{c}_0}(0)\|_1+\|\partial_{k_1}^i \mathbf{u}_{\textnormal{c}_0}(0)\|_1 \lesssim \delta
\end{align*}
and for long times $t \geq 1$ by
\begin{align*}
    \eqref{e:linear_estimate_c0} &\leq \delta_{i1} \|\mathbf{u}_{\textnormal{c}_0}(0)\|_{\infty}\int_{\R^2} |\mathbf{k}|t\eu^{-\mu|\mathbf{k}|^2t}\dkbold + \|\partial_{k_1}^i \mathbf{u}_{\textnormal{c}_0}(0)\|_{\infty}\int_{\R^2} |\mathbf{k}|^j \eu^{-\mu |\mathbf{k}|^2t}\dkbold\\
    &\lesssim \delta_{i1} \delta t^{-1/2}+\delta t^{-1-j/2} \lesssim \delta t^{-1+i/2-j/2},
\end{align*}
together yielding $\||\, \cdot\, |^j\partial_{k_1}^i\eu^{\real(\lambda_1)t} \mathbf{u}_{\textnormal{c}_0}(0)\|_{1} \lesssim \delta (1+t)^{-1+i/2-j/2}$ for all $t \in [0,T)$ and $i,j \in \{0,1\}$ with $i+j \leq 1$. Furthermore, we find for all $t \in [0,T)$ the estimate
\begin{align*}
    \|\eu^{\real(\lambda_1)t}\mathbf{u}_{\textnormal{c}_0}(0)\|_{\infty} \lesssim \| \eu^{-\mu |\, \cdot \, |^2t} \mathbf{u}_{\textnormal{c}_0}(0)\|_{\infty} \leq \|\mathbf{u}_{\textnormal{c}_0}(0)\|_{\infty} \lesssim \delta.
\end{align*}
\paragraph{Linear Estimates for \texorpdfstring{$\mathbf{w}_{\pm \textnormal{c}_1}$}{wc1}.} The estimates are analogous to the ones for $\mathbf{w}_{\textnormal{c}_0}$. Taking $i,j\in\{0,1\}$ with $i+j \leq 1$, we find
\begin{align} \label{e:linear_estimate_c1}
    \||\, \cdot \, \mp \mathbf{k}_\textnormal{c}|^j&\partial_{k_1}^i\eu^{\real(\lambda_1)t} \mathbf{u}_{\pm \textnormal{c}_1}(0)\|_{1} \notag \\
    &= \int_{B_{r_0}(\pm \mathbf{k}_{\textnormal{c}})} \left| \delta_{i1}\partial_{k_1}(\eu^{\real(\lambda_1(\mathbf{k}))t}) \mathbf{u}_{\pm \textnormal{c}_1}(\mathbf{k},0) + |\mathbf{k}\mp \mathbf{k}_\textnormal{c}|^j\eu^{\real(\lambda_1(\mathbf{k}))t}\partial_{k_1}^i \mathbf{u}_{\pm \textnormal{c}_1}(\mathbf{k},0)\right|_{\C^5} \dkbold \notag \\
    &\lesssim \int_{B_{r_0}(\pm \mathbf{k}_{\textnormal{c}})}\delta_{i1}|\mathbf{k}\mp \mathbf{k}_{\textnormal{c}}|t\eu^{-\mu|\mathbf{k}\mp \mathbf{k}_{\textnormal{c}}|^2t}|\mathbf{u}_{\pm \textnormal{c}_1}(\mathbf{k},0)|_{\C^5} + |\mathbf{k}\mp \mathbf{k}_\textnormal{c}|^j\eu^{-\mu |\mathbf{k}\mp \mathbf{k}_\textnormal{c}|^2t}|\partial_{k_1}^i \mathbf{u}_{\pm \textnormal{c}_1}(\mathbf{k},0)|_{\C^5} \dkbold.
\end{align}
For short times $t < 1$, we continue by
\begin{align*}
    \eqref{e:linear_estimate_c1} \lesssim \delta_{i1}\|\mathbf{u}_{\pm \textnormal{c}_1}(0)\|_1+\|\partial_{k_1}^i \mathbf{u}_{\pm \textnormal{c}_1}(0)\|_1 \lesssim \delta
\end{align*}
and for long times $t \geq 1$ by
\begin{align*}
    \eqref{e:linear_estimate_c1} &\leq \delta_{i1} \|\mathbf{u}_{\pm \textnormal{c}_1}(0)\|_{\infty}\int_{\R^2} |\mathbf{k}\mp \mathbf{k}_{\textnormal{c}}|t\eu^{-\mu|\mathbf{k}\mp \mathbf{k}_{\textnormal{c}}|^2t} \dkbold + \|\partial_{k_1}^i \mathbf{u}_{\pm \textnormal{c}_1}(0)\|_{\infty}\int_{\R^2} |\mathbf{k}\mp \mathbf{k}_\textnormal{c}|^j\eu^{-\mu |\mathbf{k}\mp \mathbf{k}_\textnormal{c}|^2t} \dkbold\\
    &\lesssim \delta_{i1} \delta t^{-1/2}+\delta t^{-1-j/2} \lesssim \delta t^{-1+i/2-j/2},
\end{align*}
overall arriving at $\||\, \cdot \, \mp \mathbf{k}_\textnormal{c}|^j\partial_{k_1}^i\eu^{\real(\lambda_1)t} \mathbf{u}_{\pm \textnormal{c}_1}(0)\|_{1} \lesssim \delta (1+t)^{-1+i/2-j/2}$ for all $t \in [0,T)$ and $i,j \in \{0,1\}$ with $i+j \leq 1$. Furthermore, we find for all $t \in [0,T)$ the estimate
\begin{align*}
    \|\eu^{\real(\lambda_1)t}\mathbf{u}_{\pm \textnormal{c}_1}(0)\|_{\infty} \lesssim \| \eu^{-\mu |\, \cdot \, \mp \mathbf{k}_{\textnormal{c}}|^2t} \mathbf{u}_{\pm \textnormal{c}_1}(0)\|_{\infty} \leq \|\mathbf{u}_{\pm \textnormal{c}_1}(0)\|_{\infty} \lesssim \delta.
\end{align*}
\paragraph{Linear Estimates for \texorpdfstring{$\mathbf{u}_{\textnormal{s}}$}{us}.} For the exponentially damped component $\mathbf{u}_{\textnormal{s}}$, we use \eqref{e:linear_decay_remainder} and \eqref{e:linear_decay_remainder_derivative} to find
\begin{align*}
    \|\partial_{k_1}^iP_\textnormal{s}\eu^{Lt}\mathbf{u}(0)\|_{1} &= \int_{\R^2} \left| \delta_{i1}\partial_{k_1}^i\left( P_\textnormal{s}(\mathbf{k})\eu^{L(\mathbf{k})t} \right) \mathbf{u}(\mathbf
    k,0) + P_\textnormal{s}(\mathbf{k})\eu^{L(\mathbf{k})t} \partial_{k_1}^i \mathbf{u}(\mathbf
    k,0) \right|_{\C^5}\dkbold \\
    &\lesssim \int_{\R^2} \delta_{i1}(1+(1+|\mathbf{k}|)t) \eu^{-\theta t-\eps|\mathbf{k}|^2t} |\mathbf{u}(\mathbf
    k,0)|_{\C^5} + \eu^{-\theta t-\eps|\mathbf{k}|^2t} |\partial_{k_1}^i \mathbf{u}(\mathbf
    k,0)|_{\C^5} \dkbold \\
    &\lesssim \delta_{i1} (1+t^{1/2}+t)\eu^{-\theta t}\|\mathbf{u}(0)\|_1 + \eu^{-\theta t}\|\partial_{k_1}^i\mathbf{u}(0)\|_1 \\
    &\lesssim \delta (1+t)^i\eu^{-\theta t} \lesssim \delta (1+t)^{-2+i}
\end{align*}
for all $t \in [0,T)$, where we also used that the function $x \mapsto x\eu^{-\eps x^2}$ is bounded for $\eps > 0$. Finally, we establish for all $t \in [0,T)$ the remaining bound
\begin{align*} 
     \|P_\textnormal{s}\eu^{Lt}\mathbf{u}(0)\|_{\infty} &\lesssim \|\eu^{-\theta t-\eps|\, \cdot \,|^2t} \mathbf{u}(0)\|_{\infty} \lesssim \eu^{-\theta t} \|\mathbf{u}(0)\|_{\infty} \lesssim \delta \eu^{-\theta t} \lesssim \delta (1+t)^{-1}
\end{align*}
for all $t \in [0,T)$.
\subsubsection{Nonlinear Estimates} \label{sec:nonlinear_estimates_key}
We bound the norms of the nonlinear parts in the Duhamel formulations \eqref{e:duhamel_formulations}. Throughout, we will again rely on the linear estimates from \hyperref[lem:linear_decay]{Lemma~\ref*{lem:linear_decay}} and \hyperref[lem:linear_decay_derivative]{Lemma~\ref*{lem:linear_decay_derivative}}. Additionally, we will make use of the bounds for the nonlinearities established in~\S\ref{sec:decomposition_estimates_nonlinear}.
\paragraph{Nonlinear Estimates for \texorpdfstring{$\mathbf{w}_{\textnormal{c}_0}$}{wc0}.}

We begin again by showing the estimates for $\mathbf{w}_{\textnormal{c}_0}$, where we will make use of \hyperref[lem:N_c0_estimates]{Lemma~\ref*{lem:N_c0_estimates}} to bound the nonlinearity. Taking $i,j \in \{0,1\}$ with $i+j\leq 1$ we compute
\begin{align} \label{e:nonlinear_estimate_c0_I}
    \bigg\| |\, \cdot \,|^j \partial_{k_1}^i&\int_0^t\eu^{\real(\lambda_1)(t-s)}\mathcal{N}_{\textnormal{c}_0}(s) \ds \bigg\|_{1} \notag \\
    &\leq \int_0^t \int_{B_{r_0}(\mathbf{0})} \left|\delta_{i1} \partial_{k_1} \left(\eu^{\real(\lambda_1(\mathbf{k}))(t-s)}\right) \mathcal{N}_{\textnormal{c}_0}(\mathbf{k},s) + |\mathbf{k}|^j\eu^{\real(\lambda_1(\mathbf{k}))(t-s)} \partial_{k_1}^i\mathcal{N}_{\textnormal{c}_0}(\mathbf{k},s)\right|_{\C^5} \dkbold \ds \notag \\
    &\lesssim \int_0^t \int_{B_{r_0}(\mathbf{0})} \delta_{i1}|\mathbf{k}|(t-s) \eu^{-\mu |\mathbf{k}|^2(t-s)} |\mathcal{N}_{\textnormal{c}_0}(\mathbf{k},s)|_{\C^5} + |\mathbf{k}|^j\eu^{-\mu |\mathbf{k}|^2(t-s)} |\partial_{k_1}^i\mathcal{N}_{\textnormal{c}_0}(\mathbf{k},s)|_{\C^5} \dkbold \ds.
\end{align}
For $t < 1$ we establish the short-time estimates
\begin{align*}
     \eqref{e:nonlinear_estimate_c0_I} &\lesssim \int_0^t \delta_{i1}\|\mathcal{N}_{\textnormal{c}_0}(s)\|_{1} + \|\partial_{k_1}^i\mathcal{N}_{\textnormal{c}_0}(s)\|_{1} \ds \lesssim \int_0^1 \delta_{i1}\frac{\eta(t)^2}{(1+s)^{5/2}} +\frac{\eta(t)^2}{(1+s)^{5/2-i}} \ds \\
     &\lesssim \eta(t)^2(1+t)^{-1+i/2-j/2}
\end{align*}
and for $t \geq 1$ the large-time estimates
\begin{align*}
     \eqref{e:nonlinear_estimate_c0_I} &\lesssim \delta_{i1} \left( \int_0^{t/2} \int_{\R^2} (t-s)|\mathbf{k}|^2 \eu^{-\mu |\mathbf{k}|^2(t-s)} \dkbold \, \eta(t)^2 (1+s)^{-1} \ds + \int_{t/2}^t (t-s)\|\mathcal{N}_{\textnormal{c}_0}(s)\|_{1} \ds \right)\\
     &+\int_0^{t/2} \int_{\R^2} |\mathbf{k}|^{j} \left(|\mathbf{k}| (1+s)^{-1+i} + \delta_{i1}(1+s)^{-1}\right)  \eu^{-\mu |\mathbf{k}|^2(t-s)} \dkbold \, \eta(t)^2 \ds + \int_{t/2}^t \|\partial_{k_1}^i\mathcal{N}_{\textnormal{c}_0}(s)\|_{1} \ds\\
    \lesssim& \,  \delta_{i1}\left( \int_0^{t/2} \frac{\eta(t)^2}{(t-s)(1+s)}\ds +  \int_{t/2}^t (t-s)\frac{\eta(t)^2}{(1+s)^{5/2}}\ds \right) \\
    &+ \int_0^{t/2} \frac{\eta(t)^2}{(t-s)^{3/2+j/2}(1+s)^{1-i}}\ds + \delta_{i1}\int_0^{t/2} \frac{\eta(t)^2}{(t-s)(1+s)}\ds +\int_{t/2}^t \frac{\eta(t)^2}{(1+s)^{5/2-i}}\ds \\
    \lesssim& \,  \eta(t)^2(1+t)^{-1+i/2-j/2},
 \end{align*}
altogether yielding the desired bound
\begin{align*}
    \left\|  |\, \cdot \,|^j \partial_{k_1}^i \int_0^t\eu^{\real{\lambda_1}(t-s)}\mathcal{N}_{\textnormal{c}_0}(s) \ds \right\|_{1} \lesssim \eta(t)^2(1+t)^{-1+i/2-j/2}
\end{align*}
for all $t \in [0,T)$ and $i,j \in \{0,1\}$ with $i+j\leq 1$. For the remaining sup-norm, we find
\begin{align} \label{e:nonlinear_estimate_c0_II}
    \bigg| \int_0^t& \eu^{\real(\lambda_1(\mathbf{k}))(t-s)} \mathcal{N}_{\textnormal{c}_0}(\mathbf{k},s) \ds \bigg|_{\C^5}  \lesssim \int_0^t \eu^{-\mu |\mathbf{k}|^2(t-s)} |\mathcal{N}_{\textnormal{c}_0}(\mathbf{k},s)|_{\C^5} \ds,
\end{align}
where we may continue for short times $t < 1$ by
\begin{align*}
    \eqref{e:nonlinear_estimate_c0_II} &\leq \int_0^t \|\mathcal{N}_{\textnormal{c}_0}(s)\|_{\infty} \ds \lesssim \int_0^t \frac{\eta(t)^2}{(1+s)^{3/2}} \ds \lesssim \eta(t)^2
\end{align*}
and for large times $t \geq 1$ by
\begin{align*}
     \eqref{e:nonlinear_estimate_c0_II} &\leq \int_0^t |\mathbf{k}|\eu^{-\mu |\mathbf{k}|^2(t-s)} \eta(t)^2 (1+s)^{-1} \ds \lesssim \int_0^t \frac{\eta(t)^2}{(t-s)^{1/2}(1+s)} \ds \lesssim \eta(t)^2
\end{align*}
for all $\mathbf{k} \in \R^2$, so that combined we arrive at
\begin{align*}
    \left\|\int_0^t \eu^{\real(\lambda_1)(t-s)} \mathcal{N}_{\textnormal{c}_0}(s) \ds \right\|_{\infty} \lesssim \eta(t)^2
\end{align*}
for all $t \in [0,T)$.

\paragraph{Nonlinear Estimates for \texorpdfstring{$\mathbf{w}_{\pm \textnormal{c}_1}$}
{wc1}.}

To bound the nonlinearity $\mathcal{N}_{\pm \textnormal{c}_1}$, we will utilize \eqref{e:N_c_bad_estimates} and \hyperref[lem:N_c1_decay_estimates]{Lemma~\ref*{lem:N_c1_decay_estimates}}. For $i,j \in \{0,1\}$ with $i+j \leq 1$ we find
\begin{align} \label{e:nonlinear_estimate_c1_I}
     \bigg\| |\, \cdot\, \mp \mathbf{k}_{\textnormal{c}} |^j\partial_{k_1}^i\int_0^t &\eu^{\real(\lambda_1)(t-s)} \mathcal{N}_{\pm \textnormal{c}_1}(s) \ds \bigg\|_{1} \notag \\
     \leq& \, \int_0^t \int_{B_{r_0}(\mathbf{\pm \mathbf{k}_c})} \left| \delta_{i1} \partial_{k_1}\left(\eu^{\real(\lambda_1(\mathbf{k}))(t-s)}\right) \mathcal{N}_{\pm \textnormal{c}_1}(\mathbf{k},s)\right|_{\C^5} \dkbold \ds \notag \\
     &+ \int_0^t \int_{B_{r_0}(\mathbf{\pm \mathbf{k}_c})} \left||\mathbf{k}\mp\mathbf{k}_{\textnormal{c}}|^j\eu^{\real(\lambda_1(\mathbf{k}))(t-s)} \partial_{k_1}^i\mathcal{N}_{\pm \textnormal{c}_1}(\mathbf{k},s)\right|_{\C^5} \dkbold \ds \notag \\
     \begin{split}
        \lesssim& \, \int_0^t \int_{B_{r_0}(\mathbf{\pm \mathbf{k}_c})} \delta_{i1} |\mathbf{k}\mp\mathbf{k}_{\textnormal{c}}|(t-s) \eu^{-\mu|\mathbf{k}\mp\mathbf{k}_{\textnormal{c}}|^2(t-s)} |\mathcal{N}_{\pm \textnormal{c}_1}(\mathbf{k},s)|_{\C^5} \dkbold \ds \\
     &+  \int_0^t \int_{B_{r_0}(\mathbf{\pm \mathbf{k}_c})} |\mathbf{k}\mp\mathbf{k}_{\textnormal{c}}|^j\eu^{-\mu|\mathbf{k}\mp\mathbf{k}_{\textnormal{c}}|^2(t-s)} |\partial_{k_1}^i\mathcal{N}_{\pm \textnormal{c}_1}(\mathbf{k},s)|_{\C^5} \dkbold \ds, 
     \end{split}
\end{align}
from which we obtain for $t < 2$ the short-time bound
\begin{align*}
\eqref{e:nonlinear_estimate_c1_I} &\lesssim \int_{0}^t \delta_{i1} \|\mathcal{N}_{\pm \textnormal{c}_1}(s)\|_{1} +\|\partial_{k_1}^i\mathcal{N}_{\pm \textnormal{c}_1}(s)\|_{1} \ds \lesssim \int_0^2 \delta_{i1}\frac{\eta(t)^2}{(1+s)^2} + \frac{\eta(t)^2}{(1+s)^{2-i}} \ds \\
&\lesssim \eta(t)^2 (1+t)^{-1+i/2-j/2}
\end{align*}
and for $t \geq 2$ the long-time bound
\begin{align*}
\eqref{e:nonlinear_estimate_c1_I} \lesssim& \, \delta_{i1} \bigg( \int_0^1 \int_{\R^2} (t-s) |\mathbf{k}\mp\mathbf{k}_{\textnormal{c}}|\eu^{-\mu|\mathbf{k}\mp\mathbf{k}_{\textnormal{c}}|^2(t-s)} \dkbold \|\mathcal{N}_{\pm \textnormal{c}_1}(s)\|_{\infty} \ds \\
&+ \int_1^{t/2} \int_{\R^2} (t-s) |\mathbf{k}\mp \mathbf{k}_{\textnormal{c}}| \eu^{-\mu|\mathbf{k}\mp\mathbf{k}_{\textnormal{c}}|^2(t-s)} \dkbold \|\mathcal{N}_{\pm \textnormal{c}_1}(s)\|_{\infty} \ds + \int_{t/2}^t (t-s)\|\mathcal{N}_{\pm \textnormal{c}_1}(s)\|_{1} \ds \bigg) \\
&+ \int_0^1 \int_{\R^2} |\mathbf{k}\mp\mathbf{k}_{\textnormal{c}}|^j \eu^{-\mu|\mathbf{k}\mp\mathbf{k}_{\textnormal{c}}|^2(t-s)} \dkbold \|\partial_{k_1}^i\mathcal{N}_{\pm \textnormal{c}_1}(s)\|_{\infty} \ds \\
&+ \int_1^{t/2} \int_{\R^2} |\mathbf{k}\mp\mathbf{k}_{\textnormal{c}}|^j \eu^{-\mu|\mathbf{k}\mp\mathbf{k}_{\textnormal{c}}|^2(t-s)} \dkbold \|\partial_{k_1}^i\mathcal{N}_{\pm \textnormal{c}_1}(s)\|_{\infty} \ds + \int_{t/2}^t\|\partial_{k_1}^i\mathcal{N}_{\pm \textnormal{c}_1}(s)\|_{1} \ds \\
\lesssim& \, \delta_{i1}\left(\int_0^1 \frac{\eta(t)^2}{(t-s)^{1/2}(1+s)} \ds + \int_1^{t/2} \frac{\eta(t)^2}{(t-s)^{1/2}s(1+s)^{1/2}} \ds + \int_{t/2}^{t} (t-s)\frac{\eta(t)^2}{s(1+s)^{3/2}} \ds \right)\\
&+ \int_0^1 \frac{\eta(t)^2}{(t-s)^{1+j/2}(1+s)^{1-i}} \ds + \int_1^{t/2} \frac{\eta(t)^2}{(t-s)^{1+j/2}s^{1-i}(1+s)^{1/2}} \ds + \int_{t/2}^{t} \frac{\eta(t)^2}{s^{1-i}(1+s)^{3/2}} \ds \\
    \lesssim& \, \eta(t)^2(1+t)^{-1+i/2-j/2}.
\end{align*}
Hence, overall we obtain 
\begin{align*}
    \bigg\||\, \cdot \, \mp\mathbf{k}_{\textnormal{c}}|^j \partial_{k_1}^i\int_0^t \eu^{\real(\lambda_1)(t-s)} \mathcal{N}_{\pm \textnormal{c}_1}(s) \ds \bigg\|_{1} \lesssim \eta(t)^2(1+t)^{-1+i/2-j/2}
\end{align*}
for all $t \in [0,T)$ and $i,j \in \{0,1\}$ with $i+j \leq 1$. For the sup-norm, we compute
\begin{align} \label{e:nonlinear_estimate_c1_II}
    \left| \int_0^t \eu^{\real(\lambda_1(\mathbf{k}))(t-s)} \mathcal{N}_{\pm \textnormal{c}_1}(\mathbf{k},s) \ds \right|_{\C^5} \lesssim  \int_0^t  \eu^{-\mu|\mathbf{k}\mp\mathbf{k}_{\textnormal{c}}|^2(t-s)} |\mathcal{N}_{\pm \textnormal{c}_1}(\mathbf{k},s)|_{\C^5} \ds,
\end{align}
where we continue for $t < 1$ by
\begin{align*}
    \eqref{e:nonlinear_estimate_c1_II} \leq \int_0^t \|\mathcal{N}_{\pm \textnormal{c}_1}(s)\|_{\infty} \ds \lesssim \int_0^1 \frac{\eta(t)^2}{1+s} \ds \lesssim \eta(t)^2
\end{align*}
and for $t \geq 1$ by
\begin{align*}
    \eqref{e:nonlinear_estimate_c1_II} \leq \int_0^1 \|\mathcal{N}_{\pm \textnormal{c}_1}(s)\|_{\infty} \ds + \int_1^t \|\mathcal{N}_{\pm \textnormal{c}_1}(s)\|_{\infty} \ds \lesssim \int_0^1 \frac{\eta(t)^2}{1+s} \ds + \int_1^t \frac{\eta(t)^2}{s(1+s)^{1/2}} \ds \lesssim \eta(t)^2
\end{align*}
for all $\mathbf{k} \in \R^2$, where we used the weaker estimate~\eqref{e:N_c_bad_estimates} for short times to avoid the singularity at $s=0$. Overall, we obtain
\begin{align*}
    \left\| \int_0^t \eu^{\real(\lambda_1)(t-s)} \mathcal{N}_{\pm \textnormal{c}_1}(s) \ds \right\|_{\infty} \lesssim \eta(t)^2
\end{align*}
for all $t \in [0,T)$.

\paragraph{Nonlinear Estimates for \texorpdfstring{$\mathbf{u}_{\textnormal{s}}$}{us}.}

We turn our attention to the nonlinear part of the fast decaying remainder $\mathbf{u}_{\textnormal{s}}$. Again we make use of \hyperref[lem:linear_decay]{Lemma~\ref*{lem:linear_decay}} and \hyperref[lem:linear_decay_derivative]{Lemma~\ref*{lem:linear_decay_derivative}} for estimating the exponential, as well as \hyperref[lem:F_estimates]{Lemma~\ref*{lem:F_estimates}} to bound the nonlinearity $\mathcal{N}$. The final integrals are then bounded using \hyperref[lem:integral_estimate]{Lemma~\ref*{lem:integral_estimate}}. For $i \in \{0,1\}$, we compute
\begin{align*} 
    \bigg\| &\partial_{k_1}^i \int_0^t P_{\textnormal{s}}\eu^{L(t-s)}\mathcal{N}(s) \ds \bigg\|_{1} \notag \\
    &\leq \int_0^t \int_{\R^2} \left| \delta_{i1} \partial_{k_1} \left(P_{\textnormal{s}}(\mathbf{k})\eu^{L(\mathbf{k})(t-s)}\right)\mathcal{N}(\mathbf{k},s) +  P_{\textnormal{s}}(\mathbf{k})\eu^{L(\mathbf{k})(t-s)}\partial_{k_1}^i\mathcal{N}(\mathbf{k},s)\right|_{\C^5} \dkbold \ds \notag \\
    &\leq \int_0^t \int_{\R^2} \delta_{i1} (1+(1+|\mathbf{k}|)(t-s)) \eu^{-\theta (t-s)-\eps|\mathbf{k}|^2(t-s)} |\mathcal{N}(\mathbf{k},s)|_{\C^5} \dkbold \ds \notag \\
    &\phantom{\lesssim}+ \int_0^t \int_{\R^2}\eu^{-\theta (t-s)-\eps|\mathbf{k}|^2(t-s)} |\partial_{k_1}^i\mathcal{N}(\mathbf{k},s)|_{\C^5} \dkbold \ds \notag \\
    &\lesssim \int_0^t \int_{\R^2} \delta_{i1} (1+(1+|\mathbf{k}|)(t-s))(1+|\mathbf{k}|) \eu^{-\theta (t-s)-\eps|\mathbf{k}|^2(t-s)} |F(\mathbf{k},s)|_{\C^2} \dkbold \ds \notag \\
    &\phantom{\lesssim}+ \int_0^t \int_{\R^2} (1+|\mathbf{k}|)\eu^{-\theta (t-s)-\eps|\mathbf{k}|^2(t-s)}(|F(\mathbf{k},s)|_{\C^2}+\delta_{i1}|\partial_{k_1}F(\mathbf{k},s)|_{\C^2}) \dkbold \ds \notag \\
    &\lesssim  \int_0^t \delta_{i1} (1+(t-s)^{-1/2}+(t-s)^{1/2}+(t-s)) \eu^{-\theta (t-s)} \|F(s)\|_1 \ds \notag \\
    &\phantom{\lesssim}+\int_0^t (1+(t-s)^{-\frac{1}{2}}) \eu^{-\theta (t-s)}(\|F(s)\|_{1}+\delta_{i1}\|\partial_{k_1}F(s)\|_1) \ds \notag \\
    &\lesssim \delta_{i1} \eta(t)^2 \int_0^t \frac{\eu^{-\theta(t-s)}}{(1+s)^2} +  \frac{\eu^{-\theta(t-s)}}{(t-s)^{1/2}(1+s)^2} + \frac{(t-s)^{1/2} \eu^{-\theta(t-s)}}{(1+s)^2} + \frac{ (t-s)\eu^{-\theta(t-s)}}{(1+s)^2} \ds \notag \\
    &\phantom{\lesssim}+ \eta(t)^2 \int_0^t \frac{\eu^{-\theta (t-s)}}{(1+s)^2} + \frac{\eu^{-\theta (t-s)}}{(t-s)^{1/2}(1+s)^2} + \delta_{i1}  \left( \frac{\eu^{-\theta(t-s)}}{1+s}  +  \frac{\eu^{-\theta(t-s)}}{(t-s)^{1/2}(1+s)}\right) \ds \notag \\
    &\lesssim \eta(t)^2 (1+t)^{-2+i} \notag
\end{align*}
for all $t \in [0,T)$. Lastly, we get the pointwise bound
\begin{align*}
    \bigg|\int_0^t P_{\textnormal{s}}(\mathbf{k})\eu^{L(\mathbf{k})(t-s)}\mathcal{N}(\mathbf{k},s) \ds \bigg|_{\C^5}  \lesssim& \,  \int_0^t\eu^{-\theta (t-s)-\eps|\mathbf{k}|^2(t-s)} |\mathcal{N}(\mathbf{k},s)|_{\C^5} \ds \notag \\
    \lesssim& \,  \int_0^t (1+|\mathbf{k}|)\eu^{-\theta (t-s)-\eps|\mathbf{k}|^2(t-s)} |F(\mathbf{k},s)|_{\C^2} \ds \notag \\
    \lesssim& \,  \int_0^t (1+(t-s)^{-\frac{1}{2}}) \eu^{-\theta (t-s)}\|F(s)\|_{\infty}  \ds \notag \\
    \lesssim& \,  \eta(t)^2 \int_0^t \frac{\eu^{-\theta (t-s)}}{1+s} + \frac{\eu^{-\theta (t-s)}}{(t-s)^{1/2}(1+s)}\ds,
\end{align*}
so that by \hyperref[lem:integral_estimate]{Lemma~\ref*{lem:integral_estimate}} also
\begin{align*}
    \left\| \int_0^t P_{\textnormal{s}} \eu^{L(t-s)}\mathcal{N}(s) \ds \right\|_{\infty} \lesssim \eta(t)^2 (1+t)^{-1}
\end{align*}
for all  $t \in[0,T)$.

\subsection{Ruling out blow-up} \label{sec:no_blow_up}

Combining the estimates on the linear \hyperref[sec:linear_estimates_key]{Section~\ref*{sec:linear_estimates_key}} and nonlinear part \hyperref[sec:nonlinear_estimates_key]{Section~\ref*{sec:nonlinear_estimates_key}} of the Duhamel formulations \eqref{e:duhamel_formulations}, we arrive at the key estimate \eqref{e:key_estimate}. As discussed before \hyperref[sec:linear_estimates_key]{Section~\ref*{sec:key_estimate}}, it follows that $\eta(t) \lesssim \delta$ for all $t \in [0,T)$. Consequently, we argue that the blow-up \eqref{e:blow_up} cannot occur, so that it must hold $T=\infty$. Indeed, recalling that $\mathbf{u} = (\hat{\rho},\iu k_1 \hat{\rho}, \iu k_1 \hat{\nu}, \iu k_2 \hat{\rho}, \iu k_2 \hat{\nu})^{\top}$ and decomposition \eqref{e:decomposition_II}, a straightforward computation shows
\begin{align} \label{e:blow_up_prevention_I}
    \|\hat{\rho}(t)\|_{W_1(\R^2)} &\lesssim \|\mathbf{u}(t)\|_{W(\R^2)^5} 
    \lesssim \eta(t) \lesssim \delta
\end{align}
and analogously $\||\, \cdot \,|\hat{\nu}(t)\|_{1}, \||\, \cdot \,|\hat{\nu}(t)\|_{\infty}\lesssim \delta$ for all $t \in [0,T)$. To rule out blow-up for the remaining norms in $\|\hat{\nu}(t)\|_{W_1(\R^2)}$, namely $\|\hat{\nu}(t)\|_{W(\R^2)}$ and $\|\partial_{k_1}|\, \cdot \,|\hat{\nu}(t)\|_{1}$ we ought to proceed differently, as $\mathbf{u}$ does not contain $\hat{\nu}$ itself as a component. Instead, we work with $\Tilde{\mathbf{u}}=(\hat{\rho},\hat{\nu})^{\top}$ as solution to \eqref{e:fourier_pert_eq}. Since much of the strategy to bound $\hat{\nu}$ will be a repetition of arguments already carried out for $\mathbf{u}$, we only sketch the approach. 

Analogously to \eqref{e:decomposition}, one may decompose the solution $\Tilde{\mathbf{u}}$ as
\begin{align} \label{e:decomposition_III}
    \Tilde{\mathbf{u}} = \Tilde{\mathbf{u}}_{\textnormal{c}_0} + \Tilde{\mathbf{u}}_{\textnormal{c}_1} + \Tilde{\mathbf{u}}_{-\textnormal{c}_1} + \Tilde{\mathbf{u}}_{\textnormal{s}},
\end{align}
with $\Tilde{\mathbf{u}}_{\textnormal{c}_0}$ and $\Tilde{\mathbf{u}}_{\pm \textnormal{c}_1}$ capturing the behaviour of the critical modes around $\mathbf{0}$ and $\pm \mathbf{k}_{\textnormal{c}}$, respectively. One may then write down their Duhamel formulations resembling \eqref{e:duhamel_formulations} and derive estimates for the linear evolution analogous to \hyperref[lem:linear_decay]{Lemma~\ref*{lem:linear_decay}} and \hyperref[lem:linear_decay_derivative]{Lemma~\ref*{lem:linear_decay_derivative}}. The key is now that the nonlinearity in \eqref{e:fourier_pert_eq} does not depend on $\hat{\nu}$ itself, but only on $\iu k_1\hat{\nu}$ and $\iu k_2\hat{\nu}$ and may hence be bounded directly with respect to $\mathbf{u}$ (or $\eta$). Indeed, using Young's inequality as for \eqref{e:F_norm_estimates}, one finds $\|\Tilde{\mathcal{N}}(s)\|_j \lesssim \delta^2 (1+s)^{-1-1/j}$ for $j \in [1,\infty]$. Equipped with these estimates, one may proceed to bound the norms of the Duhamel formulations for the different components in \eqref{e:decomposition_III}. Exemplarily, one finds
\begin{align} \label{e:nu_estimate}
\|\Tilde{\mathbf{u}}_{\textnormal{c}_0}(t)\|_j 
&\lesssim \left\| \eu^{-\mu|\, \cdot \,|^2t}\Tilde{\mathbf{u}}_{\textnormal{c}_0}(0) \right\|_{j} + \int_0^t \left\| \eu^{-\mu|\, \cdot \,|^2(t-s)} \Tilde{\mathcal{N}}_{\textnormal{c}_0}(s)\right\|_{j} \ds,
\end{align}
which for $t < 1$ can be bounded by
\begin{align*}
    \eqref{e:nu_estimate} \leq \|\Tilde{\mathbf{u}}_{\textnormal{c}_0}(0)\|_{j}  + \int_0^t \|\Tilde{\mathcal{N}}_{\textnormal{c}_0}(s)\|_{j} \ds \lesssim \delta + \int_0^t \frac{\delta^2}{(1+s)^{1+1/j}}\ds \lesssim \delta \frac{\ln(2+t)}{(1+t)^{1/j}}
\end{align*}
and for $ t \geq 1$ by
\begin{align*}
    \eqref{e:nu_estimate} &\leq \|\eu^{-\mu|\, \cdot \,|^2t}\|_{j} \|\Tilde{\mathbf{u}}_{\textnormal{c}_0}(0)\|_{\infty}  + \int_0^{t/2} \|\eu^{-\mu|\, \cdot \,|^2(t-s)}\|_{j}\|\Tilde{\mathcal{N}}_{\textnormal{c}_0}(s)\|_{\infty} \ds + \int_{t/2}^t \|\Tilde{\mathcal{N}}_{\textnormal{c}_0}(s)\|_{j} \ds \\
    &\lesssim \frac{\delta}{t^{1/j}}+ \int_0^{t/2} \frac{\delta^2}{(t-s)^{1/j}(1+s)} \ds + \int_{t/2}^t \frac{\delta^2}{(1+s)^{1+1/j}} \ds \lesssim \delta \frac{\ln(2+t)}{(1+t)^{1/j}}.
\end{align*}
Analogously, one bounds the remaining components in \eqref{e:decomposition_III} and arrives at
\begin{align} \label{e:hat_nu_bound}
    \|\hat{\nu}(t)\|_{j} \lesssim \delta \frac{\ln(2+t)}{(1+t)^{1/j}}
\end{align}
for all $t \in [0,T)$ and $j \in [1,\infty]$. Combined with \eqref{e:blow_up_prevention_I}, one ultimately establishes both
\begin{align} \label{e:blow_up_prevention_II}
    \|\hat{\rho}(t)\|_{W_1(\R^2)} \lesssim \delta \quad \text{ and } \quad  \|\hat{\nu}(t)\|_{W_1(\R^2)} \lesssim \delta \ln(2+t)
\end{align}
for all $t \in [0,T)$, ruling out the blow-up \eqref{e:blow_up}. We conclude that $T=\infty$.

\subsection{Establishing the decay rates in physical space} \label{sec:physical_decay_rates}

The desired decay rates for $\rho$ and $\nabla \nu$ in physical space now follow readily from the definition of $\eta$. Indeed, by \eqref{e:decomposition_II} we know that
\begin{align*}
    \|\mathbf{u}(t)\|_j \leq \|\mathbf{w}_{\textnormal{c}_0}(t)\|_{j} + \|\mathbf{w}_{\textnormal{c}_1}(t)\|_{j} + \|\mathbf{w}_{-\textnormal{c}_1}(t)\|_{j}+ \|\mathbf{u}_{\textnormal{s}}(t)\|_{j} \lesssim \eta(t)(1+t)^{-1/j} \lesssim  \delta(1+t)^{-1/j}
\end{align*}
for all $t \in [0,T)$ and $j\in \{1, \infty\}$ and by interpolation, this extends to $\|\mathbf{u}(t)\|_j \lesssim \delta(1+t)^{-1/j}$ for all $j\in[1,\infty]$. Recalling \eqref{e:hat_nu_bound}, an application of the inverse Hausdorff-Young inequality now yields
\begin{align*}
    \|\rho(t)\|_{p} &\lesssim \|\hat{\rho}(t)\|_{p'} = \|u_1(t)\|_{p'} \leq \|\mathbf{u}(t)\|_{p'} \lesssim  \delta(1+t)^{-1/p'}, \\
    \|\nu(t)\|_{p} &\lesssim \|\hat{\nu}(t)\|_{p'}  \lesssim  \delta \frac{\ln(2+t)}{(1+t)^{1/p'}},
\end{align*}
and
\begin{align*}
    \|\nabla \rho(t)\|_{p} &\lesssim  \|\mathcal{F}(\nabla \rho(t))\|_{p'}  \lesssim \|| \, \cdot \, |\hat{\rho}(t)\|_{p'} \leq \|u_2(t)\|_{p'} + \|u_4(t)\|_{p'} \lesssim \|\mathbf{u}(t)\|_{p'}  \lesssim \delta(1+t)^{-1/p'}, \\
    \|\nabla \nu(t)\|_{p} &\lesssim  \|\mathcal{F}(\nabla \nu(t))\|_{p'}  \lesssim \|| \, \cdot \, |\hat{\nu}(t)\|_{p'} \leq \|u_3(t)\|_{p'} + \|u_5(t)\|_{p'} \lesssim \|\mathbf{u}(t)\|_{p'}  \lesssim \delta(1+t)^{-1/p'}
\end{align*}
for all $t \in [0,T)$ and $p \in [2,\infty]$ with $1/p + 1/p'=1$. Finally, we undo the rescaling from the beginning and set $(\varrho,\upsilon)(\mathbf{x},t)\coloneqq (\rho,\nu)(\kappa\mathbf{x}-\mathbf{c}\kappa^2 t,\kappa^2t)$. By the translational invariance of the involved norms, we readily find that 
\begin{align*}
    \varrho, \upsilon \in C([0,\infty),H^2(\R^2)) \cap C^1([0,\infty),L^2(\R^2))   
\end{align*}
and that, up to constants, $\varrho$ and $\upsilon$ display the same decay rates as $\rho$ and $\nu$, i.e., \eqref{e:decay_rates_1} and \eqref{e:decay_rates_2} hold. Setting
\begin{align*}
    A(\mathbf{x},t) \coloneqq A_{\textnormal{rw}}(\mathbf{x},t)\eu^{\varrho(\mathbf{x},t)+\iu\upsilon(\mathbf{x},t)},
\end{align*}
one readily verifies that $A$ solves \eqref{e:cGL} with initial condition \eqref{e:initial_condition} and, using the continuous embedding $H^2(\R^2) \hookrightarrow L^\infty(\R^2)$, also that \eqref{e:A_regularity} holds. Uniqueness follows from the uniqueness of solutions to~\eqref{e:phys_pert_eq}. This finishes the proof of \hyperref[thm:main]{Theorem~\ref*{thm:main}}. \qed

\begin{remark}
    It is possible to extract more information on the profile of the functions $\varrho$ and $\upsilon$ or their regularity and localization in Fourier space. For instance, using that $\hat{\rho}(t)$  and $\hat{\nu}(t)$ lie in $\Tilde{W}^{1,1}_2(\R^2)$ and employing the bounds in \eqref{e:blow_up_prevention_II}, one obtains the pointwise estimates
    \begin{align*}
        |\partial^{j}_{x_i} \rho(\mathbf{x},t)| \lesssim \frac{\|\hat{\rho}(t)\|_{\Tilde{W}^{1,1}_j}}{1+|x_1|}\lesssim  \frac{\delta}{1+|x_1|}\quad \text{ and } \quad |\partial^{j}_{x_i} \nu(\mathbf{x},t)| \lesssim \frac{\|\hat{\nu}(t)\|_{\Tilde{W}^{1,1}_j}}{1+|x_1|}\lesssim  \delta \frac{\ln(2+t)}{1+|x_1|},
    \end{align*}
    and hence after rescaling also
    \begin{align*}
        |\partial^{j}_{x_i} \varrho(\mathbf{x},t)| \lesssim  \frac{\delta}{1+|\kappa x_1-2(a-b)\kappa^2 t|}\quad \text{ and } \quad |\partial^{j}_{x_i} \upsilon(\mathbf{x},t)| \lesssim  \delta \frac{\ln(2+\kappa^2 t)}{1+|\kappa x_1-2(a-b)\kappa^2 t|}
    \end{align*}
    for all $\mathbf{x}=(x_1,x_2) \in \R^2$, $t \geq 0$ and $i \in \{1,2\}$, $j \in \{0,1\}$. 
\end{remark}

\begin{proof} \hspace{-5pt} \textit{(of \hyperref[cor:main]{Corollary~\ref*{cor:main}})}
    Using the decay rates from \hyperref[thm:main]{Theorem~\ref*{thm:main}} one sees that $\|\varrho(t)+ \iu \upsilon(t)\|_{\infty} \lesssim \delta_0$ for all $t \geq 0$. We then directly compute for $p \in [2,\infty]$ that
    \begin{align*}
        \|A(t)-A_{\textnormal{rw}}(t)\|_{p} &= \|A_{\textnormal{rw}}(t) (\eu^{\varrho(t)+ \iu \upsilon(t)}-1)\|_{p} = a_0 \|\eu^{\varrho(t)+\iu \upsilon(t)}-1\|_{p} \\
        &\lesssim_{\delta_0} \|\varrho(t)+ \iu \upsilon(t)\|_{p} \leq \|\varrho(t)\|_{p}+\|\upsilon(t)\|_{p} \\
        &\lesssim \delta\frac{\ln{(2+t)}}{(1+t)^{1/p'}}
    \end{align*}
    for all $t \geq 0$.
\end{proof}

\appendix
\section{Appendix} \label{app}

\subsection{Proofs for~\S\ref{sec:local_existence}} \label{app:1}

\begin{proof} \hspace{-5pt} \textit{(of \hyperref[lem:semigroup_generation]{Lemma~\ref*{lem:semigroup_generation}})}
    One first verifies that the matrix-valued multiplication operator $\mathcal{M}\colon W_2(\R^2)^2\subseteq W(\R^2)^2 \rightarrow W(\R^2)^2$ defined by
    \begin{align*}
        (\mathcal{M}\mathbf{w})(\mathbf{k}) &= M(\mathbf{k})\mathbf{w}(\mathbf{k}) \coloneqq \begin{pmatrix} -|\mathbf{k}|^2 & a|\mathbf{k}|^2 \\ -a|\mathbf{k}|^2 & -|\mathbf{k}|^2 \end{pmatrix}\mathbf{w}(\mathbf{k})
    \end{align*}
    is sectorial with sectoriality angle $\frac{\pi}{2} - \arctan(|a|) > 0$, where we use the convention from \cite[Definition II.4.1]{engel_one-parameter_2000}. Hence, by \cite[Theorem II.4.6]{engel_one-parameter_2000}, $\mathcal{M}$ generates an analytic $C_0$-semigroup on $W(\R^2)^2$. Next, we note that the principal part of $\Tilde{L}(\mathbf{k})$ is given by $M(\mathbf{k})$ and that of $L(\mathbf{k})$ by
    \begin{align*}
    \begin{pmatrix} -|\mathbf{k}|^2 & 0 & 0 \\ 0 & M(\mathbf{k}) & 0 \\ 0 & 0 & M(\mathbf{k}) \end{pmatrix}.
    \end{align*}
    Therefore, using Young's product inequality with $\eps > 0$, one finds that the lower-order remainder $\Tilde{L}- \mathcal{M}$ is relatively small with respect to $\mathcal{M}$, and the same respective statement holds for $L$. The claimed generation properties now follow from the perturbation result \cite[Theorem III.2.10]{engel_one-parameter_2000}. The fact that they are again multiplication operators follows as in \cite[Proposition 3.1]{engel_operator_1995_long}.
\end{proof}

\begin{proof}
    \hspace{-5pt} \textit{(of \hyperref[thm:local_existence]{Theorem~\ref*{thm:local_existence}})}  We aim to first solve \eqref{e:fourier_pert_eq}. From \hyperref[lem:semigroup_generation]{Lemma~\ref*{lem:semigroup_generation}} we know that $\Tilde{L}$ generates an analytic $C_0$-semigroup on $W(\R^2)^2$. Using Young's convolution inequality, it is straightforward to verify that $\Tilde{\mathcal{N}}$ is locally Lipschitz continuous from the intermediate space $W_1(\R^2)^2$ to $W(\R^2)^2$. An application of \cite[Theorem 7.1.3 and Proposition 7.1.10]{lunardi_analytic_2012} yields the existence of a unique solution $(\hat{\rho}, \hat{\nu})^{\top} \in  C([0,T),W_2(\R^2)^2) \cap C^1([0,T),W(\R^2)^2)$ to \eqref{e:fourier_pert_eq} with initial conditions $(\hat{\rho}_0, \hat{\nu}_0)^{\top} \in W_2(\R^2)^2$ and \cite[Proposition 7.1.8]{lunardi_analytic_2012} gives the blow-up alternative \eqref{e:blow_up}. 
    
    Note that $W(\R^2)\subseteq L^2(\R^2)$ and $W_2(\R^2) \subseteq L_2^2(\R^2)$. Hence, we may take the inverse Fourier transform of $(\hat{\rho}, \hat{\nu})$ which yields a solution $(\rho, \nu)^{\top} \in  C([0,T), H^2(\R^2)^2) \cap C^1([0,T), L^2(\R^2)^2)$ to \eqref{e:phys_pert_eq} with initial data $(\rho_0, \nu_0)^{\top}$. Finally, since  $\rho_0$, $\nu_0$ are real-valued it follows from \eqref{e:phys_pert_eq} that so are $\rho(t)$ and $\nu(t)$ for all $t \in [0,T)$.
\end{proof}

\begin{proof}
    \hspace{-5pt} \textit{(\hyperref[cor:local_existence]{Corollary~\ref*{cor:local_existence}})}    Let $(\rho, \nu)^{\top}$ be the solution from \hyperref[thm:local_existence]{Theorem~\ref*{thm:local_existence}} with initial data $(\hat{\rho}_0,\hat{\nu}_0)\in W_2(\R^2)^2$. Since $(\hat{\rho}, \hat{\nu})^{\top}$ lies in $C([0,T),W_2(\R^2)^2)\cap C^1([0,T),W(\R^2)^2)$ we find that the function $\mathbf{u}= (\hat{\rho},\iu k_1 \hat{\rho}, \iu k_1 \hat{\nu}, \iu k_2 \hat{\rho}, \iu k_2 \hat{\nu})^{\top}$ lies in $C([0,T),W_1(\R^2)^5)\cap C^1([0,T),W_{-1}(\R^2)^5)$. Moreover, $\mathbf{u}$ is a classical solution to the extrapolated problem
\begin{align*}
 \mathbf{u}_t = L_{-1}\mathbf{u}+\mathcal{N}(\mathbf{u}),    
\end{align*}
with initial datum $\mathbf{u}(0)=(\hat{\rho}_0,\iu k_1 \hat{\rho}_0, \iu k_1 \hat{\nu}_0, \iu k_2 \hat{\rho}_0, \iu k_2 \hat{\nu}_0)^{\top}$, where the extrapolated operator $L_{-1}: W(\R^2)^5 \rightarrow W_{-2}(\R^2)^5$ has the same matrix representation as $L$ in \eqref{e:operator_L}, cf.\phantom{-}also \cite[Example II.5.7]{engel_one-parameter_2000}. We know from \hyperref[lem:semigroup_generation]{Lemma~\ref*{lem:semigroup_generation}} that $L$ generates a $C_0$-semigroup on $W(\R^2)^5$ and hence, by \cite[Theorem II.5.5]{engel_one-parameter_2000}, so does $L_{-1}$ on $W_{-2}(\R^2)^5$. From the regularity of $\mathbf{u}$ we get that $\mathcal{N}(\mathbf{u}) \in C([0,T),W(\R^2)^5)$. Therefore we may apply \cite[Proposition 4.1.2]{lunardi_analytic_2012} to see that $\mathbf{u}$ satisfies the variation of constants formula w.r.t.\phantom{-}$L_{-1}$, i.e.,
\begin{align} \label{e:extrapolated_duhamel}
\mathbf{u}(t)=\eu^{L_{-1}t}\mathbf{u}(0)+\int_0^t \eu^{L_{-1}(t-s)}\mathcal{N}(\mathbf{u}(s)) \ds
\end{align}
for $t \in [0,T)$. Moreover, since $\mathcal{N}(\mathbf{u}(s)) \in W(\R^2)^5$ for all $s \in [0,T)$ and $\mathbf{u}(0)\in W_1(\R^2)^5 \subseteq W(\R^2)^5$, it follows directly from \eqref{e:extrapolated_duhamel} that $\mathbf{u}$ also satisfies the variation of constants formula w.r.t\phantom{-}$L$, as the semigroup generated by $L_{-1}$ is an extension of the one generated by $L$.
\end{proof}

\subsection{Proofs for~\S\ref{sec:spectral_analysis}} \label{app:2}

\begin{proof} \hspace{-5pt} \textit{(of \hyperref[lem:eckhaus]{Lemma~\ref*{lem:eckhaus}})}
   Fix $\kappa \in (-1,1)\setminus \{0\}$ and recall that $\sigma(\kappa)=(a_0(\kappa)/\kappa)^2>0$. From the preceding discussion, we know that it suffices to investigate the spectral curve $\lambda_1=\lambda_1(\kappa)$. The rest of the spectrum of $L(\kappa)$ is stable and uniformly bounded away from the imaginary axis. We already know that $\lambda_1(\mathbf{0})=0$. To find other potential intersection points with the imaginary axis we take $\mathbf{k} \in \R^2$ and compute
   \renewcommand{\arraystretch}{1}
   \begin{alignat}{2}
    &\real(\lambda_1(\mathbf{k}))
    &&= 0
    \notag \\
    \Leftrightarrow\quad
    &-|\mathbf{k}|^2+\sigma(\real(\omega(\mathbf{k}))-1)
    &&= 0
     \notag \\
    \Leftrightarrow\quad
    &\sigma\real(\omega(\mathbf{k}))
    &&=|\mathbf{k}|^2+\sigma \label{e:real_part_omega}\\
    \Leftrightarrow\quad
    &\sigma\big(\real(\omega(\mathbf{k}))
       +\iu\imag(\omega(\mathbf{k}))\big)
    &&=|\mathbf{k}|^2+\sigma+\iu\sigma\imag(\omega(\mathbf{k}))
    \notag \\
    \Rightarrow \quad
    &\sigma^2\omega(\mathbf{k})^2
    &&=\big(|\mathbf{k}|^2+\sigma+\iu y(\mathbf{k})\big)^2,  \label{e:finding_touching_points}
    \end{alignat}
    where $y(\mathbf{k}) \coloneqq \sigma \imag(\omega(\mathbf{k}))$. The real and imaginary parts of the quantity $\omega(\mathbf{k})^2 = 1-\gamma(\mathbf{k})^2-2b\gamma(\mathbf{k})$ are given by
    \begin{align*}
    \real (\omega(\mathbf{k})^2) = 1-\frac{a^2|\mathbf{k}|^4-4k_1^2}{\sigma^2}-2b\frac{a|\mathbf{k}|^2}{\sigma}, \quad \textnormal{ and } \quad
    \imag (\omega(\mathbf{k})^2) = \frac{4a|\mathbf{k}|^2k_1}{\sigma^2}+\frac{4bk_1}{\sigma}. 
\end{align*}
Plugging those expressions into \eqref{e:finding_touching_points},
we find that $\real (\lambda_1(\mathbf{k})) = 0$ necessitates
\begin{align} \label{e:imag_part_omega}
    y^2 = (1+a^2)|\mathbf{k}|^4+2\sigma(1+ab)|\mathbf{k}|^2-4k_1^2 \quad \textnormal{and} \quad y = \frac{2\left(a|\mathbf{k}|^2 +b\sigma\right)k_1}{|\mathbf{k}|^2+\sigma},
\end{align}
which in turn implies
\begin{align*}
0=& \, (1+a^2)|\mathbf{k}|^8 +2\sigma\left((1+a^2)+(1+ab)\right)|\mathbf{k}|^6+\sigma^2\left((1+a^2)+4(1+ab)\right)|\mathbf{k}|^4+2\sigma^3(1+ab)|\mathbf{k}|^2 \\
&-4(1+a^2)|\mathbf{k}|^4k_1^2-8\sigma(1+ab)|\mathbf{k}|^2k_1^2-4\sigma^2(1+b^2)k_1^2\\
\eqqcolon& \,  \, P(\mathbf{k}).
\end{align*}
In a similar fashion, one sees that $\real(\lambda_1(\mathbf{k})) \lessgtr 0$ implies $0 \lessgtr P(\mathbf{k})$. Thus we overall obtain that $\sgn(\real(\lambda_1(\mathbf{k}))=-\sgn(P(\mathbf{k}))$. Looking at the lowest-order terms of $P$,
\begin{align} \label{e:lowest_order_coefficient}
     2\sigma^2\left(\sigma(1+ab)|\mathbf{k}|^2-2(1+b^2)k_1^2\right), 
\end{align}
we see that it is necessary that $1+ab > 0$ in order to have spectral stability for any value of $\sigma$ (and hence for any value of $\kappa$). If $1+ab>0$, then taking $\sigma$ large enough (or equivalently $|\kappa|$ small enough) will ensure spectral stability, as then all the coefficients of $P$ will be positive. Moreover, spectral stability then necessitates $\sigma > 1$, as for $\sigma \leq 1$ we find
\begin{align*}
    P(1,0)&=(1+a^2)(\sigma^2+2\sigma-3)+(1+ab)(2\sigma^3+4\sigma^2-6\sigma)-4\sigma^2(1+b^2) < 0
\end{align*}
so that $\real(\lambda_1(1,0))>0$. Finally, we claim that to investigate spectral stability it suffices to follow the one-dimensional analysis carried out in \cite{van_harten_modulated_1995} and study only $P(k_1,0)$. Note first that, as pointed out, we may, without loss of generality, assume $1+ab > 0$ and $\sigma > 1$. Assume now that $P(k_1,0) \geq 0$ for some $k_1 \in \R$. For $k_2 \neq 0$ we compute
\begin{align*}
    P(k_1,k_2) - P(k_1,0) >& \, 4(1+a^2)k_1^6k_2^2 +6\sigma\left((1+a^2)+(1+ab)\right)(k_1^4k_2^2+k_1^2k_2^4)\\
    &+ 2\sigma^2\left((1+a^2)+4(1+ab)\right)k_1^2k_2^2-4(1+a^2)(2k_1^2k_2^2+k_2^4)k_1^2 -8\sigma(1+ab)k_1^2k_2^2\\
    \geq& \,  4(1+a^2)k_1^6k_2^2 + 2\sigma^2(1+a^2)k_1^2k_2^2-2(1+a^2)k_1^4k_2^2 \\
    \geq& \, 4(1+a^2)k_1^6k_2^2 + 2\sigma^2(1+a^2)k_1^2k_2^2-(1+a^2)(k_1^2k_2^2+k_1^6k_2^2) \\
    \geq& \,  3(1+a^2)k_1^6k_2^2+(1+a^2)k_1^2k_2^2\\
    \geq& \,  0,
\end{align*}
showing that $\real(\lambda_1(k_1,0)) \leq 0$ implies $\real(\lambda_1(k_1,k_2)) < 0$ for all $k_2 \in \R \setminus \{0\}$. And so, for spectral stability and instability considerations, it is indeed enough to focus only on $P(k_1,0)$. Since $P(k_1,0)$ is precisely the polynomial that appears in the stability investigation of the one-dimensional case, we recover the same parameter regimes $\mathcal{A}_\textnormal{l}$ and $\mathcal{A}_\textnormal{s}$ for long- and shortwave destabilization as in \cite{van_harten_modulated_1995} and the claims follow.
\end{proof}

\begin{proof} \hspace{-5pt} \textit{(of \hyperref[lem:transform]{Lemma~\ref*{lem:transform}})} Denote $\sigma_0=\sigma(\kappa_0)$. We know from the discussion at the beginning of~\S\ref{sec:spectral_analysis}, that the eigenvalues $-|\mathbf{k}|^2-2\sigma_0$ and $\lambda_2(\mathbf{k})$ are stable and uniformly bounded away from the imaginary axis. We argue that there exists an $r_0 > 0$ such that for $\mathbf{k} \in B_{r_0}(\mathbf{0})\cup B_{r_0}(\pm \mathbf{k}_{\textnormal{c}})$ they are distinct from $\lambda_1(\mathbf{k})$. This follows if $\lambda_1$ is continuous in a neighborhood of $\mathbf{k}$ for $\mathbf{k}=\mathbf{0}$ and $\mathbf{k}=\pm \mathbf{k}_{\textnormal{c}}$, as we already know that $\real(\lambda_1(\mathbf{0}))=0$ and $\real(\lambda_1(\pm \mathbf{k}_{\textnormal{c}}))=0$, whereas $\real(\lambda_2(k)) \leq -\sigma$ and $-|k|^2-2\sigma < - \sigma$. We argue that $\lambda_1$ is real-analytic in a neighborhood of $\mathbf{k}$ for $\mathbf{k}=\mathbf{0}$ and $\mathbf{k}=\pm \mathbf{k}_{\textnormal{c}}$. As discussed in~\S\ref{sec:spectral_analysis}, this follows if those points do not lie in $\Gamma$, i.e., if the expression $h(\mathbf{k}) \coloneqq 1-\gamma(\mathbf{k})^2-2b\gamma(\mathbf{k})$ does not lie on the non-positive real axis. Indeed, for $\mathbf{k}=\mathbf{0}$ one directly computes that $\real(h(\mathbf{0}))=1$ and for $\mathbf{k}=\pm \mathbf{k}_{\textnormal{c}}$ that 
    \begin{align*}
        \imag(h(\pm \mathbf{k}_{\textnormal{c}}))=\frac{4a(\pm k_{\textnormal{c}})^3+4b\sigma_0(\pm k_{\textnormal{c}})}{\sigma_0^2},
    \end{align*}
which vanishes if and only if $ak_{\textnormal{c}}^2=-b\sigma_0$. The latter is never possible, since $a$, $b \in \mathcal{A}_\textnormal{s}$ are nonzero and have the same sign. 

Lastly, we note that, due to the block structure of $L(\mathbf{k})$, the eigenvalue $\lambda_1(k)$ has algebraic and geometric multiplicity two. The rest of the claims follow from standard perturbation theory, cf. \cite[Chapter II]{kato_perturbation_2013}. The additional fact that $S$ can be chosen to satisfy $S(-\mathbf{k})=\overline{S(\mathbf{k})}$ follows from $L(-\mathbf{k})=\overline{L(\mathbf{k})}$.
\end{proof}

\begin{proof} \hspace{-5pt} \textit{(of \hyperref[lem:quadratic_touchings]{Lemma~\ref*{lem:quadratic_touchings}})}
    Denote $\sigma_0=\sigma(\kappa_0)$. In the proof of \hyperref[lem:transform]{Lemma~\ref*{lem:transform}} we verified that $\lambda_1$ is real-analytic in a neighborhood of $\mathbf{k}$ for $\mathbf{k}=\mathbf{0}$ and $\mathbf{k}=\pm \mathbf{k}_{\textnormal{c}}$.
    We may thus Taylor expand $\lambda_1$ around the touching points. We already know that $\real(\lambda_1(\mathbf{k})) \leq 0$ for all $\mathbf{k} \in \R^2$ and $\real(\lambda_1(\mathbf{k})) = 0$ if and only if $\mathbf{k}=\mathbf{0}$ or $\mathbf{k}=\pm \mathbf{k}_{\textnormal{c}}$. Hence the real parts of the constant and first-order terms of the expansion of $\lambda_1$ around $\mathbf{k}=\mathbf{0}$ and $\mathbf{k}=\pm \mathbf{k}_{\textnormal{c}}$ must vanish. It thus suffices to show that the real part of the Hessian
    \begin{align*}
        H(\lambda_1(\mathbf{k}))=\begin{pmatrix} \partial_{k_1}^2\lambda_1(\mathbf{k}) & \partial_{k_2,k_1}\lambda_1(\mathbf{k}) \\
        \partial_{k_1,k_2} \lambda_1(\mathbf{k}) & \partial_{k_2}^2 \lambda_1(\mathbf{k})\end{pmatrix}
    \end{align*}
    at $\mathbf{k}=\mathbf{0}$ and $\mathbf{k}=\pm \mathbf{k}_{\textnormal{c}}$ is a diagonal matrix with non-vanishing (thus necessarily negative) diagonal entries. The claims then follow from Taylor's Theorem upon choosing $r_0 > 0$ small enough. A straightforward computation gives
    \begin{align} \label{e:lambda_derivatives}
    \begin{aligned}
        \partial_{k_i}\lambda_1(\mathbf{k})=& \, -2k_i-2\iu b \delta_{1i}-\frac{1}{\omega(\mathbf{k})}(\gamma(\mathbf{k})+b)(2ak_{i}-2\iu\delta_{1i})
    \end{aligned}
    \end{align}
    and
    \begin{align} \label{e:lambda_second_derivatives}
    \begin{aligned}
        \partial_{k_i,k_j}\lambda_1(\mathbf{k})=& \, -2\delta_{ij}-\frac{1}{\sigma_0\omega(\mathbf{k})^3}(\gamma(\mathbf{k})+b)^2(2ak_{i}-2\iu\delta_{1i})(2ak_{j}-2\iu\delta_{1j})\\
        &-\frac{1}{\sigma_0\omega(\mathbf{k})}\left((2ak_{i}-2\iu\delta_{1i})(2ak_{j}-2\iu\delta_{1j})+2a\sigma_0\gamma(\mathbf{k})\delta_{ij}+2ab\sigma_0\delta_{ij}\right)
    \end{aligned}
    \end{align}
    for $i,j \in \{1,2\}$ and all $\mathbf{k} \in \R^2\setminus \Gamma$ and at the points $\mathbf{k}=\mathbf{0}$ and $\mathbf{k}=\pm \mathbf{k}_{\textnormal{c}}$ we know from \eqref{e:real_part_omega}, \eqref{e:imag_part_omega} that $\omega(\mathbf{k})$ is given by
    \begin{align} \label{e:omega}
        \omega(\mathbf{k}) =1+\frac{|\mathbf{k}|^2}{\sigma_0}+\iu \frac{2(a|\mathbf{k}|^2+b\sigma_0)k_1}{\sigma_0(|\mathbf{k}|^2+\sigma_0)}.
    \end{align}
    One now readily verifies that the mixed derivatives at $\mathbf{k}=(\mathbf{0,0})$ and $\mathbf{k}=\pm \mathbf{k}_{\textnormal{c}}$ vanish. Moreover, \eqref{e:lambda_second_derivatives} and \eqref{e:omega} yield
    \begin{align*}
        \partial_{k_1}^2 \lambda_1(\mathbf{0,0}) &= -2 \sigma_0^{-1}(\sigma_0(1+ab)-2(1+b^2)), \\
        \partial_{k_2}^2 \lambda_1(\mathbf{0,0}) &= -2(1+ab),
    \end{align*}
    which are both negative, since we know that $1+ab>0$ for $a$, $b \in \mathcal{A}_\textnormal{s}$ and $\sigma_0(1+ab)-2(1+b^2) > 0$ by the discussion around \eqref{e:lowest_order_coefficient}. Hence, we have verified that the touching at $\mathbf{k}=(\mathbf{0,0})$ is quadratic.
    
    Next, we take the real part in \eqref{e:lambda_second_derivatives} to find
    \begin{align*}
        \real(\partial_{k_2}^2 \lambda_1(\pm \mathbf{k}_{\textnormal{c}})) =& \, -2 \Big( (1+a^2)k_{\textnormal{c}}^8+(4+3a^2+ab)\sigma_0k_{\textnormal{c}}^6+\sigma_0(6 \sigma_0+a^2(3\sigma_0-4)\\
        &+ab(3\sigma_0+4))k_{\textnormal{c}}^4 +\sigma_0^2(a^2\sigma_0 +4(b^2+\sigma_0)+ ab(3\sigma_0-4))k_{\textnormal{c}}^2+(1+ab)\sigma_0^4 \Big) \\
        &\times \Big(k_{\textnormal{c}}^8+4(a^2+\sigma_0)k_{\textnormal{c}}^6 + (6\sigma_0+8ab)\sigma_0k_{\textnormal{c}}^4 +4\sigma_0^2(b^2+\sigma_0)k_{\textnormal{c}}^2 + \sigma_0^4 \Big)^{-1}.
    \end{align*}
    Using again that $ab > -1$ for $(a,b) \in \mathcal{A}_{\textnormal{s}}$ and $\sigma_0>0$ one readily verifies that the denominator in the above is positive for all values of $k_{\textnormal{c}} > 0$. Thus $\real(\partial_{k_2}^2 \lambda_1(\pm \mathbf{k}_{\textnormal{c}})) < 0$ if and only if
    \begin{align} \label{e:polynomial_condition}
    \begin{aligned}
        0<& \, (1+a^2)k_{\textnormal{c}}^8+(4+3a^2+ab)\sigma_0k_{\textnormal{c}}^6+\sigma_0(6 \sigma_0+a^2(3\sigma_0-4)+ab(3\sigma_0+4))k_{\textnormal{c}}^4 \\
        &+\sigma_0^2(a^2\sigma_0 +4(b^2+\sigma_0)+ ab(3\sigma_0-4))k_{\textnormal{c}}^2+(1+ab)\sigma_0^4.
    \end{aligned}
    \end{align}
    As mentioned before we know that $\real(\partial_{k_1}\lambda_1( \pm \mathbf{k}_{\textnormal{c}}))=0$. By a similar reasoning as for $\real(\partial_{k_2}^2 \lambda_1(\pm \mathbf{k}_{\textnormal{c}}))$, we find that $\real(\partial_{k_1}\lambda_1( \pm \mathbf{k}_{\textnormal{c}}))=0$ is equivalent to
    \begin{align*}
    \begin{aligned}
        0=& \, (1+a^2)k_{\textnormal{c}}^8+(\sigma_0(4+ab)-2+a^2(3\sigma_0-2))k_{\textnormal{c}}^6+3\sigma_0(\sigma_0(2+a(a+b))-2(1+a^2))k_{\textnormal{c}}^4\\
        &+\sigma_0^2(\sigma_0(4+a(a+3b))-6+2b(b-4a))k_{\textnormal{c}}^2+\sigma_0^3(\sigma_0(1+ab)-2(1+b^2)).
    \end{aligned}
    \end{align*}
    Subtracting this expression from the polynomial in \eqref{e:polynomial_condition}, we see that \eqref{e:polynomial_condition} is equivalent to
    \begin{align*}
        2(k_{\textnormal{c}}^2+\sigma_0)((1+a^2)k_{\textnormal{c}}^4+2\sigma_0(1+ab)k_{\textnormal{c}}^2+\sigma_0^2(1+b^2)) > 0,
    \end{align*}
    which, again by $1+ab>0$ and $\sigma_0 \geq 1$, is seen to be true. We conclude that $\real(\partial_{k_2}^2 \lambda_1(\pm \mathbf{k}_{\textnormal{c}})) < 0$.
    We now turn to $\real(\partial_{k_1}^2 \lambda_1(\pm \mathbf{k}_{\textnormal{c}}))$ and focus only on the point $\mathbf{k}=\mathbf{k}_{\textnormal{c}}$, the case $\mathbf{k}=-\mathbf{k}_{\textnormal{c}}$ being analogous. Consider the function $\Lambda: \R \rightarrow \R,$ $k_1 \mapsto \real(\lambda_1(k_1,0))$. We know that $\Lambda$ is locally real-analytic around $k_1=k_{\textnormal{c}}$. Hence $k_{\textnormal{c}}$ is a root of $\Lambda$ of finite multiplicity $N$. As $\Lambda(k_1)\leq 0$ for all $k_1\in\R$ we find that $N$ must be even. If $N = 2$, then we are done, as then $\real(\partial_{k_1}^2 \lambda_1(k_{\textnormal{c}} ,0)) =  \Lambda''(k_{\textnormal{c}}) \neq 0$. Assume that $N \neq 2$. Then we know that $N \geq 4$. For $\delta > 0$, we now consider the function $\Lambda_{\delta}: \R \rightarrow \R$ given by $\Lambda_\delta(k_1) = \Lambda(k_1) + \delta(k_1 - k_{\textnormal{c}})^2$.
    Note that, since $\Lambda_0=\Lambda$ has exactly one positive root given by $k_1=k_{\textnormal{c}}$, which is of at least order four and a local maximum, $\Lambda_{\delta}$ has, for $\delta  >0$ small enough, precisely three different positive roots, with $k_1=k_{\textnormal{c}}$ being a root of order two and a local minimum. Analogously to the computation in the proof of \hyperref[lem:eckhaus]{Lemma~\ref*{lem:eckhaus}}), one derives, for $\delta \geq 0$ small enough, a polynomial $P_\delta$ with coefficients depending analytically on $\delta$, such that $\sgn(\Lambda_\delta(k_1)) = -\sgn(P_\delta(k_1))$ for all $k_1 \in \R$, and where $P_0$ coincides with the polynomial $P(\, \cdot\,,0)$ from the proof of \hyperref[lem:eckhaus]{Lemma~\ref*{lem:eckhaus}}. For $\delta > 0$ small enough, we now know that $P_\delta$ has three distinct positive real roots in a small neighborhood of $k_{\textnormal{c}}$, whose combined multiplicity is at least four (as the multiplicity of the root $k_1=k_{\textnormal{c}}$ must be at least two). We deduce that also $P_0=P(\,\cdot\,,0)$ must have at least four roots (counting multiplicity) in a neighborhood of $k_{\textnormal{c}}$. This, however, is not possible, as $P(\,\cdot\,,0)$ is of degree $8$, symmetric, and has the real roots $k_1=0$ and $k_1=\pm k_{\textnormal{c}}$, all of which have at least multiplicity two. Thus it must hold $N=2$.
    
    Finally, the claim about the rest of the spectrum being uniformly bounded away from the imaginary axis follows from the fact that $\real(\lambda_1(\mathbf{k}))$ is continuous away from the origin, behaves like $-|\mathbf{k}|^2$ for large $\mathbf{k}$ and satisfies $\real{(\lambda_1(\mathbf{k}))}<0$ for $\mathbf{k} \in \R^2 \backslash \{ B_{r_0}(\mathbf{0,0}) \cup B_{r_0}(\pm \mathbf{k}_{\textnormal{c}})\}$.
\end{proof}

\begin{proof} \hspace{-5pt} \textit{(of \hyperref[lem:group_velocities]{Lemma~\ref*{lem:group_velocities}})}
By our choice of co-moving frame speed $\mathbf{c}$ we ensured that $ \nabla \lambda_1 (\mathbf{0,0})=(\mathbf{0,0})^\top$, cf. \eqref{e:nabla_lambda_vanish}. In particular, the condition \eqref{e:group_velocities} simplifies to
\begin{align} \label{e:reduced_condition}
    \imag(\partial_{k_1}\lambda_1(\pm \mathbf{k}_{\textnormal{c}})) 
    \neq 0.
\end{align}
We know that $\lambda_1$ is contained in the left half-plane, and so, since $\real(\lambda_1(\pm k_{\textnormal{c}} ,0)) = 0$ it must hold $\real(\partial_{k_1}\lambda_1(\pm k_{\textnormal{c}} ,0))=0$. By \eqref{e:lambda_derivatives}, condition \eqref{e:reduced_condition} is thus violated if and only if
\begin{align} \label{e:reduced_condition_II}
    (2(\pm k_{\textnormal{c}})+2\iu b) \sigma_0 \omega(\pm \mathbf{k}_{\textnormal{c}}) =(2\iu-2a(\pm k_{\textnormal{c}}))\left(ak_{\textnormal{c}}^2-2\iu (\pm k_{\textnormal{c}})+\sigma_0 b\right).
\end{align}
Plugging in \eqref{e:omega} into the above, taking the imaginary part of both sides and multiplying by $k_{\textnormal{c}}^2+\sigma_0$, we find that \eqref{e:reduced_condition_II} implies
\begin{align*}
    2(b-a)k_{\textnormal{c}}^2(k_{\textnormal{c}}^2+3\sigma_0)=0.
\end{align*}
Since for $(a,b) \in \mathcal{A}_{\textnormal{s}}$ it holds $a \neq b$, $k_{\textnormal{c}} > 0$ and $\sigma_0 \geq 1$, we see that the above can never hold. This proves \eqref{e:group_velocities}. The remaining claim \eqref{e:velocity_difference_lower_bound} follows immediately from the local continuity of $\partial_{k_1}\lambda_1$.
\end{proof}

\subsection{Auxiliary integral estimate} \label{app:3}
We state a decay estimate for a type of integral term that appears repeatedly in the proof of \hyperref[thm:main]{Theorem~\ref*{thm:main}}, specifically during the estimates for the fast decaying component $\mathbf{u}_{\textnormal{s}}$ in~\S\ref{sec:key_estimate}.

\begin{lemma} \label{lem:integral_estimate}
    Let $d > 0$, $i \in \frac{1}{2}\N_0 \cup \{-\frac{1}{2}\}$ 
    and $j \in \N_0$. Then there exists a $C(d,i,j) > 0$ such that
    \begin{align*}
        \int_0^t \frac{(t-s)^i\eu^{-d(t-s)}}{(1+s)^j}\ds \leq \frac{C}{(1+t)^j}
    \end{align*}
    for all $t \geq 0$.
\end{lemma}

\begin{proof}
    For $t < 2$ we use that $(t-s)^i \leq 2^{i+1/2} (t-s)^{-1/2}$ for all $s \in [0,t)$ to compute
    \begin{align*}
        \int_0^t \frac{(t-s)^i\eu^{-d(t-s)}}{(1+s)^j}\ds \lesssim \int_0^t \frac{\eu^{-d(t-s)}}{(t-s)^{1/2}}\ds =\int_0^t \frac{1}{\sqrt{\tau}}\eu^{-d\tau} \dtau \leq \int_0^\infty \frac{1}{\sqrt{\tau}}\eu^{-d\tau} \dtau  = \sqrt{\frac{\pi}{d}} \lesssim (1+t)^{-j},
    \end{align*}
    whereas for $t\geq 2$ we use that $t-s \geq 1$ for all $s \in [0,t/2)$ to find the long-time estimate
    \begin{align*}
        \int_0^t \frac{(t-s)^i\eu^{-d(t-s)}}{(1+s)^j}\ds &= \int_0^{t/2} \frac{(t-s)^i\eu^{-d(t-s)}}{(1+s)^j}\ds + \int_{t/2}^{t} \frac{(t-s)^i\eu^{-d(t-s)}}{(1+s)^j}\ds \\
        &\leq \int_0^{t/2} (t-s)^{|i|}\eu^{-d(t-s)}\ds + \frac{1}{(1+t/2)^j}\int_{t/2}^{t} (t-s)^i\eu^{-d(t-s)}\ds \\
        &= \int_{t/2}^{t} \tau^{|i|}\eu^{-d\tau}\dtau + \frac{1}{(1+t/2)^j}\int_{0}^{t/2} \tau^i\eu^{-d\tau}\dtau \\
        &\lesssim \eu^{-dt/4} + (1+t)^{-j} \lesssim (1+t)^{-j}.
    \end{align*}
\end{proof}

\subsection{The regions $\mathcal{A}_{\textnormal{l}}$, $\mathcal{A}_{\textnormal{s}}$ and $\mathcal{A}_{\textnormal{b}}$} \label{app:4}

The regions $\mathcal{A}_{\textnormal{l}}$, $\mathcal{A}_{\textnormal{s}}$ and $\mathcal{A}_{\textnormal{b}}$ from~\eqref{e:regions} are all fully explicit and have been derived in~\cite{van_harten_modulated_1995}. For instance, the region $\mathcal{A}_{\textnormal{s}}$ is referred to  in~\cite{van_harten_modulated_1995} as \emph{region II}. For convenience, we state the precise definitions of these regions in this section.

Let $r\colon (0,1) \rightarrow (0,\infty]$ be given by the positive solution $r=r(x)$ to
\begin{align*}
    r^4x^2(4x-3)+r^2(5x^2-4x+1)+1=0,
\end{align*}
for $\frac{1}{3} \leq x < \frac{3}{4}$,\footnote{I.e., the function $r$ is given by $r(x) = \sqrt{\frac{-5x^2+4x-1+(x-1)\sqrt{25x^2-6x+1}}{2x^2(4x-3)}}$ for $\frac{1}{3}\leq x < \frac{3}{4}$.} and then altogether be defined piecewise as
\begin{align*}
    r(x) = \begin{cases}
        \frac{1}{\sqrt{x}}, \quad &0< x < \frac{1}{3}, \\ r(x), \quad &\frac{1}{3} \leq x < \frac{3}{4}, \\ \infty, \quad &\frac{3}{4} \leq x < 1.
    \end{cases}
\end{align*}
The different regions can now be written as
\begin{align*}
    \mathcal{A}_{\textnormal{l}} &= \left\{ (a,b)\in\R^2\colon  0<\frac{b}{a}< 1 \text{ and } |a| < r\left(\frac{b}{a}\right)\right\} \cup \left\{(a,b)\in\R^2\colon -1<ab\leq b^2\right\}, \\
    \mathcal{A}_{\textnormal{s}} &= \left\{ (a,b)\in\R^2\colon  0<\frac{b}{a}<\frac{3}{4} \text{ and }  |a| > r\left(\frac{b}{a}\right) \right\}, \\
    \mathcal{A}_{\textnormal{b}} &= \left\{ (a,b)\in\R^2\colon  0<\frac{b}{a}<\frac{3}{4} \text{ and } |a| = r\left(\frac{b}{a}\right) \right\}.
\end{align*}
For $(a,b) \in \mathcal{A}_{\textnormal{l}} \cup \mathcal{A}_{\textnormal{b}}$ the critical wavenumber can be explicitly determined as $\kappa_0(a,b) = \sqrt{\frac{1+ab}{3+ab+2b^2}}$. For $(a,b) \in \mathcal{A}_{\textnormal{s}}$, on the other hand, it is only implicitly determined. For more details we refer to~\cite{van_harten_modulated_1995}.

\bibliographystyle{abbrv}
\bibliography{references_math}

\end{document}